\documentclass[12pt,reqno]{amsart}
\expandafter\ifx\csname ProvidesPackage\endcsname\relax\toks0=\expandafter{%
\fi\ProvidesPackage{diagrams}[2024/11/20 v3.97 Paul Taylor's commutative
diagrams]
\toks0=\bgroup}
\ifx\diagram\isundefined\else\expandafter\endinput
\fi

\edef\cdrestoreat{
\noexpand\catcode`\noexpand\@=\the\catcode`\@
\noexpand\catcode`\noexpand\#=\the\catcode`\#
\noexpand\catcode`\noexpand\$=\the\catcode`\$
\noexpand\catcode`\noexpand\<=\the\catcode`\<
\noexpand\catcode`\noexpand\>=\the\catcode`\>
\noexpand\catcode`\noexpand\:=\the\catcode`\:
\noexpand\catcode`\noexpand\;=\the\catcode`\;
\noexpand\catcode`\noexpand\!=\the\catcode`\!
\noexpand\catcode`\noexpand\?=\the\catcode`\?
\noexpand\catcode`\noexpand\+=\the\catcode'53
}\catcode`\@=11 \catcode`\#=6 \catcode`\<=12 \catcode`\>=12 \catcode'53=12
\catcode`\:=12 \catcode`\;=12 \catcode`\!=12 \catcode`\?=12

\ifx\diagram@help@messages\CD@qK\let\diagram@help@messages y\fi

\def\cdps@Rokicki#1{\special{ps:#1}}\let\cdps@dvips\cdps@Rokicki\let
\cdps@RadicalEye\cdps@Rokicki\let\CD@HB\cdps@Rokicki\let\CD@IK\cdps@Rokicki
\let\CD@HB\cdps@Rokicki
\def\cdps@Bechtolsheim#1{\special{dvitps: Literal "#1"}}%
\let\cdps@dvitps\cdps@Bechtolsheim\let\cdps@IntegratedComputerSystems
\cdps@Bechtolsheim
\def\cdps@Clark#1{\special{dvitops: inline #1}}
\let\cdps@dvitops\cdps@Clark
\let\cdps@OzTeX\empty\let\cdps@oztex\empty\let\cdps@Trevorrow\empty
\def\cdps@Coombes#1{\special{ps-string #1}}

\count@=\year\multiply\count@12 \advance\count@\month
\ifnum\count@>24382 
\ifnum\count@>24385 
\errhelp{You may press RETURN and carry on for the time being.}\errmessage{! remain
compatible with your files. Please get it NOW.}\fi\fi

\def\CD@DE{\global\let}\def\CD@RH{\outer\def}

{\escapechar\m@ne\xdef\CD@o{\string\{}\xdef\CD@yC{\string\}}
\catcode`\&=4 \CD@DE\CD@Q=&\xdef\CD@S{\string\&}
\catcode`\$=3 \CD@DE\CD@k=$\CD@DE\CD@ND=$
\xdef\CD@nC{\string\$}\gdef\CD@LG{$$}
\catcode`\_=8 \CD@DE\CD@lJ=_
\obeylines\catcode`\^=7 \CD@DE\@super=^
\ifnum\newlinechar=10 \gdef\CD@uG{^^J}
\else\ifnum\newlinechar=13 \gdef\CD@uG{^^M}
\else\ifnum\newlinechar=-1 \gdef\CD@uG{^^J}
\else\CD@DE\CD@uG\space\expandafter\message{! input error: \noexpand
\newlinechar\space is ASCII \the\newlinechar, not LF=10 or CR=13.}
\fi\fi\fi}

\mathchardef\lessthan='30474 \mathchardef\greaterthan='30476

\ifx\tenln\CD@qK
\font\tenln=line10\relax
\fi\ifx\tenlnw\CD@qK\ifx\tenln\nullfont\let\tenlnw\nullfont\else
\font\tenlnw=linew10\relax
\fi\fi

\ifx\inputlineno\CD@qK\csname newcount\endcsname\inputlineno\inputlineno\m@ne
\fi

\def\cd@shouldnt#1{\CD@KB{* THIS (#1) SHOULD NEVER HAPPEN! *}}

\def\get@round@pair#1(#2,#3){#1{#2}{#3}}
\def\get@square@arg#1[#2]{#1{#2}}
\def\CD@AE#1{\CD@PK\let\CD@DH\CD@@E\CD@@E#1,],}
\def\CD@m{[}\def\CD@RD{]}\def\commdiag#1{{\let\enddiagram\relax\diagram[]#1%
\enddiagram}}

\def\CD@BF{{\ifx\CD@EH[\aftergroup\get@square@arg\aftergroup\CD@YH\else
\aftergroup\CD@JH\fi}}
\def\CD@CF#1#2{\def\CD@YH{#1}\def\CD@JH{#2}\futurelet\CD@EH\CD@BF}

\def\CD@KK{|}

\def\CD@PB{
\tokcase\CD@DD:\CD@y\break@args;\catcase\@super:\upper@label;\catcase\CD@lJ:%
\lower@label;\tokcase{~}:\middle@label;
\tokcase<:\CD@iF;
\tokcase>:\CD@iI;
\tokcase(:\CD@BC;
\tokcase[:\optional@;
\tokcase.:\CD@JJ;
\catcase\space:\eat@space;\catcase\bgroup:\positional@;\default:\CD@@A
\break@args;\endswitch}

\def\switch@arg{
\catcase\@super:\upper@label;\catcase\CD@lJ:\lower@label;\tokcase[:\optional@
;
\tokcase.:\CD@JJ;
\catcase\space:\eat@space;\catcase\bgroup:\positional@;\tokcase{~}:%
\middle@label;
\default:\CD@y\break@args;\endswitch}

\let\CD@tJ\relax\ifx\protect\CD@qK\let\protect\relax\fi\ifx\AtEndDocument
\CD@qK\def\CD@PG{\CD@gB}\def\CD@GF#1#2{}\else\def\CD@PG#1{\edef\CD@CH{#1}%
\expandafter\CD@oC\CD@CH\CD@OD}\def\CD@oC#1\CD@OD{\AtEndDocument{\typeout{%
\CD@tA: #1}}}\def\CD@GF#1#2{\gdef#1{#2}\AtEndDocument{#1}}\fi\def\CD@ZA#1#2{%
\def#1{\CD@PG{#2\CD@mD\CD@W}\CD@DE#1\relax}}\def\CD@uF#1\repeat{\def\CD@p{#1}%
\CD@OF}\def\CD@OF{\CD@p\relax\expandafter\CD@OF\fi}\def\CD@sF#1\repeat{\def
\CD@q{#1}\CD@PF}\def\CD@PF{\CD@q\relax\expandafter\CD@PF\fi}\def\CD@tF#1%
\repeat{\def\CD@r{#1}\CD@QF}\def\CD@QF{\CD@r\relax\expandafter\CD@QF\fi}\def
\CD@tG#1#2#3{\def#2{\let#1\iftrue}\def#3{\let#1\iffalse}#3}\if y%
\diagram@help@messages\def\CD@rG#1#2{\csname newtoks\endcsname#1#1=%
\expandafter{\csname#2\endcsname}}\else\csname newtoks\endcsname\no@cd@help
\no@cd@help{See the manual}\def\CD@rG#1#2{\let#1\no@cd@help}\fi\chardef\CD@lF
=1 \chardef\CD@lI=2 \chardef\CD@MH=5 \chardef\CD@tH=6 \chardef\CD@sH=7
\chardef\CD@PC=9 \dimendef\CD@hI=2 \dimendef\CD@hF=3 \dimendef\CD@mF=4
\dimendef\CD@mI=5 \dimendef\CD@wJ=6 \dimendef\CD@tI=8 \dimendef\CD@sI=9
\skipdef\CD@uB=1 \skipdef\CD@NF=2 \skipdef\CD@tB=3 \skipdef\CD@ZE=4 \skipdef
\countdef\CD@JC=9 \countdef\CD@gD=8 \countdef\CD@A=7 \def\sdef#1#2{\def#1{#2}%
}\def\CD@L#1{\expandafter\aftergroup\csname#1\endcsname}\def\CD@RC#1{%
\expandafter\def\csname#1\endcsname}\def\CD@sD#1{\expandafter\gdef\csname#1%
\endcsname}\def\CD@vC#1{\expandafter\edef\csname#1\endcsname}\def\CD@nF#1#2{%
\expandafter\let\csname#1\expandafter\endcsname\csname#2\endcsname}\def\CD@EE
#1#2{\expandafter\CD@DE\csname#1\expandafter\endcsname\csname#2\endcsname}%
\def\CD@AK#1{\csname#1\endcsname}\def\CD@XJ#1{\expandafter\show\csname#1%
\endcsname}\def\CD@ZJ#1{\expandafter\showthe\csname#1\endcsname}\def\CD@WJ#1{%
\expandafter\showbox\csname#1\endcsname}\def\CD@tA{Commutative Diagram}\edef
\CD@kH{\string\par}\edef\CD@dC{\string\diagram}\edef\CD@HD{\string\enddiagram
}\edef\CD@EC{\string\\}\def\CD@eF{LaTeX}\ifx\@ignoretrue\CD@qK\expandafter
\CD@tG\csname if@ignore\endcsname\ignore@true\ignore@false\def\@ignoretrue{%
\global\ignore@true}\def\@ignorefalse{\global\ignore@false}\fi

\def\CD@g{{\ifnum0=`}\fi}\def\CD@wC{\ifnum0=`{\fi}}\def\catcase#1:{\ifcat
\noexpand\CD@EH#1\CD@tJ\expandafter\CD@kC\else\expandafter\CD@dJ\fi}\def
\tokcase#1:{\ifx\CD@EH#1\CD@tJ\expandafter\CD@kC\else\expandafter\CD@dJ\fi}%
\def\CD@kC#1;#2\endswitch{#1}\def\CD@dJ#1;{}\let\endswitch\relax\def\default:%
#1;#2\endswitch{#1}\ifx\at@\CD@qK\def\at@{@}\fi\edef\CD@P{\CD@o pt\CD@yC}%
\CD@RC{\CD@P>}#1>#2>{\CD@z\rTo\sp{#1}\sb{#2}\CD@z}\CD@RC{\CD@P<}#1<#2<{\CD@z
\lTo\sp{#1}\sb{#2}\CD@z}\CD@RC{\CD@P)}#1)#2){\CD@z\rTo\sp{#1}\sb{#2}\CD@z}%
\CD@RC{\CD@P(}#1(#2({\CD@z\lTo\sp{#1}\sb{#2}\CD@z}
\def\CD@O{\def\endCD{\enddiagram}\CD@RC{\CD@P A}##1A##2A{\uTo<{##1}>{##2}%
\CD@z\CD@z}\CD@RC{\CD@P V}##1V##2V{\dTo<{##1}>{##2}\CD@z\CD@z}\CD@RC{\CD@P=}{%
\CD@z\hEq\CD@z}\CD@RC{\CD@P\CD@KK}{\vEq\CD@z\CD@z}\CD@RC{\CD@P\string\vert}{%
\vEq\CD@z\CD@z}\CD@RC{\CD@P.}{\CD@z\CD@z}\let\CD@z\CD@Q}\def\CD@IE{\let\tmp
\CD@JE\ifcat A\noexpand\CD@CH\else\ifcat=\noexpand\CD@CH\else\ifcat\relax
\noexpand\CD@CH\else\let\tmp\at@\fi\fi\fi\tmp}\def\CD@JE#1{\CD@nF{tmp}{\CD@P
\string#1}\ifx\tmp\relax\def\tmp{\at@#1}\fi\tmp}\def\CD@z{}\begingroup
\aftergroup\def\aftergroup\CD@T\aftergroup{\aftergroup\def\catcode`\@\active
\aftergroup @\endgroup{\futurelet\CD@CH\CD@IE}}\def\CD@uK#1{\CD@nF{x}{tex_#1:%
D}\ifx\x\relax\else\CD@nF{#1}{x}\fi} \def\CD@vK{\CD@uK{par}\CD@uK{everypar}%
\CD@uK{noindent}\CD@uK{parskip}\CD@uK{unskip}\CD@uK{hskip}\CD@uK{indent}}

\newcount\CD@uA\newcount\CD@vA\newcount\CD@wA\newcount\CD@xA\newdimen\CD@OA
\newdimen\CD@PA\CD@tG\CD@gE\CD@@A\CD@y\CD@tG\CD@hE\CD@EA\CD@BA\newdimen\CD@RA
\newdimen\CD@SA\newcount\CD@yA\newcount\CD@zA\newdimen\CD@QA\newbox\CD@DA
\CD@tG\CD@lE\CD@dA\CD@bA\newcount\CD@LH\newcount\CD@TC\def\CD@V#1#2{\ifdim#1<%
#2\relax#1=#2\relax\fi}\def\CD@X#1#2{\ifdim#1>#2\relax#1=#2\relax\fi}%
\newdimen\CD@XH\CD@XH=1sp \newdimen\CD@zC\CD@zC\z@\def\CD@cJ{\ifdim\CD@zC=1em%
\else\CD@nJ\fi}\def\CD@nJ{\CD@zC1em\def\CD@NC{\fontdimen8\textfont3 }\CD@@J
\CD@NJ\setbox0=\vbox{\CD@t\noindent\CD@k\null\penalty-9993\null\CD@ND\null
\endgraf\setbox0=\lastbox\unskip\unpenalty\setbox1=\lastbox\global\setbox
\CD@IG=\hbox{\unhbox0\unskip\unskip\unpenalty\setbox0=\lastbox}\global\setbox
\CD@KG=\hbox{\unhbox1\unskip\unpenalty\setbox1=\lastbox}}}\newdimen\CD@@I
\CD@@I=1true in \divide\CD@@I300 \def\CD@zH#1{\multiply#1\tw@\advance#1\ifnum
#1<\z@-\else+\fi\CD@@I\divide#1\tw@\divide#1\CD@@I\multiply#1\CD@@I}\def
\MapBreadth{\afterassignment\CD@gI\CD@LF}\newdimen\CD@LF\newdimen\CD@oI\def
\CD@gI{\CD@oI\CD@LF\CD@V\CD@@I{4\CD@XH}\CD@X\CD@@I\p@\CD@zH\CD@oI\ifdim\CD@LF
>\z@\CD@V\CD@oI\CD@@I\fi\CD@cJ}\def\CD@RJ#1{\CD@zD\count@\CD@@I#1\ifnum
\count@>\z@\divide\CD@@I\count@\fi\CD@gI\CD@NJ}\def\CD@NJ{\dimen@\CD@QC
\count@\dimen@\divide\count@5\divide\count@\CD@@I\edef\CD@OC{\the\count@}}%
\def\CD@AJ{\CD@QJ\z@}\def\CD@QJ#1{\CD@tI\axisheight\advance\CD@tI#1\relax
\advance\CD@tI-.5\CD@oI\CD@zH\CD@tI\CD@sI-\CD@tI\advance\CD@tI\CD@LF}%
\newdimen\CD@DC\CD@DC\z@\newdimen\CD@eJ\CD@eJ\z@\def\CD@CJ#1{\CD@sI#1\relax
\CD@tI\CD@sI\advance\CD@tI\CD@LF\relax}\def\horizhtdp{height\CD@tI depth%
\CD@sI}\def\axisheight{\fontdimen22\the\textfont\tw@}\def\script@axisheight{%
\fontdimen22\the\scriptfont\tw@}\def\ss@axisheight{\fontdimen22\the
\scriptscriptfont\tw@}\def\CD@NC{0.4pt}\def\CD@VK{\fontdimen3\textfont\z@}%
\def\CD@UK{\fontdimen3\textfont\z@}\newdimen\PileSpacing\newdimen\CD@nA\CD@nA
\z@\def\CD@RG{\ifincommdiag1.3em\else2em\fi}\newdimen\CD@YB\def\CellSize{%
\afterassignment\CD@kB\DiagramCellHeight}\newdimen\DiagramCellHeight
\DiagramCellHeight-\maxdimen\newdimen\DiagramCellWidth\DiagramCellWidth-%
\maxdimen\def\CD@kB{\DiagramCellWidth\DiagramCellHeight}\def\CD@QC{3em}%
\newdimen\MapShortFall\def\MapsAbut{\MapShortFall\z@\objectheight\z@
\objectwidth\z@}\newdimen\CD@iA\CD@iA\z@\CD@tG\CD@vE\CD@aB\CD@ZB\expandafter
\ifx\expandafter\iftrue\csname ifUglyObsoleteDiagrams\endcsname\CD@ZB\else
\CD@aB\fi\CD@nF{ifUglyObsoleteDiagrams}{relax}\newif\ifUglyObsoleteDiagrams
\def\CD@nK{\CD@aB\UglyObsoleteDiagramsfalse}\def\CD@oK{\CD@ZB
\UglyObsoleteDiagramstrue}\CD@vE\CD@nK\else\CD@oK\fi\CD@tG\CD@hK\CD@dK\CD@cK
\CD@cK\def\CD@sK{\ifx\pdfoutput\CD@qK\else\ifx\pdfoutput\relax\else\ifnum
\pdfoutput>\z@\CD@pK\fi\fi\fi} \def\CD@pK{\global\CD@dK\global\CD@aB\global
\UglyObsoleteDiagramsfalse\global\let\CD@n\empty\global\let\CD@oK\relax
\global\let\CD@pK\relax\global\let\CD@sK\relax}\def\CD@tK#1{}\ifx\pdfliteral\CD@qK\else\ifx\pdfliteral\relax\else\let\CD@tK
\pdfliteral\fi\fi\ifx\XeTeXrevision\CD@qK\else\ifx\XeTeXrevision\relax\else
\ifdim\XeTeXrevision pt<.996pt \expandafter\message{! XeTeX version
\XeTeXrevision\space does not support PDF literals, so diagonals will not work%
!}\else\expandafter\message{RUNNING UNDER XETEX \XeTeXrevision}\CD@pK\fi\fi
\fi\CD@sK\def\newarrowhead{\CD@mG h\CD@BG\CD@GG>}\def\newarrowtail{\CD@mG t%
\CD@BG\CD@GG>}\def\newarrowmiddle{\CD@mG m\CD@BG\hbox@maths\empty}\def
\newarrowfiller{\CD@mG f\CD@bE\CD@MK-}\def\CD@mG#1#2#3#4#5#6#7#8#9{\CD@RC{r#1%
:#5}{#2{#6}}\CD@RC{l#1:#5}{#2{#7}}\CD@RC{d#1:#5}{#3{#8}}\CD@RC{u#1:#5}{#3{#9}%
}\CD@vC{-#1:#5}{\expandafter\noexpand\csname-#1:#4\endcsname\noexpand\CD@MC}%
\CD@vC{+#1:#5}{\expandafter\noexpand\csname+#1:#4\endcsname\noexpand\CD@MC}}%
\CD@ZA\CD@MC{\CD@eF\space diagonals are used unless PostScript is set}\def
\defaultarrowhead#1{\edef\CD@sJ{#1}\CD@@J}\def\CD@@J{\CD@IJ\CD@sJ<>ht\CD@IJ
\CD@sJ<>th}\def\CD@IJ#1#2#3#4#5{\CD@HJ{r#4}{#3}{l#5}{#2}{r#4:#1}\CD@HJ{r#5}{#%
2}{l#4}{#3}{l#4:#1}\CD@HJ{d#4}{#3}{u#5}{#2}{d#4:#1}\CD@HJ{d#5}{#2}{u#4}{#3}{u%
#4:#1}}\def\CD@HJ#1#2#3#4#5{\begingroup\aftergroup\CD@GJ\CD@L{#1+:#2}\CD@L{#1%
:#2}\CD@L{#3:#4}\CD@L{#5}\endgroup}\def\CD@GJ#1#2#3#4{\csname newbox%
\endcsname#1\def#2{\copy#1}\def#3{\copy#1}\setbox#1=\box\voidb@x}\def\CD@sJ{}%
\CD@@J\def\CD@GJ#1#2#3#4{\setbox#1=#4}\ifx\tenln\nullfont\def\CD@sJ{vee}\else
\let\CD@sJ\CD@eF\fi\def\CD@xF#1#2#3{\begingroup\aftergroup\CD@wF\CD@L{#1#2:#3%
#3}\CD@L{#1#2:#3}\aftergroup\CD@yF\CD@L{#1#2:#3-#3}\CD@L{#1#2:#3}\endgroup}%
\def\CD@wF#1#2{\def#1{\hbox{\rlap{#2}\kern.4\CD@zC#2}}}\def\CD@yF#1#2{\def#1{%
\hbox{\rlap{#2}\kern.4\CD@zC#2\kern-.4\CD@zC}}}\CD@xF lh>\CD@xF rt>\CD@xF rh<%
\CD@xF rt<\def\CD@yF#1#2{\def#1{\hbox{\kern-.4\CD@zC\rlap{#2}\kern.4\CD@zC#2}%
}}\CD@xF rh>\CD@xF lh<\CD@xF lt>\CD@xF lt<\def\CD@wF#1#2{\def#1{\vbox{\vbox to%
\z@{#2\vss}\nointerlineskip\kern.4\CD@zC#2}}}\def\CD@yF#1#2{\def#1{\vbox{%
\vbox to\z@{#2\vss}\nointerlineskip\kern.4\CD@zC#2\kern-.4\CD@zC}}}\CD@xF uh>%
\CD@xF dt>\CD@xF dh<\CD@xF dt<\def\CD@yF#1#2{\def#1{\vbox{\kern-.4\CD@zC\vbox
to\z@{#2\vss}\nointerlineskip\kern.4\CD@zC#2}}}\CD@xF dh>\CD@xF ut>\CD@xF uh<%
\CD@xF ut<\def\CD@BG#1{\hbox{\mathsurround\z@\offinterlineskip\CD@k\mkern-1.5%
mu{#1}\mkern-1.5mu\CD@ND}}\def\hbox@maths#1{\hbox{\CD@k#1\CD@ND}}\def\CD@GG#1%
{\hbox to\CD@LF{\setbox0=\hbox{\offinterlineskip\mathsurround\z@\CD@k{#1}%
\CD@ND}\dimen0.5\wd0\advance\dimen0-.5\CD@oI\CD@zH{\dimen0}\kern-\dimen0%
\unhbox0\hss}}\def\CD@sB#1{\hbox to2\CD@LF{\hss\offinterlineskip\mathsurround
\z@\CD@k{#1}\CD@ND\hss}}\def\CD@vF#1{\hbox{\mathsurround\z@\CD@k{#1}\CD@ND}}%
\def\CD@bE#1{\hbox{\kern-.15\CD@zC\CD@k{#1}\CD@ND\kern-.15\CD@zC}}\def\CD@MK#%
1{\vbox{\offinterlineskip\kern-.2ex\CD@GG{#1}\kern-.2ex}}\def\@fillh{%
\xleaders\vrule\horizhtdp}\def\@fillv{\xleaders\hrule width\CD@LF}\CD@nF{rf:-%
}{@fillh}\CD@nF{lf:-}{@fillh}\CD@nF{df:-}{@fillv}\CD@nF{uf:-}{@fillv}\CD@nF{%
rh:}{null}\CD@nF{rm:}{null}\CD@nF{rt:}{null}\CD@nF{lh:}{null}\CD@nF{lm:}{null%
}\CD@nF{lt:}{null}\CD@nF{dh:}{null}\CD@nF{dm:}{null}\CD@nF{dt:}{null}\CD@nF{%
uh:}{null}\CD@nF{um:}{null}\CD@nF{ut:}{null}\CD@nF{+h:}{null}\CD@nF{+m:}{null%
}\CD@nF{+t:}{null}\CD@nF{-h:}{null}\CD@nF{-m:}{null}\CD@nF{-t:}{null}\def
\CD@@D{\hbox{\vrule height 1pt depth-1pt width 1pt}}\CD@RC{rf:}{\CD@@D}\CD@nF
{lf:}{rf:}\CD@nF{+f:}{rf:}\CD@RC{df:}{\CD@@D}\CD@nF{uf:}{df:}\CD@nF{-f:}{df:}%
\def\CD@BD{\CD@U\null\CD@@D\null\CD@@D\null}\edef\CD@lG{\string\newarrow}\def
\newarrow#1#2#3#4#5#6{\begingroup\edef\@name{#1}\edef\CD@oJ{#2}\edef\CD@iD{#3%
}\edef\CD@QG{#4}\edef\CD@jD{#5}\edef\CD@LE{#6}\let\CD@HE\CD@sG\let\CD@FK
\CD@BH\let\@x\CD@AH\ifx\CD@oJ\CD@iD\let\CD@oJ\empty\fi\ifx\CD@LE\CD@jD\let
\CD@LE\empty\fi\def\CD@LI{r}\def\CD@SF{l}\def\CD@IC{d}\def\CD@yJ{u}\def\CD@gH
{+}\def\@m{-}\ifx\CD@iD\CD@jD\ifx\CD@QG\CD@iD\let\CD@QG\empty\fi\ifx\CD@LE
\empty\ifx\CD@iD\CD@aE\let\@x\CD@yG\else\let\@x\CD@zG\fi\fi\else\edef\CD@a{%
\CD@iD\CD@oJ}\ifx\CD@a\empty\ifx\CD@QG\CD@jD\let\CD@QG\empty\fi\fi\fi\ifmmode
\aftergroup\CD@kG\else\CD@@A\CD@oB rh{head\space\space}\CD@LE\CD@oB rf{filler%
}\CD@iD\CD@oB rm{middle}\CD@QG\ifx\CD@jD\CD@iD\else\CD@oB rf{filler}\CD@jD\fi
\CD@oB rt{tail\space\space}\CD@oJ\CD@gE\CD@HE\CD@FK\@x\CD@nG l-2+2{lu}{nw}%
\NorthWest\CD@nG r+2+2{ru}{ne}\NorthEast\CD@nG l-2-2{ld}{sw}\SouthWest\CD@nG r%
+2-2{rd}{se}\SouthEast\else\aftergroup\CD@b\CD@L{r\@name}\fi\fi\endgroup}\def
\CD@sG{\CD@vG\CD@LI\CD@SF rl\Horizontal@Map}\def\CD@BH{\CD@vG\CD@IC\CD@yJ du%
\Vertical@Map}\def\CD@AH{\CD@vG\CD@gH\@m+-\Vector@Map}\def\CD@yG{\CD@vG\CD@gH
\@m+-\Slant@Map}\def\CD@zG{\CD@vG\CD@gH\@m+-\Slope@Map}\catcode`\/=\active
\def\CD@vG#1#2#3#4#5{\CD@jG#1#3#5t:\CD@oJ/f:\CD@iD/m:\CD@QG/f:\CD@jD/h:\CD@LE
//\CD@jG#2#4#5h:\CD@LE/f:\CD@jD/m:\CD@QG/f:\CD@iD/t:\CD@oJ//}\def\CD@jG#1#2#3%
#4//{\edef\CD@fG{#2}\aftergroup\sdef\CD@L{#1\@name}\aftergroup{\aftergroup#3%
\CD@M#4//\aftergroup}}\def\CD@M#1/{\edef\CD@EH{#1}\ifx\CD@EH\empty\else\CD@L{%
\CD@fG#1}\expandafter\CD@M\fi}\catcode`\/=12 \def\CD@nG#1#2#3#4#5#6#7#8{%
\aftergroup\sdef\CD@L{#6\@name}\aftergroup{\CD@L{#2\@name}\if#2#4\aftergroup
\CD@CI\else\aftergroup\CD@BI\fi\CD@L{#1\@name}%
\aftergroup(\aftergroup#3\aftergroup,\aftergroup#5\aftergroup)\aftergroup}}%
\def\CD@oB#1#2#3#4{\expandafter\ifx\csname#1#2:#4\endcsname\relax\CD@y\CD@gB{%
arrow#3 "#4" undefined}\fi}\CD@rG\CD@VE{All five components must be defined
before an arrow.}\CD@rG\CD@SE{\CD@lG, unlike \string\HorizontalMap, is a
declaration.}\def\CD@b#1{\CD@YA{Arrows \string#1 etc could not be defined}%
\CD@VE}\def\CD@kG{\CD@YA{misplaced \CD@lG}\CD@SE}\def\newdiagramgrid#1#2#3{%
\CD@RC{cdgh@#1}{#2,],}
\CD@RC{cdgv@#1}{#3,],}}
\CD@tG\ifincommdiag\incommdiagtrue\incommdiagfalse\CD@tG\CD@@F\CD@IF\CD@HF
\newcount\CD@VA\CD@VA=0 \def\CD@yH{\CD@VA6 }\def\CD@OB{\CD@VA1 \global\CD@yA1
\CD@DE\CD@YF\empty}\def\CD@YF{}\def\CD@nB#1{\relax\CD@MD\edef\CD@vJ{#1}%
\begingroup\CD@rE\else\ifcase\CD@VA\ifmmode\else\CD@YG\CD@E0\fi\or\CD@cE5\or
\CD@YG\CD@F5\or\CD@YG\CD@B5\or\CD@YG\CD@B5\or\CD@YG\CD@C5\or\CD@cE7\or\CD@YG
\CD@D7\fi\fi\endgroup\xdef\CD@YF{#1}}\def\CD@pB#1#2#3#4#5{\relax\CD@MD\xdef
\CD@vJ{#4}\begingroup\ifnum\CD@VA<#1 \expandafter\CD@cE\ifcase\CD@VA0\or#2\or
#3\else#2\fi\else\ifnum\CD@VA<6 \CD@tJ\CD@YG\CD@B#2\else\CD@YG\CD@G#2\fi\fi
\endgroup\CD@DE\CD@YF\CD@vJ\ifincommdiag\let\CD@ZD#5\else\let\CD@ZD\CD@LK\fi}%
\def\CD@yI{\global\CD@yA=\ifnum\CD@VA<5 1\else2\fi\relax}\def\CD@OI{\CD@VA
\CD@yA}\def\CD@cE#1{\aftergroup\CD@VA\aftergroup#1\aftergroup\relax}\def
\CD@HH{\def\CD@nB##1{\relax}\let\CD@pB\CD@FH\let\CD@yH\relax\let\CD@OB\relax
\let\CD@yI\relax\let\CD@OI\relax}\def\CD@FH#1#2#3#4#5{\ifincommdiag\let\CD@ZD
#5\else\xdef\CD@vJ{#4}\let\CD@ZD\CD@LK\fi}\def\CD@YG#1{\aftergroup#1%
\aftergroup\relax\CD@cE}\def\CD@B{\CD@YE\CD@S\CD@ME\CD@Q}\def\CD@G{\CD@YE{%
\CD@yC\CD@S}\CD@XE\CD@QD\CD@Q}\def\CD@F{\CD@YE{*\CD@S}\CD@RE\clubsuit\CD@Q}%
\def\CD@C{\CD@YE{\CD@S*\CD@S}\CD@RE\CD@Q\clubsuit\CD@Q}\def\CD@D{\CD@YE\CD@EC
\CD@TE\\}\def\CD@E{\CD@YE\CD@nC\CD@QE\CD@k}\def\CD@LK{\CD@YA{\CD@vJ\space
ignored \CD@dH}\CD@WE}\def\CD@FE{}\def\CD@d{\CD@YA{maps must never be enclosed
in braces}\CD@OE}\def\CD@dH{outside diagram}\def\CD@FC{\string\HonV, \string
\VonH\space and \string\HmeetV}\CD@rG\CD@ME{The way that horizontal and
vertical arrows are terminated implicitly means\CD@uG that they cannot be
mixed with each other or with \CD@FC.}\CD@rG\CD@XE{\string\pile\space is for
parallel horizontal arrows; verticals can just be put together in\CD@uG a cell%
. \CD@FC\space are not meaningful in a \string\pile.}\CD@rG\CD@RE{The
horizontal maps must point to an object, not each other (I've put in\CD@uG one
which you're unlikely to want). Use \string\pile\space if you want them
parallel.}\CD@rG\CD@TE{Parallel horizontal arrows must be in separate layers
of a \string\pile.}\CD@rG\CD@QE{Horizontal arrows may be used \CD@dH s, but
must still be in maths.}\CD@rG\CD@WE{Vertical arrows, \CD@FC\space\CD@dH s don%
't know where\CD@uG where to terminate.}\CD@rG\CD@OE{This prevents them from
stretching correctly.}\def\CD@YE#1{\CD@YA{"#1" inserted \ifx\CD@YF\empty
before \CD@vJ\else between \CD@YF\ifx\CD@YF\CD@vJ s\else\space and \CD@vJ\fi
\fi}}\count@=\year\multiply\count@12 \advance\count@\month\ifnum\count@>24391
\expandafter\endinput\fi\def
\Horizontal@Map{\CD@nB{horizontal map}\CD@LC\CD@TJ\CD@qD}\def\CD@TJ{\CD@GB-%
9999 \let\CD@ZD\CD@XD\ifincommdiag\else\CD@cJ\ifinpile\else\skip2\z@ plus 1.5%
\CD@VK minus .5\CD@UK\skip4\skip2 \fi\fi\let\CD@kD\@fillh\CD@nF{fill@dot}{rf:%
.}}\def\Vector@Map{\CD@HK4}\def\Slant@Map{\CD@HK{\CD@EF255\else6\fi}}\def
\Slope@Map{\CD@HK\CD@OC}\def\CD@HK#1#2#3#4#5#6{\CD@LC\def\CD@WK{2}\def\CD@aK{%
2}\def\CD@ZK{1}\def\CD@bK{1}\let\Horizontal@Map\CD@nI\def\CD@OG{#1}\def\CD@NI
{\CD@U#2#3#4#5#6}}\def\CD@nI{\CD@TJ\CD@JB\let\CD@ZD\CD@TD\CD@qD}\CD@tG\CD@pE
\CD@rA\CD@qA\CD@rA\def\cds@missives{\CD@rA}\def\CD@TD{\CD@vE\let\CD@OG\CD@OC
\CD@x\CD@zE\CD@WF\fi\setbox0\hbox{\incommdiagfalse\CD@HI}\CD@pE\CD@aD\else
\global\CD@YC\CD@bD\fi\ifvoid6 \ifvoid7 \CD@eE\fi\fi\CD@zE\else\CD@BD\global
\CD@YC\let\CD@CG\CD@IH\CD@YD\fi\else\CD@NI\CD@MI\global\CD@YC\CD@YD\fi}\def
\CD@LC{\begingroup\dimen1=\MapShortFall\dimen2=\CD@RG\dimen5=\MapShortFall
\setbox3=\box\voidb@x\setbox6=\box\voidb@x\setbox7=\box\voidb@x\CD@pD
\mathsurround\z@\skip2\z@ plus1fill minus 1000pt\skip4\skip2 \CD@TB}\CD@tG
\CD@tE\CD@UB\CD@TB\def\CD@U#1#2#3#4#5{\let\CD@oJ#1\let\CD@iD#2\let\CD@QG#3%
\let\CD@jD#4\let\CD@LE#5\CD@TB\ifx\CD@iD\CD@jD\CD@UB\fi}\def\CD@qD#1#2#3#4#5{%
\CD@U#1#2#3#4#5\CD@tD}\def\Vertical@Map{\CD@pB433{vertical map}\CD@cD\CD@LC
\CD@GB-9995 \let\CD@kD\@fillv\CD@nF{fill@dot}{df:.}\CD@qD}\def\break@args{%
\def\CD@tD{\CD@ZD}\CD@ZD\endgroup\aftergroup\CD@FE}\def\CD@MJ{\setbox1=\CD@oJ
\setbox5=\CD@LE\ifvoid3 \ifx\CD@QG\null\else\setbox3=\CD@QG\fi\fi\CD@@G2%
\CD@iD\CD@@G4\CD@jD}\def\CD@pF#1{\ifvoid1\else\CD@oF1#1\fi\ifvoid2\else\CD@oF
2#1\fi\ifvoid3\else\CD@oF3#1\fi\ifvoid4\else\CD@oF4#1\fi\ifvoid5\else\CD@oF5#%
1\fi} \def\CD@oF#1#2{\setbox#1\vbox{\offinterlineskip\box#1\dimen@\prevdepth
\advance\dimen@-#2\relax\setbox0\null\dp0\dimen@\ht0-\dimen@\box0}}\def\CD@@G
#1#2{\ifx#2\CD@kD\setbox#1=\box\voidb@x\else\setbox#1=#2\def#2{\xleaders\box#%
1}\fi}\CD@ZA\CD@BK{\string\HorizontalMap, \string\VerticalMap\space and
\string\DiagonalMap\CD@uG are obsolete - use \CD@lG\space to pre-define maps}%
\def\HorizontalMap#1#2#3#4#5{\CD@BK\CD@nB{old horizontal map}\CD@LC\CD@TJ\def
\CD@oJ{\CD@UH{#1}}\CD@SH\CD@iD{#2}\def\CD@QG{\CD@UH{#3}}\CD@SH\CD@jD{#4}\def
\CD@LE{\CD@UH{#5}}\CD@tD}\def\VerticalMap#1#2#3#4#5{\CD@BK\CD@pB433{vertical
map}\CD@cD\CD@LC\CD@GB-9995 \let\CD@kD\@fillv\def\CD@oJ{\CD@GG{#1}}\CD@VH
\CD@iD{#2}\def\CD@QG{\CD@GG{#3}}\CD@VH\CD@jD{#4}\def\CD@LE{\CD@GG{#5}}\CD@tD}%
\def\DiagonalMap#1#2#3#4#5{\CD@BK\CD@LC\def\CD@OG{4}\let\CD@kD\CD@qK\let
\CD@ZD\CD@YD\def\CD@WK{2}\def\CD@aK{2}\def\CD@ZK{1}\def\CD@bK{1}\def\CD@QG{%
\CD@vF{#3}}\ifPositiveGradient\let\mv\raise\def\CD@oJ{\CD@vF{#5}}\def\CD@iD{%
\CD@vF{#4}}\def\CD@jD{\CD@vF{#2}}\def\CD@LE{\CD@vF{#1}}\else\let\mv\lower\def
\CD@oJ{\CD@vF{#1}}\def\CD@iD{\CD@vF{#2}}\def\CD@jD{\CD@vF{#4}}\def\CD@LE{%
\CD@vF{#5}}\fi\CD@tD}\def\CD@aE{-}\def\CD@AD{\empty}\def\CD@SH{\CD@EG\CD@bE
\CD@aE\@fillh}\def\CD@VH{\CD@EG\CD@MK\CD@KK\@fillv}\def\CD@EG#1#2#3#4#5{\def
\CD@CH{#5}\ifx\CD@CH#2\let#4#3\else\let#4\null\ifx\CD@CH\empty\else\ifx\CD@CH
\CD@AD\else\let#4\CD@CH\fi\fi\fi}\def\CD@UH#1{\hbox{\mathsurround\z@
\offinterlineskip\def\CD@CH{#1}\ifx\CD@CH\empty\else\ifx\CD@CH\CD@AD\else
\CD@k\mkern-1.5mu{\CD@CH}\mkern-1.5mu\CD@ND\fi\fi}}\def\CD@yD#1#2{\setbox#1=%
\hbox\bgroup\setbox0=\hbox{\CD@k\labelstyle()\CD@ND}
\setbox1=\null\ht1\ht0\dp1\dp0\box1 \kern.1\CD@zC\CD@k\bgroup\labelstyle
\aftergroup\CD@LD\CD@xD}\def\CD@LD{\CD@ND\kern.1\CD@zC\egroup\CD@tD}\def
\CD@xD{\futurelet\CD@EH\CD@mJ}\def\CD@mJ{
\catcase\bgroup:\CD@v;\catcase\egroup:\missing@label;\catcase\space:\CD@TF;%
\tokcase[:\CD@XF;
\default:\CD@zJ;\endswitch}\def\CD@v{\let\CD@MD\CD@c\let\CD@CH}\def\CD@zJ#1{%
\let\CD@UF\egroup{\let\actually@braces@missing@around@macro@in@label\CD@ZH
\let\CD@MD\CD@xC\let\CD@UF\CD@VF#1%
\actually@braces@missing@around@macro@in@label}\CD@UF}\def
\actually@braces@missing@around@macro@in@label{\let\CD@CH=}\def\missing@label
{\egroup\CD@YA{missing label}\CD@PE}\def\CD@xC{\egroup\missing@label}\outer
\def\CD@ZH{}\def\CD@UF{}\def\CD@VF{\CD@wC\CD@UF}\def\CD@MD{}\def\CD@XF{\let
\CD@N\CD@xD\get@square@arg\CD@AE}\CD@rG\CD@PE{The text which has just been
read is not allowed within map labels.}\def\CD@c{\egroup\CD@YA{missing \CD@yC
\space inserted after label}\CD@PE}\def\upper@label{\CD@oD\CD@yD6}\def
\lower@label{\def\positional@{\CD@@A\break@args}\CD@yD7}\def\middle@label{%
\CD@yD3}\CD@tG\CD@yE\CD@pD\CD@oD\def\CD@iF{\ifPositiveGradient\CD@tJ
\expandafter\upper@label\else\expandafter\lower@label\fi}\def\CD@iI{%
\ifPositiveGradient\CD@tJ\expandafter\lower@label\else\expandafter
\upper@label\fi}\def\positional@{\CD@gB{labels as positional arguments are
obsolete}\CD@yE\CD@tJ\expandafter\upper@label\else\expandafter\lower@label\fi
-}\def\CD@tD{\futurelet\CD@EH\switch@arg}\def\eat@space{\afterassignment
\CD@tD\let\CD@EH= }\def\CD@TF{\afterassignment\CD@xD\let\CD@EH= }\def\CD@BC{%
\get@round@pair\CD@uD}\def\CD@uD#1#2{\def\CD@WK{#1}\def\CD@aK{#2}\CD@tD}\def
\optional@{\let\CD@N\CD@tD\get@square@arg\CD@AE}\def\CD@JJ.{\CD@sC\CD@tD}\def
\CD@sC{\let\CD@iD\fill@dot\let\CD@jD\fill@dot\def\CD@MI{\let\CD@iD\dfdot\let
\CD@jD\dfdot}}\def\CD@MI{}\def\CD@@E#1,{\CD@nH#1,\begingroup\ifx\@name\CD@RD
\CD@FF\aftergroup\CD@e\fi\aftergroup\CD@jC\else\expandafter\def\expandafter
\CD@RF\expandafter{\csname\@name\endcsname}\expandafter\CD@vD\CD@RF\CD@KD\ifx
\CD@RF\empty\aftergroup\CD@pC\expandafter\aftergroup\csname\CD@FB\@name
\endcsname\expandafter\aftergroup\csname\CD@FB @\@name\endcsname\else\gdef
\CD@GE{#1}\CD@gB{\string\relax\space inserted before `[\CD@GE'}\message{(I was
trying to read this as a \CD@tA\ option.)}\aftergroup\CD@H\fi\fi\endgroup}%
\def\CD@vD#1#2\CD@KD{\def\CD@RF{#2}}\def\CD@jC{\let\CD@CH\CD@N\let\CD@N\relax
\CD@CH}\def\CD@H#1],{
\CD@jC\relax\def\CD@RF{#1}\ifx\CD@RF\empty\def\CD@RF{[\CD@GE]}%
\else\def\CD@RF{[\CD@GE,#1]}
\fi\CD@RF}\def\CD@pC#1#2{\ifx#2\CD@qK\ifx#1\CD@qK\CD@gB{option `\@name'
undefined}\else#1\fi\else\CD@FF\expandafter#2\CD@GK\CD@PK\else\CD@QK\fi\fi
\CD@DH}\CD@tG\CD@FF\CD@QK\CD@PK\def\CD@nH#1,{\CD@FF\ifx\CD@GK\CD@qK\CD@e\else
\expandafter\CD@oH\CD@GK,#1,(,),(,)[]%
\fi\fi\CD@FF\else\CD@mH#1==,\fi}\def\CD@e{\CD@gB{option `\@name' needs (x,y)
value}\CD@PK\let\@name\empty}\def\CD@mH#1=#2=#3,{\def\@name{#1}\def\CD@GK{#2}%
\def\CD@RF{#3}\ifx\CD@RF\empty\let\CD@GK\CD@qK\fi}%
\def\CD@oH#1(#2,#3)#4,(#5,#6)#7[]{\def\CD@GK{{#2}{#3}}\def\CD@RF{#1#4#5#6}%
\ifx\CD@RF\empty\def\CD@RF{#7}\ifx\CD@RF\empty\CD@e\fi\else\CD@e\fi}\def
\CD@FB{cds@}\let\CD@N\relax\def\CD@zD#1{\ifx\CD@GK\CD@qK\CD@gB{option `\@name
' needs a value}\else#1\CD@GK\relax\fi}\def\CD@BE#1#2{\ifx\CD@GK\CD@qK#1#2%
\relax\else#1\CD@GK\relax\fi}\def\cds@@showpair#1#2{\message{x=#1,y=#2}}\def
\cds@@diagonalbase#1#2{\edef\CD@ZK{#1}\edef\CD@bK{#2}}\def\CD@DI#1{\def\CD@CH
{#1}\CD@nF{@x}{cdps@#1}\ifx\CD@CH\empty\CD@f\CD@CH{cannot be used}\else\ifx
\CD@CH\relax\CD@f\CD@CH{unknown}\else\let\CD@IK\@x\fi\fi}\def\CD@f#1#2{\CD@gB
{PostScript translator `#1' #2}}\def\CD@PH{}\def\CD@PJ{\CD@fA\edef\CD@PH{%
\noexpand\CD@KB{\@name\space ignored within maths}}}\def\diagramstyle{\CD@cJ
\let\CD@N\relax\CD@CF\CD@AE\CD@AE}\CD@tG\CD@sE
\CD@SB\CD@RB\CD@tG\CD@qE\CD@EB\CD@DB\CD@tG\CD@oE\CD@pA\CD@oA\CD@tG\CD@iE
\CD@HA\CD@GA\CD@HA\CD@tG\CD@jE\CD@JA\CD@IA\CD@tG\CD@kE\CD@LA\CD@KA\CD@tG
\CD@EF\CD@DK\CD@CK\CD@tG\CD@rE\CD@JB\CD@IB\CD@tG\CD@mE\CD@gA\CD@fA\CD@tG
\CD@nE\CD@kA\CD@jA\CD@tG\CD@AF\CD@iG\CD@hG\CD@RC{cds@ }{}\CD@RC{cds@}{}\CD@RC
{cds@1em}{\CellSize1\CD@zC}\CD@RC{cds@1.5em}{\CellSize1.5\CD@zC}\CD@RC{cds@2%
em}{\CellSize2\CD@zC}\CD@RC{cds@2.5em}{\CellSize2.5\CD@zC}\CD@RC{cds@3em}{%
\CellSize3\CD@zC}\CD@RC{cds@3.5em}{\CellSize3.5\CD@zC}\CD@RC{cds@4em}{%
\CellSize4\CD@zC}\CD@RC{cds@4.5em}{\CellSize4.5\CD@zC}\CD@RC{cds@5em}{%
\CellSize5\CD@zC}\CD@RC{cds@6em}{\CellSize6\CD@zC}\CD@RC{cds@7em}{\CellSize7%
\CD@zC}\CD@RC{cds@8em}{\CellSize8\CD@zC}\def\cds@abut{\MapsAbut\dimen1\z@
\dimen5\z@}\def\cds@alignlabels{\CD@IA\CD@KA}\def\cds@amstex{\ifincommdiag
\CD@O\else\def\CD{\diagram[amstex]}
\fi\CD@T\catcode`\@\active}\def\cds@b{\let\CD@dB\CD@bB}\def\cds@balance{\let
\CD@hA\CD@AA}\let\cds@bottom\cds@b\def\cds@center{\cds@vcentre\cds@nobalance}%
\let\cds@centre\cds@center\def\cds@centerdisplay{\CD@HA\CD@PJ\cds@balance}%
\let\cds@centredisplay\cds@centerdisplay\def\cds@crab{\CD@BE\CD@DC{.5%
\PileSpacing}}\CD@RC{cds@crab-}{\CD@DC-.5\PileSpacing}\CD@RC{cds@crab+}{%
\CD@DC.5\PileSpacing}\CD@RC{cds@crab++}{\CD@DC1.5\PileSpacing}\CD@RC{cds@crab%
--}{\CD@DC-1.5\PileSpacing}\def\cds@defaultsize{\CD@BE{\let\CD@QC}{3em}\CD@NJ
}\def\cds@displayoneliner{\CD@DB}\let\cds@dotted\CD@sC\def\cds@dpi{\CD@RJ{1%
truein}}\def\cds@dpm{\CD@RJ{100truecm}}\let\CD@XA\CD@qK\def\cds@eqno{\let
\CD@XA\CD@GK\let\CD@EJ\empty}\def\cds@fixed{\CD@qA}\CD@tG\CD@fE\CD@J\CD@I\def
\cds@flushleft{\CD@I\CD@GA\CD@PJ\cds@nobalance\CD@BE\CD@nA\CD@nA}\def\cds@gap
{\CD@AJ\setbox3=\null\ht3=\CD@tI\dp3=\CD@sI\CD@BE{\wd3=}\MapShortFall} \def
\cds@grid{\ifx\CD@GK\CD@qK\let\h@grid\relax\let\v@grid\relax\else\CD@nF{%
h@grid}{cdgh@\CD@GK}\CD@nF{v@grid}{cdgv@\CD@GK}\ifx\h@grid\relax\CD@gB{%
unknown grid `\CD@GK'}\else\CD@WB\fi\fi}\let\h@grid\relax\let\v@grid\relax
\def\cds@gridx{\ifx\CD@GK\CD@qK\else\cds@grid\fi\let\CD@CH\h@grid\let\h@grid
\v@grid\let\v@grid\CD@CH}\def\cds@h{\CD@zD\DiagramCellHeight}\def\cds@hcenter
{\let\CD@hA\CD@aA}\let\cds@hcentre\cds@hcenter\def\cds@heads{\CD@BE{\let
\CD@sJ}\CD@sJ\CD@@J\CD@vE\else\ifx\CD@sJ\CD@eF\else\CD@MC\fi\fi}\let
\cds@height\cds@h\let\cds@hmiddle\cds@balance\def\cds@htriangleheight{\CD@BE
\DiagramCellHeight\DiagramCellHeight\DiagramCellWidth1.73205%
\DiagramCellHeight}\def\cds@htrianglewidth{\CD@BE\DiagramCellWidth
\DiagramCellWidth\DiagramCellHeight.57735\DiagramCellWidth}\CD@tG\CD@zE\CD@eE
\CD@dE\CD@eE\def\cds@hug{\CD@eE} \def\cds@inline{\CD@gA\let\CD@PH\empty}\def
\cds@inlineoneliner{\CD@EB}\CD@RC{cds@l>}{\CD@zD{\let\CD@RG}\dimen2=\CD@RG}%
\def\cds@labelstyle{\CD@zD{\let\labelstyle}}\def\cds@landscape{\CD@kA}\def
\cds@large{\CellSize5\CD@zC}\let\CD@EJ\empty\def\CD@FJ{\refstepcounter{%
equation}\def\CD@XA{\hbox{\@eqnnum}}}\def\cds@LaTeXeqno{\let\CD@EJ\CD@FJ}\def
\cds@lefteqno{\CD@pA}\def\cds@leftflush{\cds@flushleft\CD@J}\def
\cds@leftshortfall{\CD@zD{\dimen1 }}\def\cds@lowershortfall{%
\ifPositiveGradient\cds@leftshortfall\else\cds@rightshortfall\fi}\def
\cds@loose{\CD@VB}\def\cds@midhshaft{\CD@JA}\def\cds@midshaft{\CD@JA}\def
\cds@midvshaft{\CD@LA}\def\cds@moreoptions{\CD@@A}\let\cds@nobalance
\cds@hcenter\def\cds@nohcheck{\CD@HH}\def\cds@nohug{\CD@dE} \def
\cds@nooptions{\def\CD@aC{\CD@WD}}\let\cds@noorigin\cds@nobalance\def
\cds@nopixel{\CD@@I4\CD@XH\CD@cJ}\def\cds@UO{\CD@oK\global\let\CD@n\empty}%
\def\cds@UglyObsolete{\cds@UO\let\cds@PS\empty}\def\CD@rK#1{\CD@gB{option `#1%
' renamed as `UglyObsolete'}}\def\cds@noPostScript{\CD@rK{noPostScript}}\def
\cds@noPS{\CD@rK{noPostScript}}\def\cds@notextflow{\CD@RB}\def\cds@noTPIC{%
\CD@CK}\def\cds@objectstyle{\CD@zD{\let\objectstyle}}\def\cds@origin{\let
\CD@hA\CD@iB}\def\cds@p{\CD@zD\PileSpacing}\let\cds@pilespacing\cds@p\def
\cds@pixelsize{\CD@zD\CD@@I\CD@gI}\def\cds@portrait{\CD@jA}\def
\cds@PostScript{\CD@nK\global\let\CD@n\empty\CD@BE\CD@DI\empty}\def\cds@PS{%
\CD@nK\global\let\CD@n\empty}\CD@GF\CD@n{\typeout{\CD@tA: try the PostScript
option for better results}}\def\cds@repositionpullbacks{\let\make@pbk\CD@fH
\let\CD@qH\CD@pH}\def\cds@righteqno{\CD@oA}\def\cds@rightshortfall{\CD@zD{%
\dimen5 }}\def\cds@ruleaxis{\CD@zD{\let\axisheight}}\def\cds@cmex{\let\CD@GG
\CD@sB\let\CD@QJ\CD@CJ}\def\cds@s{\cds@height\DiagramCellWidth
\DiagramCellHeight}\def\cds@scriptlabels{\let\labelstyle\scriptstyle}\def
\cds@shortfall{\CD@zD\MapShortFall\dimen1\MapShortFall\dimen5\MapShortFall}%
\def\cds@showfirstpass{\CD@BE{\let\CD@nD}\z@}\def\cds@silent{\def\CD@KB##1{}%
\def\CD@gB##1{}}\let\cds@size\cds@s\def\cds@small{\CellSize2\CD@zC}\def
\cds@snake{\CD@BE\CD@eJ\z@}\def\cds@t{\let\CD@dB\CD@fB}\def\cds@textflow{%
\CD@SB\CD@PJ}\def\cds@thick{\let\CD@rF\tenlnw\CD@LF\CD@NC\CD@BE\MapBreadth{2%
\CD@LF}\CD@@J}\def\cds@thin{\let\CD@rF\tenln\CD@BE\MapBreadth{\CD@NC}\CD@@J}%
\def\cds@tight{\CD@WB}\let\cds@top\cds@t\def\cds@TPIC{\CD@DK}\def
\cds@uppershortfall{\ifPositiveGradient\cds@rightshortfall\else
\cds@leftshortfall\fi}\def\cds@vcenter{\let\CD@dB\CD@cB}\let\cds@vcentre
\cds@vcenter\def\cds@vtriangleheight{\CD@BE\DiagramCellHeight
\DiagramCellHeight\DiagramCellWidth.577035\DiagramCellHeight}\def
\cds@vtrianglewidth{\CD@BE\DiagramCellWidth\DiagramCellWidth
\DiagramCellHeight1.73205\DiagramCellWidth}\def\cds@vmiddle{\let\CD@dB\CD@eB}%
\def\cds@w{\CD@zD\DiagramCellWidth}\let\cds@width\cds@w\def\diagram{\relax
\protect\CD@bC}\def\enddiagram{\protect\CD@SG}\def\CD@bC{\CD@g\CD@uI
\incommdiagtrue\edef\CD@wI{\the\CD@NB}\global\CD@NB\z@\boxmaxdepth\maxdimen
\everycr{}\CD@sK\everymath{}\everyhbox{}\ifx\pdfsyncstop\CD@qK\else
\pdfsyncstop\fi\CD@aC}\def\CD@aC{\CD@y\let\CD@N\CD@ZC\CD@CF\CD@AE\CD@WD}\def
\CD@ZC{\CD@gE\expandafter\CD@aC\else\expandafter\CD@WD\fi}\def\CD@WD{\let
\CD@EH\relax\CD@nE\CD@vE\else\CD@hK\else\CD@KB{landscape ignored without
PostScript}\CD@jA\fi\fi\fi\CD@EJ\setbox2=\vbox\bgroup\CD@JF\CD@VD}\def\CD@cH{%
\CD@nE\CD@fB\else\CD@dB\fi\CD@hA\nointerlineskip\setbox0=\null\ht0-\CD@pI\dp0%
\CD@pI\wd0\CD@kI\box0 \global\CD@QA\CD@kF\global\CD@yA\CD@XB\ifx\CD@NK\CD@qK
\global\CD@RA\CD@kF\else\global\CD@RA\CD@NK\fi\egroup\CD@zF\CD@nE\setbox2=%
\hbox to\dp2{\vrule height\wd2 depth\CD@QA width\z@\global\CD@QA\ht2\ht2\z@
\dp2\z@\wd2\z@\CD@hK\CD@tK{q 0 1 -1 0 0 0 cm}\else\global\CD@iG\CD@IK{0 1
bturn}\fi\box2\CD@gK\hss}\CD@DB\fi\ifnum\CD@yA=1 \else\CD@DB\fi\global
\@ignorefalse\CD@mE\leavevmode\fi\ifvmode\CD@TA\else\ifmmode\CD@PH\CD@GI\else
\CD@qE\CD@gA\fi\ifinner\CD@gA\fi\CD@mE\CD@GI\else\CD@sE\CD@QB\else\CD@TA\fi
\fi\fi\fi\CD@dD}\def\CD@dD{\global\CD@NB\CD@wI\relax\CD@xE\global\CD@ID\else
\aftergroup\CD@mC\fi\if@ignore\aftergroup\ignorespaces\fi\CD@wC\ignorespaces}%
\def\CD@fB{\advance\CD@pI\dimen1\relax}\def\CD@eB{\advance\CD@pI.5\dimen1%
\relax}\def\CD@bB{}\def\CD@cB{\CD@fB\advance\CD@pI\CD@YB\divide\CD@pI2
\advance\CD@pI-\axisheight\relax}\def\CD@aA{}\def\CD@iB{\CD@kF\z@}\def\CD@AA{%
\ifdim\dimen2>\CD@kF\CD@kF\dimen2 \else\dimen2\CD@kF\CD@kI\dimen0 \advance
\CD@kI\dimen2 \fi}\def\CD@QB{\skip0\z@\relax\loop\skip1\lastskip\ifdim\skip1>%
\z@\unskip\advance\skip0\skip1 \repeat\vadjust{\prevdepth\dp\strutbox\penalty
\predisplaypenalty\vskip\abovedisplayskip\CD@UA\penalty\postdisplaypenalty
\vskip\belowdisplayskip}\ifdim\skip0=\z@\else\hskip\skip0 \global\@ignoretrue
\fi}\def\CD@TA{\CD@LG\kern-\displayindent\CD@UA\CD@LG\global\@ignoretrue}\def
\CD@UA{\hbox to\hsize{\CD@fE\ifdim\CD@RA=\z@\else\advance\CD@QA-\CD@RA\setbox
2=\hbox{\kern\CD@RA\box2}\fi\fi\setbox1=\hbox{\ifx\CD@XA\CD@qK\else\CD@k
\CD@XA\CD@ND\fi}\CD@oE\CD@iE\else\advance\CD@QA\wd1 \fi\wd1\z@\box1 \fi\dimen
0\wd2 \advance\dimen0\wd1 \advance\dimen0-\hsize\ifdim\dimen0>-\CD@nA\CD@HA
\fi\advance\dimen0\CD@QA\ifdim\dimen0>\z@\CD@KB{wider than the page by \the
\dimen0 }\CD@HA\fi\CD@iE\hss\else\CD@V\CD@QA\CD@nA\fi\CD@GI\hss\kern-\wd1\box
1 }}\def\CD@GI{\CD@AF\CD@@F\else\CD@SC\global\CD@hG\fi\fi\kern\CD@QA\box2 }%
\CD@tG\CD@wE\CD@YC\CD@XC\def\CD@JF{\CD@cJ\ifdim\DiagramCellHeight=-\maxdimen
\DiagramCellHeight\CD@QC\fi\ifdim\DiagramCellWidth=-\maxdimen
\DiagramCellWidth\CD@QC\fi\global\CD@XC\CD@IF\let\CD@FE\empty\let\CD@z\CD@Q
\let\overprint\CD@eH\let\CD@s\CD@rJ\let\enddiagram\CD@ED\let\\\CD@cC\let\par
\CD@jH\let\CD@MD\empty\let\switch@arg\CD@PB\let\shift\CD@iA\baselineskip
\DiagramCellHeight\lineskip\z@\lineskiplimit\z@\mathsurround\z@\tabskip\z@
\CD@OB}\def\CD@VD{\penalty-123 \begingroup\CD@jA\aftergroup\CD@K\halign
\bgroup\global\advance\CD@NB1 \vadjust{\penalty1}\global\CD@FA\z@\CD@OB\CD@j#%
#\CD@DD\CD@Q\CD@Q\CD@OI\CD@j##\CD@DD\cr}\def\CD@ED{\CD@MD\CD@GD\crcr\egroup
\global\CD@JD\endgroup}\def\CD@j{\global\advance\CD@FA1 \futurelet\CD@EH\CD@i
}\def\CD@i{\ifx\CD@EH\CD@DD\CD@tJ\hskip1sp plus 1fil \relax\let\CD@DD\relax
\CD@vI\else\hfil\CD@k\objectstyle\let\CD@FE\CD@d\fi}\def\CD@DD{\CD@MD\relax
\CD@yI\CD@vI\global\CD@QA\CD@iA\penalty-9993 \CD@ND\hfil\null\kern-2\CD@QA
\null}\def\CD@cC{\cr}\def\across#1{\span\omit\mscount=#1 \global\advance
\CD@FA\mscount\global\advance\CD@FA\m@ne\CD@sF\ifnum\mscount>2 \CD@fJ\repeat
\ignorespaces}\def\CD@fJ{\relax\span\omit\advance\mscount\m@ne}\def\CD@qJ{%
\ifincommdiag\ifx\CD@iD\@fillh\ifx\CD@jD\@fillh\ifdim\dimen3>\z@\else\ifdim
\dimen2>93\CD@@I\ifdim\dimen2>18\p@\ifdim\CD@LF>\z@\count@\CD@bJ\advance
\count@\m@ne\ifnum\count@<\z@\count@20\let\CD@aJ\CD@uJ\fi\xdef\CD@bJ{\the
\count@}\fi\fi\fi\fi\fi\fi\fi}\def\CD@cG#1{\vrule\horizhtdp width#1\dimen@
\kern2\dimen@}\def\CD@uJ{\rlap{\dimen@\CD@@I\CD@V\dimen@{.182\p@}\CD@zH
\dimen@\advance\CD@tI\dimen@\CD@cG0\CD@cG0\CD@cG2\CD@cG6\CD@cG6\CD@cG2\CD@cG0%
\CD@cG0\CD@cG2\CD@cG6\CD@cG0\CD@cG0\CD@cG2\CD@cG2\CD@cG6\CD@cG0\CD@cG0\CD@cG2%
\CD@cG6\CD@cG2\CD@cG2\CD@cG0\CD@cG0}}\def\CD@bJ{10}\def\CD@aJ{}\def\CD@XD{%
\CD@gE\CD@TB\fi\CD@x\CD@WF\CD@HI}\def\CD@x{\CD@QJ\CD@DC\CD@MJ\ifdim\CD@DC=\z@
\else\CD@pF\CD@DC\fi\ifvoid3 \setbox3=\null\ht3\CD@tI\dp3\CD@sI\else\CD@V{\ht
3}\CD@tI\CD@V{\dp3}\CD@sI\fi\dimen3=.5\wd3 \ifdim\dimen3=\z@\CD@tE\else\dimen
3-\CD@XH\fi\else\CD@TB\fi\CD@V{\dimen2}{\wd7}\CD@V{\dimen2}{\wd6}\CD@qJ
\advance\dimen2-2\dimen3 \dimen4.5\dimen2 \dimen2\dimen4 \advance\dimen2%
\CD@eJ\advance\dimen4-\CD@eJ\advance\dimen2-\wd1 \advance\dimen4-\wd5 \ifvoid
2 \else\CD@V{\ht3}{\ht2}\CD@V{\dp3}{\dp2}\CD@V{\dimen2}{\wd2}\fi\ifvoid4 \else
\CD@V{\ht3}{\ht4}\CD@V{\dp3}{\dp4}\CD@V{\dimen4}{\wd4}\fi\advance\skip2\dimen
2 \advance\skip4\dimen4 \CD@tE\advance\skip2\skip4 \dimen0\dimen5 \advance
\dimen0\wd5 \skip3-\skip4 \advance\skip3-\dimen0 \let\CD@jD\empty\else\skip3%
\z@\relax\dimen0\z@\fi}\def\CD@WF{\offinterlineskip\lineskip.2\CD@zC\ifvoid6
\else\setbox3=\vbox{\hbox to2\dimen3{\hss\box6\hss}\box3}\fi\ifvoid7 \else
\setbox3=\vtop{\box3 \hbox to2\dimen3{\hss\box7\hss}}\fi}\def\CD@HI{\kern
\dimen1 \box1 \CD@aJ\CD@iD\hskip\skip2 \kern\dimen0 \ifincommdiag\CD@jE
\penalty1\fi\kern\dimen3 \penalty\CD@GB\hskip\skip3 \null\kern-\dimen3 \else
\hskip\skip3 \fi\box3 \CD@jD\hskip\skip4 \box5 \kern\dimen5}\def\CD@MF{\ifnum
\CD@LH>\CD@TC\CD@V{\dimen1}\objectheight\CD@V{\dimen5}\objectheight\else\CD@V
{\dimen1}\objectwidth\CD@V{\dimen5}\objectwidth\fi}\def\CD@Y{\begingroup
\ifdim\dimen7=\z@\kern\dimen8 \else\ifdim\dimen6=\z@\kern\dimen9 \else\dimen5%
\dimen6 \dimen6\dimen9 \CD@KJ\dimen4\dimen2 \CD@dG{\dimen4}\dimen6\dimen5
\dimen7\dimen8 \CD@KJ\CD@iC{\dimen2}\ifdim\dimen2<\dimen4 \kern\dimen2 \else
\kern\dimen4 \fi\fi\fi\endgroup}\def\CD@jJ{\CD@JI\setbox\z@\hbox{\lower
\axisheight\hbox to\dimen2{\CD@DF\ifPositiveGradient\dimen8\ht\CD@MH\dimen9%
\CD@mI\else\dimen8\dp3 \dimen9\dimen1 \fi\else\dimen8 \ifPositiveGradient
\objectheight\else\z@\fi\dimen9\objectwidth\fi\advance\dimen8
\ifPositiveGradient-\fi\axisheight\CD@Y\unhbox\z@\CD@DF\ifPositiveGradient
\dimen8\dp3 \dimen9\dimen0 \else\dimen8\ht\CD@MH\dimen9\CD@mF\fi\else\dimen8
\ifPositiveGradient\z@\else\objectheight\fi\dimen9\objectwidth\fi\advance
\dimen8 \ifPositiveGradient\else-\fi\axisheight\CD@Y}}}\def\CD@bD{\dimen6
\CD@aK\DiagramCellHeight\dimen7 \CD@WK\DiagramCellWidth\CD@jJ
\ifPositiveGradient\advance\dimen7-\CD@ZK\DiagramCellWidth\else\dimen7 \CD@ZK
\DiagramCellWidth\dimen6\z@\fi\advance\dimen6-\CD@bK\DiagramCellHeight\CD@mK
\setbox0=\rlap{\kern-\dimen7 \lower\dimen6\box\z@}\ht0\z@\dp0\z@\raise
\axisheight\box0 }\def\CD@mK{\setbox0\hbox{\ht\z@\z@\dp\z@\z@\wd\z@\z@\CD@hK
\expandafter\CD@tK{q \CD@eK\space\CD@lK\space\CD@kK\space\CD@eK\space0 0 cm}%
\else\global\CD@iG\CD@eD{\the\CD@TC\space\ifPositiveGradient\else-\fi\the
\CD@LH\space bturn}\fi\box\z@\CD@gK}}\def\CD@vB{\advance\CD@hF-\CD@mI\CD@wJ
\CD@hF\advance\CD@wJ\CD@hI\ifvoid\CD@sH\ifdim\CD@wJ<.1em\ifnum\CD@gD=\@m\else
\CD@aG h\CD@wJ<.1em:objects overprint:\CD@FA\CD@gD\fi\fi\else\ifhbox\CD@sH
\CD@SK\else\CD@TK\fi\advance\CD@wJ\CD@mI\CD@bH{-\CD@mI}{\box\CD@sH}{\CD@wJ}%
\z@\fi\CD@hF-\CD@mF\CD@gD\CD@FA\CD@hI\z@}\def\CD@SK{\setbox\CD@sH=\hbox{%
\unhbox\CD@sH\unskip\unpenalty}\setbox\CD@tH=\hbox{\unhbox\CD@tH\unskip
\unpenalty}\setbox\CD@sH=\hbox to\CD@wJ{\CD@OA\wd\CD@sH\unhbox\CD@sH\CD@PA
\lastkern\unkern\ifdim\CD@PA=\z@\CD@UB\advance\CD@OA-\wd\CD@tH\else\CD@TB\fi
\ifnum\lastpenalty=\z@\else\CD@JA\unpenalty\fi\kern\CD@PA\ifdim\CD@hF<\CD@OA
\CD@JA\fi\ifdim\CD@hI<\wd\CD@tH\CD@JA\fi\CD@jE\CD@hI\CD@wJ\advance\CD@hI-%
\CD@OA\advance\CD@hI\wd\CD@tH\ifdim\CD@hI<2\wd\CD@tH\CD@aG h\CD@hI<2\wd\CD@tH
:arrow too short:\CD@FA\CD@gD\fi\divide\CD@hI\tw@\CD@hF\CD@wJ\advance\CD@hF-%
\CD@hI\fi\CD@tE\kern-\CD@hI\fi\hbox to\CD@hI{\unhbox\CD@tH}\CD@HG}}\CD@tG
\ifinpile\inpiletrue\inpilefalse\inpilefalse\def\pile{\protect\CD@UJ\protect
\CD@uH}\def\CD@uH#1{\CD@l#1\CD@QD}\def\CD@UJ{\CD@nB{pile}\setbox0=\vtop
\bgroup\aftergroup\CD@lD\inpiletrue\let\CD@FE\empty\let\pile\CD@KF\let\CD@QD
\CD@PD\let\CD@GD\CD@FD\CD@yH\baselineskip.5\PileSpacing\lineskip.1\CD@zC
\relax\lineskiplimit\lineskip\mathsurround\z@\tabskip\z@\let\\\CD@wH}\def
\CD@l{\CD@DE\CD@YF\empty\halign\bgroup\hfil\CD@k\let\CD@FE\CD@d\let\\\CD@vH##%
\CD@MD\CD@ND\hfil\CD@Q\CD@R##\cr}\CD@rG\CD@NE{pile only allows one column.}%
\CD@rG\CD@UE{you left it out!}\def\CD@R{\CD@QD\CD@Q\relax\CD@YA{missing \CD@yC
\space inserted after \string\pile}\CD@NE}\def\CD@PD{\CD@MD\crcr\egroup
\egroup}\def\CD@GD{\CD@MD}\def\CD@FD{\CD@MD\relax\CD@QD\CD@YA{missing \CD@yC
\space inserted between \string\pile\space and \CD@HD}\CD@UE}\def\CD@QD{%
\CD@MD}\def\CD@lD{\vbox{\dimen1\dp0 \unvbox0 \setbox0=\lastbox\advance\dimen1%
\dp0 \nointerlineskip\box0 \nointerlineskip\setbox0=\null\dp0.5\dimen1\ht0-%
\dp0 \box0}\ifincommdiag\CD@tJ\penalty-9998 \fi\xdef\CD@YF{pile}}\def\CD@vH{%
\cr}\def\CD@wH{\noalign{\skip@\prevdepth\advance\skip@-\baselineskip
\prevdepth\skip@}}\def\CD@KF#1{#1}\def\CD@TK{\setbox\CD@sH=\vbox{\unvbox
\CD@sH\setbox1=\lastbox\setbox0=\box\voidb@x\CD@tF\setbox\CD@sH=\lastbox
\ifhbox\CD@sH\CD@rC\repeat\unvbox0 \global\CD@QA\CD@ZE}\CD@ZE\CD@QA}\def
\CD@rC{\CD@jE\setbox\CD@sH=\hbox{\unhbox\CD@sH\unskip\setbox\CD@sH=\lastbox
\unskip\unhbox\CD@sH}\ifdim\CD@wJ<\wd\CD@sH\CD@aG h\CD@wJ<\wd\CD@sH:arrow in
pile too short:\CD@FA\CD@gD\else\setbox\CD@sH=\hbox to\CD@wJ{\unhbox\CD@sH}%
\fi\else\CD@gJ\fi\setbox0=\vbox{\box\CD@sH\nointerlineskip\ifvoid0 \CD@tJ\box
1 \else\vskip\skip0 \unvbox0 \fi}\skip0=\lastskip\unskip}\def\CD@gJ{\penalty7
\noindent\unhbox\CD@sH\unskip\setbox\CD@sH=\lastbox\unskip\unhbox\CD@sH
\endgraf\setbox\CD@tH=\lastbox\unskip\setbox\CD@tH=\hbox{\CD@JG\unhbox\CD@tH
\unskip\unskip\unpenalty}\ifcase\prevgraf\cd@shouldnt P\or\ifdim\CD@wJ<\wd
\CD@tH\CD@aG h\CD@wJ<\wd\CD@sH:object in pile too wide:\CD@FA\CD@gD\setbox
\CD@sH=\hbox to\CD@wJ{\hss\unhbox\CD@tH\hss}\else\setbox\CD@sH=\hbox to\CD@wJ
{\hss\kern\CD@hF\unhbox\CD@tH\kern\CD@hI\hss}\fi\or\setbox\CD@sH=\lastbox
\unskip\CD@SK\else\cd@shouldnt Q\fi\unskip\unpenalty}\def\CD@cD{\CD@MJ\ifvoid
3 \setbox3=\null\ht3\axisheight\dp3-\ht3 \dimen3.5\CD@LF\else\dimen4\dp3
\dimen3.5\wd3 \setbox3=\CD@GG{\box3}\dp3\dimen4 \ifdim\ht3=-\dp3 \else\CD@TB
\fi\fi\dimen0\dimen3 \advance\dimen0-.5\CD@LF\setbox0\null\ht0\ht3\dp0\dp3\wd
0\wd3 \ifvoid6\else\setbox6\hbox{\unhbox6\kern\dimen0\kern2pt}\dimen0\wd6 \fi
\ifvoid7\else\setbox7\hbox{\kern2pt\kern\dimen3\unhbox7}\dimen3\wd7 \fi
\setbox3\hbox{\ifvoid6\else\kern-\dimen0\unhbox6\fi\unhbox3 \ifvoid7\else
\unhbox7\kern-\dimen3\fi}\ht3\ht0\dp3\dp0\wd3\wd0 \CD@tE\dimen4=\ht\CD@MH
\advance\dimen4\dp5 \advance\dimen4\dimen1 \let\CD@jD\empty\else\dimen4\ht3
\fi\setbox0\null\ht0\dimen4 \offinterlineskip\setbox8=\vbox spread2ex{\kern
\dimen5 \box1 \CD@iD\vfill\CD@tE\else\kern\CD@eJ\fi\box0}\ht8=\z@\setbox9=%
\vtop spread2ex{\kern-\ht3 \kern-\CD@eJ\box3 \CD@jD\vfill\box5 \kern\dimen1}%
\dp9=\z@\hskip\dimen0plus.0001fil \box9 \kern-\CD@LF\box8 \CD@kE\penalty2 \fi
\CD@tE\penalty1 \fi\kern\PileSpacing\kern-\PileSpacing\kern-.5\CD@LF\penalty
\CD@GB\null\kern\dimen3}\def\CD@cI{\ifhbox\CD@VA\CD@KB{clashing verticals}\ht
\CD@MH.5\dp\CD@VA\dp\CD@MH-\ht5 \CD@yB\ht\CD@MH\z@\dp\CD@MH\z@\fi\dimen1\dp
\CD@VA\CD@xA\prevgraf\unvbox\CD@VA\CD@wA\lastpenalty\unpenalty\setbox\CD@VA=%
\null\setbox\CD@lI=\hbox{\CD@JG\unhbox\CD@lI\unskip\unpenalty\dimen0\lastkern
\unkern\unkern\unkern\kern\dimen0 \CD@HG}\setbox\CD@lF=\hbox{\unhbox\CD@lF
\dimen0\lastkern\unkern\unkern\global\CD@QA\lastkern\unkern\kern\dimen0 }%
\CD@tF\ifnum\CD@xA>4 \CD@zI\repeat\unskip\unskip\advance\CD@mF.5\wd\CD@VA
\advance\CD@mF\wd\CD@lF\advance\CD@mI.5\wd\CD@VA\advance\CD@mI\wd\CD@lI\ifnum
\CD@FA=\CD@lA\CD@OA.5\wd\CD@VA\edef\CD@NK{\the\CD@OA}\fi\setbox\CD@VA=\hbox{%
\kern-\CD@mF\box\CD@lF\unhbox\CD@VA\box\CD@lI\kern-\CD@mI\penalty\CD@wA
\penalty\CD@NB}\ht\CD@VA\dimen1 \dp\CD@VA\z@\wd\CD@VA\CD@tB\CD@vB}\def\CD@zI{%
\ifdim\wd\CD@lF<\CD@QA\setbox\CD@lF=\hbox to\CD@QA{\CD@JG\unhbox\CD@lF}\fi
\advance\CD@xA\m@ne\setbox\CD@VA=\hbox{\box\CD@lF\unhbox\CD@VA}\unskip\setbox
\CD@lF=\lastbox\setbox\CD@lF=\hbox{\unhbox\CD@lF\unskip\unpenalty\dimen0%
\lastkern\unkern\unkern\global\CD@QA\lastkern\unkern\kern\dimen0 }}\def\CD@yB
{\dimen1\dp\CD@VA\ifhbox\CD@VA\CD@xB\else\CD@zB\fi\setbox\CD@VA=\vbox{%
\penalty\CD@NB}\dp\CD@VA-\dp\CD@MH\wd\CD@VA\CD@tB}\def\CD@zB{\unvbox\CD@VA
\CD@wA\lastpenalty\unpenalty\ifdim\dimen1<\ht\CD@MH\CD@aG v\dimen1<\ht\CD@MH:%
rows overprint:\CD@NB\CD@wA\fi}\def\CD@xB{\dimen0=\ht\CD@VA\setbox\CD@VA=%
\hbox\bgroup\advance\dimen1-\ht\CD@MH\unhbox\CD@VA\CD@xA\lastpenalty
\unpenalty\CD@wA\lastpenalty\unpenalty\global\CD@RA-\lastkern\unkern\setbox0=%
\lastbox\CD@tF\setbox\CD@VA=\hbox{\box0\unhbox\CD@VA}\setbox0=\lastbox\ifhbox
0 \CD@kJ\repeat\global\CD@SA-\lastkern\unkern\global\CD@QA\CD@JK\unhbox\CD@VA
\egroup\CD@JK\CD@QA\CD@bH{\CD@SA}{\box\CD@VA}{\CD@RA}{\dimen1}}\def\CD@kJ{%
\setbox0=\hbox to\wd0\bgroup\unhbox0 \unskip\unpenalty\dimen7\lastkern\unkern
\ifnum\lastpenalty=1 \unpenalty\CD@UB\else\CD@TB\fi\ifnum\lastpenalty=2
\unpenalty\dimen2.5\dimen0\advance\dimen2-.5\dimen1\advance\dimen2-%
\axisheight\else\dimen2\z@\fi\setbox0=\lastbox\dimen6\lastkern\unkern\setbox1%
=\lastbox\setbox0=\vbox{\unvbox0 \CD@tE\kern-\dimen1 \else\ifdim\dimen2=\z@
\else\kern\dimen2 \fi\fi}\ifdim\dimen0<\ht0 \CD@aG v\dimen0<\ht0:upper part of
vertical too short:{\CD@tE\CD@NB\else\CD@wA\fi}\CD@xA\else\setbox0=\vbox to%
\dimen0{\unvbox0}\fi\setbox1=\vtop{\unvbox1}\ifdim\dimen1<\dp1 \CD@aG v\dimen
1<\dp1:lower part of vertical too short:\CD@NB\CD@wA\else\setbox1=\vtop to%
\dimen1{\ifdim\dimen2=\z@\else\kern-\dimen2 \fi\unvbox1 }\fi\box1 \kern\dimen
6 \box0 \kern\dimen7 \CD@HG\global\CD@QA\CD@JK\egroup\CD@JK\CD@QA\relax}%
\countdef\CD@u=14 \newcount\CD@CA\newcount\CD@XB\newcount\CD@NB\let\CD@LB
\insc@unt\newcount\CD@FA\newcount\CD@lA\let\CD@mA\CD@XB\newcount\CD@MB\CD@tG
\CD@DF\CD@bI\CD@aI\CD@aI\def\CD@nD{-1}\def\CD@K{\CD@t\ifnum\CD@nD<\z@\else
\begingroup\scrollmode\showboxdepth\CD@nD\showboxbreadth\maxdimen\showlists
\endgroup\fi\CD@bI\CD@zF\CD@CA=\CD@u\advance\CD@CA1 \CD@XB=\CD@CA\ifnum\CD@NB
=1 \CD@JA\fi\advance\CD@XB\CD@NB\dimen1\z@\skip0\z@\count@=\insc@unt\advance
\count@\CD@u\divide\count@2 \ifnum\CD@XB>\count@\CD@KB{The diagram has too
many rows! It can't be reformatted.}\else\CD@NG\CD@WI\fi\CD@cH}\def\CD@NG{%
\CD@NB\CD@CA\CD@uF\ifnum\CD@NB<\CD@XB\setbox\CD@NB\box\voidb@x\advance\CD@NB1%
\relax\repeat\CD@NB\CD@CA\skip\z@\z@\CD@uF\CD@GB\lastpenalty\unpenalty\ifnum
\CD@GB>\z@\CD@KE\repeat\ifnum\CD@GB=-123 \CD@tJ\unpenalty\else\cd@shouldnt D%
\fi\ifx\v@grid\relax\else\CD@NB\CD@XB\advance\CD@NB\m@ne\expandafter\CD@VJ
\v@grid\fi\CD@MB\CD@mA\CD@tB\z@\CD@XG\ifx\h@grid\relax\else\expandafter\CD@LJ
\h@grid\fi\count@\CD@XB\advance\count@\m@ne\CD@YB\ht\count@}\def\CD@KE{%
\ifcase\CD@GB\or\CD@MG\else\CD@uA-\lastpenalty\unpenalty\CD@vA\lastpenalty
\unpenalty\setbox0=\lastbox\CD@WG\fi\CD@wD}\def\CD@wD{\skip1\lastskip\unskip
\advance\skip0\skip1 \ifdim\skip1=\z@\else\expandafter\CD@wD\fi}\def\CD@MG{%
\setbox0=\lastbox\CD@pI\dp0 \advance\CD@pI\skip\z@\skip\z@\z@\advance\CD@NF
\CD@pI\CD@uE\ifnum\CD@NB>\CD@CA\CD@NF\DiagramCellHeight\CD@pI\CD@NF\advance
\CD@pI-\CD@qI\fi\fi\CD@qI\ht0 \CD@NF\CD@qI\setbox\CD@NB\hbox{\unhbox\CD@NB
\unhbox0}\dp\CD@NB\CD@pI\ht\CD@NB\CD@qI\advance\CD@NB1 }\def\CD@WG{\ifnum
\CD@uA<\z@\advance\CD@uA\CD@XB\ifnum\CD@uA<\CD@CA\CD@UG\else\CD@OA\dp\CD@uA
\CD@PA\ht\CD@uA\setbox\CD@uA\hbox{\box\z@\penalty\CD@vA\penalty\CD@GB\unhbox
\CD@uA}\dp\CD@uA\CD@OA\ht\CD@uA\CD@PA\fi\else\CD@UG\fi}\def\CD@UG{\CD@KB{%
diagonal goes outside diagram (lost)}}\def\CD@fI{\advance\CD@uA\CD@XB\ifnum
\CD@uA<\CD@CA\CD@UG\else\ifnum\CD@uA=\CD@NB\CD@VG\else\ifnum\CD@uA>\CD@NB
\cd@shouldnt M\else\CD@OA\dp\CD@uA\CD@PA\ht\CD@uA\setbox\CD@uA\hbox{\box\z@
\penalty\CD@vA\penalty\CD@GB\unhbox\CD@uA}\dp\CD@uA\CD@OA\ht\CD@uA\CD@PA\fi
\fi\fi}\def\CD@WI{\CD@AJ\setbox\CD@PC=\hbox{\CD@k A\@super f\CD@lJ f\CD@ND}%
\CD@ZE\z@\CD@JK\z@\CD@kI\z@\CD@kF\z@\CD@NB=\CD@XB\CD@NF\z@\CD@uB\z@\CD@uF
\ifnum\CD@NB>\CD@CA\advance\CD@NB\m@ne\CD@qI\ht\CD@NB\CD@pI\dp\CD@NB\advance
\CD@NF\CD@qI\CD@rI\advance\CD@uB\CD@NF\CD@KC\CD@ZI\CD@w\ht\CD@NB\CD@qI\dp
\CD@NB\CD@pI\nointerlineskip\box\CD@NB\CD@NF\CD@pI\setbox\CD@NB\null\ht\CD@NB
\CD@uB\repeat\CD@wB\nointerlineskip\box\CD@NB\CD@gG\CD@ZE\DiagramCellWidth{%
width}\CD@gG\CD@JK\DiagramCellHeight{height}\CD@VA\CD@LB\advance\CD@VA-\CD@lA
\advance\CD@VA\m@ne\advance\CD@VA\CD@mA\dimen0\wd\CD@VA\CD@tI\axisheight
\dimen1\CD@uB\advance\dimen1-\CD@YB\dimen2\CD@kI\advance\dimen2-\dimen0
\advance\CD@XB-\CD@CA\advance\CD@LB-\CD@lA}\count@\year\multiply\count@12
\advance\count@\month\ifnum\count@>24398 \loop\iftrue\repeat\fi\def\CD@wB{\CD@qI-\CD@NF\CD@pI\CD@NF\setbox\CD@MH=\null\dp
\CD@MH\CD@NF\ht\CD@MH-\CD@NF\CD@mF\z@\CD@mI\z@\CD@lA\CD@LB\advance\CD@lA-%
\CD@MB\advance\CD@lA\CD@mA\CD@FA\CD@LB\CD@VA\CD@MB\CD@sF\ifnum\CD@FA>\CD@lA
\advance\CD@FA\m@ne\advance\CD@VA\m@ne\CD@tB\wd\CD@VA\setbox\CD@FA=\box
\voidb@x\CD@yB\repeat\CD@w\ht\CD@NB\CD@qI\dp\CD@NB\CD@pI}\def\CD@gG#1#2#3{%
\ifdim#1>.01\CD@zC\CD@PA#2\relax\advance\CD@PA#1\relax\advance\CD@PA.99\CD@zC
\count@\CD@PA\divide\count@\CD@zC\CD@KB{increase cell #3 to \the\count@ em}%
\fi}\def\CD@rI{\CD@FA=\CD@LB\penalty4 \noindent\unhbox\CD@NB\CD@sF\unskip
\setbox0=\lastbox\ifhbox0 \advance\CD@FA\m@ne\setbox\CD@FA\hbox to\wd0{\null
\penalty-9990\null\unhbox0}\repeat\CD@lA\CD@FA\advance\CD@FA\CD@MB\advance
\CD@FA-\CD@mA\ifnum\CD@FA<\CD@LB\count@\CD@FA\advance\count@\m@ne\dimen0=\wd
\count@\count@\CD@MB\advance\count@\m@ne\CD@tB\wd\count@\CD@sF\ifnum\CD@FA<%
\CD@LB\CD@DJ\CD@XG\dimen0\wd\CD@FA\advance\CD@FA1 \repeat\fi\CD@sF\CD@GB
\lastpenalty\unpenalty\ifnum\CD@GB>\z@\CD@vA\lastpenalty\unpenalty\CD@VG
\repeat\endgraf\unskip\ifnum\lastpenalty=4 \unpenalty\else\cd@shouldnt S\fi}%
\def\CD@VG{\advance\CD@vA\CD@lA\advance\CD@vA\m@ne\setbox0=\lastbox\ifnum
\CD@vA<\CD@LB\setbox\CD@vA\hbox{\box0\penalty\CD@GB\unhbox\CD@vA}\else\CD@UG
\fi}\def\CD@bG{}\CD@tG\CD@uE\CD@WB\CD@VB\def\CD@DJ{\advance\dimen0\wd\CD@FA
\divide\dimen0\tw@\CD@uE\dimen0\DiagramCellWidth\else\CD@V{\dimen0}%
\DiagramCellWidth\CD@pJ\fi\advance\CD@tB\dimen0 }\def\CD@XG{\setbox\CD@MB=%
\vbox{}\dp\CD@MB=\CD@uB\wd\CD@MB\CD@tB\advance\CD@MB1 }\def\CD@LJ#1,{\def
\CD@GK{#1}\ifx\CD@GK\CD@RD\else\advance\CD@tB\CD@GK\DiagramCellWidth\CD@XG
\expandafter\CD@LJ\fi}\def\CD@VJ#1,{\def\CD@GK{#1}\ifx\CD@GK\CD@RD\else\ifnum
\CD@NB>\CD@CA\CD@NF\CD@GK\DiagramCellHeight\advance\CD@NF-\dp\CD@NB\advance
\CD@NB\m@ne\ht\CD@NB\CD@NF\fi\expandafter\CD@VJ\fi}\def\CD@pJ{\CD@wE\CD@OA
\dimen0 \advance\CD@OA-\DiagramCellWidth\ifdim\CD@OA>2\MapShortFall\CD@KB{%
badly drawn diagonals (see manual)}\let\CD@pJ\empty\fi\else\let\CD@pJ\empty
\fi}\def\CD@KC{\CD@VA\CD@mA\CD@sF\ifnum\CD@VA<\CD@MB\dimen0\dp\CD@VA\advance
\dimen0\CD@NF\dp\CD@VA\dimen0 \advance\CD@VA1 \repeat}\def\CD@bH#1#2#3#4{%
\ifnum\CD@FA<\CD@LB\CD@OA=#1\relax\setbox\CD@FA=\hbox{\setbox0=#2\dimen7=#4%
\relax\dimen8=#3\relax\ifhbox\CD@FA\unhbox\CD@FA\advance\CD@OA-\lastkern
\unkern\fi\ifdim\CD@OA=\z@\else\kern-\CD@OA\fi\raise\dimen7\box0 \kern-\dimen
8 }\ifnum\CD@FA=\CD@lA\CD@V\CD@kF\CD@OA\fi\else\cd@shouldnt O\fi}\def\CD@w{%
\setbox\CD@NB=\hbox{\CD@FA\CD@lA\CD@VA\CD@mA\CD@PA\z@\relax\CD@sF\ifnum\CD@FA
<\CD@LB\CD@tB\wd\CD@VA\relax\CD@eI\advance\CD@FA1 \advance\CD@VA1 \repeat}%
\CD@V\CD@kI{\wd\CD@NB}\wd\CD@NB\z@}\def\CD@eI{\ifhbox\CD@FA\CD@OA\CD@tB\relax
\advance\CD@OA-\CD@PA\relax\ifdim\CD@OA=\z@\else\kern\CD@OA\fi\CD@PA\CD@tB
\advance\CD@PA\wd\CD@FA\relax\unhbox\CD@FA\advance\CD@PA-\lastkern\unkern\fi}%
\def\CD@ZI{\setbox\CD@sH=\box\voidb@x\CD@VA=\CD@MB\CD@FA\CD@LB\CD@VA\CD@mA
\advance\CD@VA\CD@FA\advance\CD@VA-\CD@lA\advance\CD@VA\m@ne\CD@tB\wd\CD@VA
\count@\CD@LB\advance\count@\m@ne\CD@hF.5\wd\count@\advance\CD@hF\CD@tB\CD@A
\m@ne\CD@gD\@m\CD@sF\ifnum\CD@FA>\CD@lA\advance\CD@FA\m@ne\advance\CD@hF-%
\CD@tB\CD@PI\wd\CD@VA\CD@tB\advance\CD@hF\CD@tB\advance\CD@VA\m@ne\CD@tB\wd
\CD@VA\repeat\CD@mF\CD@kF\CD@mI-\CD@mF\CD@vB}\newcount\CD@GB\def\CD@s{}\def
\CD@t{\CD@vK\mathsurround\z@\hsize\z@\rightskip\z@ plus1fil minus\maxdimen
\parfillskip\z@\linepenalty9000 \looseness0 \hfuzz\maxdimen\hbadness10000
\clubpenalty0 \widowpenalty0 \displaywidowpenalty0 \interlinepenalty0
\predisplaypenalty0 \postdisplaypenalty0 \interdisplaylinepenalty0
\interfootnotelinepenalty0 \floatingpenalty0 \brokenpenalty0 \everypar{}%
\leftskip\z@\parskip\z@\parindent\z@\pretolerance10000 \tolerance10000
\hyphenpenalty10000 \exhyphenpenalty10000 \binoppenalty10000 \relpenalty10000
\adjdemerits0 \doublehyphendemerits0 \finalhyphendemerits0 \baselineskip\z@
\CD@IA\def\parskip{\cd@shouldnt{PS}}\prevdepth\z@}\newbox\CD@KG\newbox\CD@IG
\def\CD@JG{\unhcopy\CD@KG}\def\CD@HG{\unhcopy\CD@IG}\def\CD@iJ{\hbox{}%
\penalty1\nointerlineskip}\def\CD@PI{\penalty5 \noindent\setbox\CD@MH=\null
\CD@mF\z@\CD@mI\z@\ifnum\CD@FA<\CD@LB\ht\CD@MH\ht\CD@FA\dp\CD@MH\dp\CD@FA
\unhbox\CD@FA\skip0=\lastskip\unskip\else\CD@OK\skip0=\z@\fi\endgraf\ifcase
\prevgraf\cd@shouldnt Y \or\cd@shouldnt Z \or\CD@RI\or\CD@XI\else\CD@QI\fi
\unskip\setbox0=\lastbox\unskip\unskip\unpenalty\noindent\unhbox0\setbox0%
\lastbox\unpenalty\unskip\unskip\unpenalty\setbox0\lastbox\CD@tF\CD@GB
\lastpenalty\unpenalty\ifnum\CD@GB>\z@\setbox\z@\lastbox\CD@lB\repeat\endgraf
\unskip\unskip\unpenalty}\def\CD@YJ{\CD@uA\CD@XB\advance\CD@uA-\CD@NB\CD@vA
\CD@FA\advance\CD@vA-\CD@lA\advance\CD@vA1 \expandafter\message{prevgraf=\the
\prevgraf at (\the\CD@uA,\the\CD@vA)}}\def\CD@XI{\CD@CE\setbox\CD@lI=\lastbox
\setbox\CD@lI=\hbox{\unhbox\CD@lI\unskip\unpenalty}\unskip\ifdim\ht\CD@lI>\ht
\CD@PC\setbox\CD@MH=\copy\CD@lI\else\ifdim\dp\CD@lI>\dp\CD@PC\setbox\CD@MH=%
\copy\CD@lI\else\CD@FG\CD@lI\fi\fi\advance\CD@mF.5\wd\CD@lI\advance\CD@mI.5%
\wd\CD@lI\setbox\CD@lI=\hbox{\unhbox\CD@lI\CD@HG}\CD@bH\CD@mF{\box\CD@lI}%
\CD@mI\z@\CD@yB\CD@vB}\def\CD@CE{\ifnum\CD@A>0 \advance\dimen0-\CD@tB\CD@iA-.%
5\dimen0 \CD@A-\CD@A\else\CD@A0 \CD@iA\z@\fi\setbox\CD@MH=\lastbox\setbox
\CD@MH=\hbox{\unhbox\CD@MH\unskip\unskip\unpenalty\setbox0=\lastbox\global
\CD@QA\lastkern\unkern}\advance\CD@iA-.5\CD@QA\unskip\setbox\CD@MH=\null
\CD@mI\CD@iA\CD@mF-\CD@iA}\def\CD@Z{\ht\CD@MH\CD@tI\dp\CD@MH\CD@sI}\def\CD@FG
#1{\setbox\CD@MH=\hbox{\CD@V{\ht\CD@MH}{\ht#1}\CD@V{\dp\CD@MH}{\dp#1}\CD@V{%
\wd\CD@MH}{\wd#1}\vrule height\ht\CD@MH depth\dp\CD@MH width\wd\CD@MH}}\def
\CD@QI{\CD@CE\CD@Z\setbox\CD@lI=\lastbox\unskip\setbox\CD@lF=\lastbox\unskip
\setbox\CD@lF=\hbox{\unhbox\CD@lF\unskip\global\CD@yA\lastpenalty\unpenalty}%
\advance\CD@yA9999 \ifcase\CD@yA\CD@VI\or\CD@YI\or\CD@TI\or\CD@dI\or\CD@cI\or
\CD@SI\else\cd@shouldnt9\fi}\def\CD@VI{\CD@FG\CD@lI\CD@UI\setbox\CD@sH=\box
\CD@lF\setbox\CD@tH=\box\CD@lI}\def\CD@YI{\CD@FG\CD@lF\setbox\CD@lI\hbox{%
\penalty8 \unhbox\CD@lI\unskip\unpenalty\ifnum\lastpenalty=8 \else\CD@xH\fi}%
\CD@UI\setbox\CD@lF=\hbox{\unhbox\CD@lF\unskip\unpenalty\global\setbox\CD@DA=%
\lastbox}\ifdim\wd\CD@lF=\z@\else\CD@xH\fi\setbox\CD@sH=\box\CD@DA}\def\CD@xH
{\CD@KB{extra material in \string\pile\space cell (lost)}}\def\CD@UI{\CD@yB
\ifvoid\CD@sH\else\CD@KB{Clashing horizontal arrows}\CD@mI.5\CD@hF\CD@mF-%
\CD@mI\CD@vB\CD@mI\z@\CD@mF\z@\fi\CD@hI\CD@hF\advance\CD@hI-\CD@mI\CD@hF-%
\CD@mF\CD@JC\CD@FA}\def\CD@RI{\setbox0\lastbox\unskip\CD@iA\z@\CD@Z\ifdim
\skip0>\z@\CD@tJ\CD@A0 \else\ifnum\CD@A<1 \CD@A0 \dimen0\CD@tB\fi\advance
\CD@A1 \fi}\def\VonH{\CD@MA46\VonH{.5\CD@LF}}\def\HonV{\CD@MA57\HonV{.5\CD@LF
}}\def\HmeetV{\CD@MA44\HmeetV{-\MapShortFall}}\def\CD@MA#1#2#3#4{\CD@pB34#1{%
\string#3}\CD@SD\CD@GB-999#2 \dimen0=#4\CD@tI\dimen0\advance\CD@tI\axisheight
\CD@sI\dimen0\advance\CD@sI-\axisheight\CD@CF\CD@HC\CD@ZD}\def\CD@HC#1{%
\setbox0=\hbox{\CD@k#1\CD@ND}\dimen0.5\wd0 \CD@tI\ht0 \CD@sI\dp0 \CD@ZD}\def
\CD@SD{\setbox0=\null\ht0=\CD@tI\dp0=\CD@sI\wd0=\dimen0 \copy0\penalty\CD@GB
\box0 }\def\CD@TI{\CD@GC\CD@yB}\def\CD@dI{\CD@GC\CD@vB}\def\CD@SI{\CD@GC
\CD@yB\CD@vB}\def\CD@GC{\setbox\CD@lI=\hbox{\unhbox\CD@lI}\setbox\CD@lF=\hbox
{\unhbox\CD@lF\global\setbox\CD@DA=\lastbox}\ht\CD@MH\ht\CD@DA\dp\CD@MH\dp
\CD@DA\advance\CD@mF\wd\CD@DA\advance\CD@mI\wd\CD@lI}\CD@tG
\ifPositiveGradient\CD@CI\CD@BI\CD@CI\CD@tG\ifClimbing\CD@rB\CD@qB\CD@rB
\newcount\DiagonalChoice\DiagonalChoice\m@ne\ifx\tenln\nullfont\CD@tJ\def
\CD@qF{\CD@KH\ifPositiveGradient/\else\CD@k\backslash\CD@ND\fi}\else\def
\CD@qF{\CD@rF\char\count@}\fi\let\CD@rF\tenln\def\Use@line@char#1{\hbox{#1%
\CD@rF\ifPositiveGradient\else\advance\count@64 \fi\char\count@}}\def\CD@cF{%
\Use@line@char{\count@\CD@TC\multiply\count@8\advance\count@-9\advance\count@
\CD@LH}}\def\CD@ZF{\Use@line@char{\ifcase\DiagonalChoice\CD@gF\or\CD@fF\or
\CD@fF\else\CD@gF\fi}}\def\CD@gF{\ifnum\CD@TC=\z@\count@'33 \else\count@
\CD@TC\multiply\count@\sixt@@n\advance\count@-9\advance\count@\CD@LH\advance
\count@\CD@LH\fi}\def\CD@fF{\count@'\ifcase\CD@LH55\or\ifcase\CD@TC66\or22\or
52\or61\or72\fi\or\ifcase\CD@TC66\or25\or22\or63\or52\fi\or\ifcase\CD@TC66\or
16\or36\or22\or76\fi\or\ifcase\CD@TC66\or27\or25\or67\or22\fi\fi\relax}\def
\CD@uC#1{\hbox{#1\setbox0=\Use@line@char{#1}\ifPositiveGradient\else\raise.3%
\ht0\fi\copy0 \kern-.7\wd0 \ifPositiveGradient\raise.3\ht0\fi\box0}}\def
\CD@jF#1{\hbox{\setbox0=#1\kern-.75\wd0 \vbox to.25\ht0{\ifPositiveGradient
\else\vss\fi\box0 \ifPositiveGradient\vss\fi}}}\def\CD@jI#1{\hbox{\setbox0=#1%
\dimen0=\wd0 \vbox to.25\ht0{\ifPositiveGradient\vss\fi\box0
\ifPositiveGradient\else\vss\fi}\kern-.75\dimen0 }}\CD@RC{+h:>}{%
\Use@line@char\CD@fF}\CD@RC{-h:>}{\Use@line@char\CD@gF}\CD@nF{+t:<}{-h:>}%
\CD@nF{-t:<}{+h:>}\CD@RC{+t:>}{\CD@jF{\Use@line@char\CD@fF}}\CD@RC{-t:>}{%
\CD@jI{\Use@line@char\CD@gF}}\CD@nF{+h:<}{-t:>}\CD@nF{-h:<}{+t:>}\CD@RC{+h:>>%
}{\CD@uC\CD@fF}\CD@RC{-h:>>}{\CD@uC\CD@gF}\CD@nF{+t:<<}{-h:>>}\CD@nF{-t:<<}{+%
h:>>}\CD@nF{+h:>->}{+h:>>}\CD@nF{-h:>->}{-h:>>}\CD@nF{+t:<-<}{-h:>>}\CD@nF{-t%
:<-<}{+h:>>}\CD@RC{+t:>>}{\CD@jF{\CD@uC\CD@fF}}\CD@RC{-t:>>}{\CD@jI{\CD@uC
\CD@gF}}\CD@nF{+h:<<}{-t:>>}\CD@nF{-h:<<}{+t:>>}\CD@nF{+t:>->}{+t:>>}\CD@nF{-%
t:>->}{-t:>>}\CD@nF{+h:<-<}{-t:>>}\CD@nF{-h:<-<}{+t:>>}\CD@RC{+f:-}{\CD@EF
\null\else\CD@cF\fi}\CD@nF{-f:-}{+f:-}\def\CD@tC#1#2{\vbox to#1{\vss\hbox to#%
2{\hss.\hss}\vss}}\def\hfdot{\CD@tC{2\axisheight}{.5em}}%
\def\vfdot{\CD@tC{1ex}\z@}
\def\CD@bF{\hbox{\dimen0=.3\CD@zC\dimen1\dimen0 \ifnum\CD@LH>\CD@TC\CD@iC{%
\dimen1}\else\CD@dG{\dimen0}\fi\CD@tC{\dimen0}{\dimen1}}}\newarrowfiller{.}%
\hfdot\hfdot\vfdot\vfdot\def\dfdot{\CD@bF\CD@CK}\CD@RC{+f:.}{\dfdot}\CD@RC{-f%
:.}{\dfdot}\def\CD@@K#1{\hbox\bgroup\def\CD@CH{#1\egroup}\afterassignment
\CD@CH
\count@='}\def\lnchar{\CD@@K\CD@qF}\def\CD@dF#1{\setbox#1=\hbox{\dimen5\dimen
#1 \setbox8=\box#1 \dimen1\wd8 \count@\dimen5 \divide\count@\dimen1 \ifnum
\count@=0 \box8 \ifdim\dimen5<.95\dimen1 \CD@gB{diagonal line too short}\fi
\else\dimen3=\dimen5 \advance\dimen3-\dimen1 \divide\dimen3\count@\dimen4%
\dimen3 \CD@dG{\dimen4}\ifPositiveGradient\multiply\dimen4\m@ne\fi\dimen6%
\dimen1 \advance\dimen6-\dimen3 \loop\raise\count@\dimen4\copy8 \ifnum\count@
>0 \kern-\dimen6 \advance\count@\m@ne\repeat\fi}}\def\CD@CG#1{\CD@EF\CD@xJ{#1%
}\else\CD@dF{#1}\fi}\def\CD@IH#1{}\newdimen\objectheight\objectheight1.8ex
\newdimen\objectwidth\objectwidth1em \def\CD@YD{\dimen6=\CD@aK
\DiagramCellHeight\dimen7=\CD@WK\DiagramCellWidth\CD@KJ\ifnum\CD@LH>0 \ifnum
\CD@TC>0 \CD@aF\else\aftergroup\CD@VC\fi\else\aftergroup\CD@UC\fi}\def\CD@VC{%
\CD@YA{diagonal map is nearly vertical}\CD@NA}\def\CD@UC{\CD@YA{diagonal map
is nearly horizontal}\CD@NA}\CD@rG\CD@NA{Use an orthogonal map instead}\def
\CD@aF{\CD@MJ\dimen3\dimen7\dimen7\dimen6\CD@iC{\dimen7}\advance\dimen3-%
\dimen7 \CD@MF\ifnum\CD@LH>\CD@TC\advance\dimen6-\dimen1\advance\dimen6-%
\dimen5 \CD@iC{\dimen1}\CD@iC{\dimen5}\else\dimen0\dimen1\advance\dimen0%
\dimen5\CD@dG{\dimen0}\advance\dimen6-\dimen0 \fi\dimen2.5\dimen7\advance
\dimen2-\dimen1 \dimen4.5\dimen7\advance\dimen4-\dimen5 \ifPositiveGradient
\dimen0\dimen5 \advance\dimen1-\CD@WK\DiagramCellWidth\advance\dimen1 \CD@ZK
\DiagramCellWidth\setbox6=\llap{\unhbox6\kern.1\ht2}\setbox7=\rlap{\kern.1\ht
2\unhbox7}\else\dimen0\dimen1 \advance\dimen1-\CD@ZK\DiagramCellWidth\setbox7%
=\llap{\unhbox7\kern.1\ht2}\setbox6=\rlap{\kern.1\ht2\unhbox6}\fi\setbox6=%
\vbox{\box6\kern.1\wd2}\setbox7=\vtop{\kern.1\wd2\box7}\CD@dG{\dimen0}%
\advance\dimen0-\axisheight\advance\dimen0-\CD@bK\DiagramCellHeight\dimen5-%
\dimen0 \advance\dimen0\dimen6 \advance\dimen1.5\dimen3 \ifdim\wd3>\z@\ifdim
\ht3>-\dp3\CD@TB\fi\fi\dimen3\dimen2 \dimen7\dimen2\advance\dimen7\dimen4
\ifvoid3 \else\CD@tE\else\dimen8\ht3\advance\dimen8-\axisheight\CD@iC{\dimen8%
}\CD@X{\dimen8}{.5\wd3}\dimen9\dp3\advance\dimen9\axisheight\CD@iC{\dimen9}%
\CD@X{\dimen9}{.5\wd3}\ifPositiveGradient\advance\dimen2-\dimen9\advance
\dimen4-\dimen8 \else\advance\dimen4-\dimen9\advance\dimen2-\dimen8 \fi\fi
\advance\dimen3-.5\wd3 \fi\dimen9=\CD@aK\DiagramCellHeight\advance\dimen9-2%
\DiagramCellHeight\CD@tE\advance\dimen2\dimen4 \CD@CG{2}\dimen2-\dimen0%
\advance\dimen2\dp2 \else\CD@CG{2}\CD@CG{4}\ifPositiveGradient\dimen2-\dimen0%
\advance\dimen2\dp2 \dimen4\dimen5\advance\dimen4-\ht4 \else\dimen4-\dimen0%
\advance\dimen4\dp4 \dimen2\dimen5\advance\dimen2-\ht2 \fi\fi\setbox0=\hbox to%
\z@{\kern\dimen1 \ifvoid1 \else\ifPositiveGradient\advance\dimen0-\dp1 \lower
\dimen0 \else\advance\dimen5-\ht1 \raise\dimen5 \fi\rlap{\unhbox1}\fi\raise
\dimen2\rlap{\unhbox2}\ifvoid3 \else\lower.5\dimen9\rlap{\kern\dimen3\unhbox3%
}\fi\kern.5\dimen7 \lower.5\dimen9\box6 \lower.5\dimen9\box7 \kern.5\dimen7
\CD@tE\else\raise\dimen4\llap{\unhbox4}\fi\ifvoid5 \else\ifPositiveGradient
\advance\dimen5-\ht5 \raise\dimen5 \else\advance\dimen0-\dp5 \lower\dimen0 \fi
\llap{\unhbox5}\fi\hss}\ht0=\axisheight\dp0=-\ht0\box0 }\def\NorthWest{\CD@BI
\CD@rB\DiagonalChoice0 }\def\NorthEast{\CD@CI\CD@rB\DiagonalChoice1 }\def
\SouthWest{\CD@CI\CD@qB\DiagonalChoice3 }\def\SouthEast{\CD@BI\CD@qB
\DiagonalChoice2 }\def\CD@aD{\vadjust{\CD@uA\CD@FA\advance\CD@uA
\ifPositiveGradient\else-\fi\CD@ZK\relax\CD@vA\CD@NB\advance\CD@vA-\CD@bK
\relax\hbox{\advance\CD@uA\ifPositiveGradient-\fi\CD@WK\advance\CD@vA\CD@aK
\hbox{\box6 \kern\CD@DC\kern\CD@eJ\penalty1 \box7 \box\z@}\penalty\CD@uA
\penalty\CD@vA}\penalty\CD@uA\penalty\CD@vA\penalty104}}\def\CD@eH#1{\relax
\vadjust{\hbox@maths{#1}\penalty\CD@FA\penalty\CD@NB\penalty\tw@}}\def\CD@lB{%
\ifcase\CD@GB\or\or\CD@bH{.5\wd0}{\box0}{.5\wd0}\z@\or\unhbox\z@\setbox\z@
\lastbox\CD@bH{.5\wd0}{\box0}{.5\wd0}\z@\unpenalty\unpenalty\setbox\z@
\lastbox\or\CD@TG\else\advance\CD@GB-100 \ifnum\CD@GB<\z@\cd@shouldnt B\fi
\setbox\z@\hbox{\kern\CD@mF\copy\CD@MH\kern\CD@mI\CD@uA\CD@XB\advance\CD@uA-%
\CD@NB\penalty\CD@uA\CD@uA\CD@FA\advance\CD@uA-\CD@lA\penalty\CD@uA\unhbox\z@
\global\CD@yA\lastpenalty\unpenalty\global\CD@zA\lastpenalty\unpenalty}\CD@uA
-\CD@yA\CD@vA\CD@zA\CD@fI\fi}\def\CD@TG{\unhbox\z@\setbox\z@\lastbox\CD@uA
\lastpenalty\unpenalty\advance\CD@uA\CD@mA\CD@vA\CD@XB\advance\CD@vA-%
\lastpenalty\unpenalty\dimen1\lastkern\unkern\setbox3\lastbox\dimen0\lastkern
\unkern\setbox0=\hbox to\z@{\unhbox0\setbox0\lastbox\setbox7\lastbox
\unpenalty\CD@eJ\lastkern\unkern\CD@DC\lastkern\unkern\setbox6\lastbox\dimen7%
\CD@tB\advance\dimen7-\wd\CD@uA\ifdim\dimen7<\z@\CD@CI\multiply\dimen7\m@ne
\let\mv\empty\else\CD@BI\def\mv{\raise\ht1}\kern-\dimen7 \fi\ifnum\CD@vA>%
\CD@NB\dimen6\CD@uB\advance\dimen6-\ht\CD@vA\else\dimen6\z@\fi\CD@jJ\CD@mK
\setbox1\null\ht1\dimen6\wd1\dimen7 \dimen7\dimen2 \dimen6\wd1 \CD@KJ\CD@uA
\CD@LH\CD@vA\CD@TC\dimen6\ht1 \CD@KJ\setbox2\null\divide\dimen2\tw@\advance
\dimen2\CD@eJ\CD@eG{\dimen2}\wd2\dimen2 \dimen0.5\dimen7 \advance\dimen0%
\ifPositiveGradient\else-\fi\CD@eJ\CD@dG{\dimen0}\advance\dimen0-\axisheight
\ht2\dimen0 \dimen0\CD@DC\CD@eG{\dimen0}\advance\dimen0\ht2\ht2\dimen0 \dimen
0\ifPositiveGradient-\fi\CD@DC\CD@dG{\dimen0}\advance\dimen0\wd2\wd2\dimen0
\setbox4\null\dimen0 .6\CD@zC\CD@eG{\dimen0}\ht4\dimen0 \dimen0 .2\CD@zC
\CD@dG{\dimen0}\wd4\dimen0 \dimen0\wd2 \ifvoid6\else\dimen1\ht4 \advance
\dimen1\ht2 \CD@CC6+-\raise\dimen1\rlap{\ifPositiveGradient\advance\dimen0-%
\wd6\advance\dimen0-\wd4 \else\advance\dimen0\wd4 \fi\kern\dimen0\box6}\fi
\dimen0\wd2 \ifvoid7\else\dimen1\ht4 \advance\dimen1-\ht2 \CD@CC7-+\lower
\dimen1\rlap{\ifPositiveGradient\advance\dimen0\wd4 \else\advance\dimen0-\wd7%
\advance\dimen0-\wd4 \fi\kern\dimen0\box7}\fi\mv\box0\hss}\ht0\z@\dp0\z@
\CD@bH{\z@}{\box\z@}{\z@}{\axisheight}}\def\CD@CC#1#2#3{\dimen4.5\wd#1 \ifdim
\dimen4>.25\dimen7\dimen4=.25\dimen7\fi\ifdim\dimen4>\CD@zC\dimen4.4\dimen4
\advance\dimen4.6\CD@zC\fi\CD@eG{\dimen4}\dimen5\axisheight\CD@dG{\dimen5}%
\advance\dimen4-\dimen5 \dimen5\dimen4\CD@eG{\dimen5}\advance\dimen0%
\ifPositiveGradient#2\else#3\fi\dimen5 \CD@dG{\dimen4}\advance\dimen1\dimen4 }
\def\CD@eD#1{\expandafter\CD@IK{#1}}\CD@ZA\CD@EK{output is PostScript
dependent}\def\CD@SC{\CD@IK{/bturn {gsave currentpoint currentpoint translate
4 2 roll neg exch atan rotate neg exch neg exch translate } def /eturn {%
currentpoint grestore moveto} def}}\def\CD@gK{\relax\CD@hK\CD@tK{Q}\else
\CD@IK{eturn}\fi} \def\CD@OJ#1{\count@#1\relax\multiply\count@7\advance
\count@16577\divide\count@33154 }\def\CD@fD#1{\expandafter\special{#1}} \def
\CD@xJ#1{\setbox#1=\hbox{\dimen0\dimen#1\CD@dG{\dimen0}\CD@OJ{\dimen0}\setbox
0=\null\ifPositiveGradient\count@-\count@\ht0\dimen0 \else\dp0\dimen0 \fi\box
0 \CD@uA\count@\CD@OJ\CD@LF\CD@fD{pn \the\count@}\CD@fD{pa 0 0}\CD@OJ{\dimen#%
1}\CD@fD{pa \the\count@\space\the\CD@uA}\CD@fD{fp}\kern\dimen#1}}\def\CD@JI{%
\CD@KJ\begingroup\ifdim\dimen7<\dimen6 \dimen2=\dimen6 \dimen6=\dimen7 \dimen
7=\dimen2 \count@\CD@LH\CD@LH\CD@TC\CD@TC\count@\else\dimen2=\dimen7 \fi
\ifdim\dimen6>.01\p@\CD@KI\global\CD@QA\dimen0 \else\global\CD@QA\dimen7 \fi
\endgroup\dimen2\CD@QA\CD@iK\CD@lK{\ifPositiveGradient\else-\fi\dimen6}\CD@iK
\CD@kK{\ifPositiveGradient-\fi\dimen6}\CD@iK\CD@eK{\dimen7}}\def\CD@KI{\CD@hJ
\ifdim\dimen7>1.73\dimen6 \divide\dimen2 4 \multiply\CD@TC2 \else\dimen2=0.%
353553\dimen2 \advance\CD@LH-\CD@TC\multiply\CD@TC4 \fi\dimen0=4\dimen2 \CD@ZG
4\CD@ZG{-2}\CD@ZG2\CD@ZG{-2.5}}\def\CD@AI{\begingroup\count@\dimen0 \dimen2 45%
pt \divide\count@\dimen2 \ifdim\dimen0<\z@\advance\count@\m@ne\fi\ifodd
\count@\advance\count@1\CD@@A\else\CD@y\fi\advance\dimen0-\count@\dimen2
\CD@gE\multiply\dimen0\m@ne\fi\ifnum\count@<0 \multiply\count@-7 \fi\dimen3%
\dimen1 \dimen6\dimen0 \dimen7 3754936sp \ifdim\dimen0<6\p@\def\CD@OG{4000}%
\fi\CD@KJ\dimen2\dimen3\CD@dG{\dimen2}\CD@hJ\multiply\CD@TC-6 \dimen0\dimen2
\CD@ZG1\CD@ZG{0.3}\dimen1\dimen0 \dimen2\dimen3 \dimen0\dimen3 \CD@ZG3\CD@ZG{%
1.5}\CD@ZG{0.3}\divide\count@2 \CD@gE\multiply\dimen1\m@ne\fi\ifodd\count@
\dimen2\dimen1\dimen1\dimen0\dimen0-\dimen2 \fi\divide\count@2 \ifodd\count@
\multiply\dimen0\m@ne\multiply\dimen1\m@ne\fi\global\CD@QA\dimen0\global
\CD@RA\dimen1\endgroup\dimen6\CD@QA\dimen7\CD@RA}\def\CD@OC{255}\let\CD@OG
\CD@OC\def\CD@KJ{\begingroup\ifdim\dimen7<\dimen6 \dimen9\dimen7\dimen7\dimen
6\dimen6\dimen9\CD@@A\else\CD@y\fi\dimen2\z@\dimen3\CD@XH\dimen4\CD@XH\dimen0%
\z@\dimen8=\CD@OG\CD@XH\CD@lC\global\CD@yA\dimen\CD@gE0\else3\fi\global\CD@zA
\dimen\CD@gE3\else0\fi\endgroup\CD@LH\CD@yA\CD@TC\CD@zA}\def\CD@lC{\count@
\dimen6 \divide\count@\dimen7 \advance\dimen6-\count@\dimen7 \dimen9\dimen4
\advance\dimen9\count@\dimen0 \ifdim\dimen9>\dimen8 \CD@@C\else\CD@AC\ifdim
\dimen6>\z@\dimen9\dimen6 \dimen6\dimen7 \dimen7\dimen9 \expandafter
\expandafter\expandafter\CD@lC\fi\fi}\def\CD@@C{\ifdim\dimen0=\z@\ifdim\dimen
9<2\dimen8 \dimen0\dimen8 \fi\else\advance\dimen8-\dimen4 \divide\dimen8%
\dimen0 \ifdim\count@\CD@XH<2\dimen8 \count@\dimen8 \dimen9\dimen4 \advance
\dimen9\count@\dimen0 \CD@AC\fi\fi}\def\CD@AC{\dimen4\dimen0 \dimen0\dimen9
\advance\dimen2\count@\dimen3 \dimen9\dimen2 \dimen2\dimen3 \dimen3\dimen9 }%
\def\CD@ZG#1{\CD@dG{\dimen2}\advance\dimen0 #1\dimen2 }\def\CD@dG#1{\divide#1%
\CD@TC\multiply#1\CD@LH}\def\CD@eG#1{\divide#1\CD@vA\multiply#1\CD@uA}\def
\CD@iC#1{\divide#1\CD@LH\multiply#1\CD@TC}\def\CD@hJ{\dimen6\CD@LH\CD@XH
\multiply\dimen6\CD@LH\dimen7\CD@TC\CD@XH\multiply\dimen7\CD@TC\CD@KJ}\def
\CD@iK#1#2{\begingroup\dimen@#2\relax\loop\ifdim\dimen2<.4\maxdimen\multiply
\dimen2\tw@\multiply\dimen@\tw@\repeat\divide\dimen2\@cclvi\divide\dimen@
\dimen2\relax\multiply\dimen@\@cclvi\expandafter\CD@jK\the\dimen@\endgroup
\let#1\CD@fK}{\catcode`p=12 \catcode`0=12 \catcode`.=12 \catcode`t=12 \gdef
\CD@jK#1pt{\gdef\CD@fK{#1}}}\ifx\errorcontextlines\CD@qK\CD@tJ\let\CD@GH
\relax\else\def\CD@GH{\errorcontextlines\m@ne}\fi\ifnum\inputlineno<0 \let
\CD@CD\empty\let\CD@W\empty\let\CD@mD\relax\let\CD@uI\relax\let\CD@vI\relax
\let\CD@zF\relax\else\def\CD@W{ at line \number\inputlineno}\def\CD@mD{ - first occurred%
}\def\CD@uI{\edef\CD@h{\the\inputlineno}\global\let\CD@jB\CD@h}\def\CD@h{9999%
}\def\CD@vI{\xdef\CD@jB{\the\inputlineno}}\def\CD@jB{\CD@h}\def\CD@zF{\ifnum
\CD@h<\inputlineno\edef\CD@CD{\space at lines \CD@h--\the\inputlineno}\else
\edef\CD@CD{\CD@W}\fi}\fi\let\CD@CD\empty\def\CD@YA#1#2{\CD@GH\errhelp=#2%
\expandafter\errmessage{\CD@tA: #1}}\def\CD@KB#1{\begingroup\expandafter
\message{! \CD@tA: #1\CD@CD}\ifnum\CD@XB>\CD@NB\ifnum\CD@CA>\CD@NB\else\ifnum
\CD@lA>\CD@FA\else\ifnum\CD@LB>\CD@FA\advance\CD@XB-\CD@NB\advance\CD@FA-%
\CD@lA\advance\CD@FA1\relax\expandafter\message{! (error detected at row \the
\CD@XB, column \the\CD@FA, but probably caused elsewhere)}\fi\fi\fi\fi
\endgroup}\def\CD@gB#1{{\expandafter\message{\CD@tA\space Warning: #1\CD@W}}}%
\def\CD@CB#1#2{\CD@gB{#1 \string#2 is obsolete\CD@mD}}\def\CD@AB#1{\CD@CB{%
Dimension}{#1}\CD@DE#1\CD@BB\CD@BB}\def\CD@BB{\CD@OA=}\def\CD@@B#1{\CD@CB{%
Count}{#1}\CD@DE#1\CD@OH\CD@OH}\def\CD@OH{\count@=}\def\HorizontalMapLength{%
\CD@AB\HorizontalMapLength}\def\VerticalMapHeight{\CD@AB\VerticalMapHeight}%
\def\VerticalMapDepth{\CD@AB\VerticalMapDepth}\def\VerticalMapExtraHeight{%
\CD@AB\VerticalMapExtraHeight}\def\VerticalMapExtraDepth{\CD@AB
\VerticalMapExtraDepth}\def\DiagonalLineSegments{\CD@@B\DiagonalLineSegments}%
\ifx\tenln\nullfont\CD@ZA\CD@KH{\CD@eF\space diagonal line and arrow font not
available}\else\let\CD@KH\relax\fi\def\CD@aG#1#2<#3:#4:#5#6{\begingroup\CD@PA
#3\relax\advance\CD@PA-#2\relax\ifdim.1em<\CD@PA\CD@uA#5\relax\CD@vA#6\relax
\ifnum\CD@uA<\CD@vA\count@\CD@vA\advance\count@-\CD@uA\CD@KB{#4 by \the\CD@PA
}\if#1v\let\CD@CH\CD@JK\edef\tmp{\the\CD@uA--\the\CD@vA,\the\CD@FA}\else
\advance\count@\count@\if#1l\advance\count@-\CD@A\else\if#1r\advance\count@
\CD@A\fi\fi\advance\CD@PA\CD@PA\let\CD@CH\CD@ZE\edef\tmp{\the\CD@NB,\the
\CD@uA--\the\CD@vA}\fi\divide\CD@PA\count@\ifdim\CD@CH<\CD@PA\global\CD@CH
\CD@PA\fi\fi\fi\endgroup}\CD@tG\CD@xE\CD@JD\CD@ID\CD@rG\CD@xI{See the message
above.}\CD@rG\CD@lH{Perhaps you've forgotten to end the diagram before
resuming the text, in\CD@uG which case some garbage may be added to the
diagram, but we should be ok now.\CD@uG Alternatively you've left a blank line
in the middle - TeX will now complain\CD@uG that the remaining \CD@S s are
misplaced - so please use comments for layout.}\CD@rG\CD@hD{You have already
closed too many brace pairs or environments; an \CD@HD\CD@uG command was (%
over)due.}\CD@rG\CD@hH{\CD@dC\space and \CD@HD\space commands must match.}%
\def\CD@jH{\ifnum\inputlineno=0 \else\expandafter\CD@iH\fi}\def\CD@iH{\CD@MD
\CD@GD\crcr\CD@YA{missing \CD@HD\space inserted before \CD@kH- type "h"}%
\CD@lH\enddiagram\CD@AG\CD@kH\par}\def\CD@AG#1{\edef\enddiagram{\noexpand
\CD@rD{#1\CD@W}}}\def\CD@rD#1{\CD@YA{\CD@HD\space(anticipated by #1) ignored}%
\CD@xI\let\enddiagram\CD@SG}\def\CD@SG{\CD@YA{misplaced \CD@HD\space ignored}%
\CD@hH}\def\CD@mC{\CD@YA{missing \CD@HD\space inserted.}\CD@hD\CD@AG{closing
group}}\ifx\ifx
\fi\fi

\catcode`\$=3 
\def\vboxtoz{\vbox to\z@}

\def\scriptaxis#1{\@scriptaxis{$\scriptstyle#1$}}
\def\ssaxis#1{\@ssaxis{$\scriptscriptstyle#1$}}
\def\@scriptaxis#1{\dimen0\axisheight\advance\dimen0-\ss@axisheight\raise
\dimen0\hbox{#1}}\def\@ssaxis#1{\dimen0\axisheight\advance\dimen0-%
\ss@axisheight\raise\dimen0\hbox{#1}}

\ifx\boldmath\CD@qK
\let\boldscriptaxis\scriptaxis
\def\boldscript#1{\hbox{$\scriptstyle#1$}}
\else\def\boldscriptaxis#1{\@scriptaxis{\boldmath$\scriptstyle#1$}}
\def\boldscript#1{\hbox{\boldmath$\scriptstyle#1$}}
\fi

\def\raisehook#1#2#3{\hbox{\setbox3=\hbox{#1$\scriptscriptstyle#3$}%
\dimen0\ss@axisheight
\dimen1\axisheight\advance\dimen1-\dimen0
\dimen2\ht3\advance\dimen2-\dimen0%
\advance\dimen2-0.021em\advance\dimen1 #2\dimen2%
\raise\dimen1\box3}}
\def\shifthook#1#2#3{\setbox1=\hbox{#1$\scriptscriptstyle#3$}\dimen0\wd1%
\divide\dimen0 12\CD@zH{\dimen0}
\dimen1\wd1\advance\dimen1-2\dimen0 \advance\dimen1-2\CD@oI\CD@zH{\dimen1}%
\kern#2\dimen1\box1}

\def\@cmex{\mathchar"03}

\def\make@pbk#1{\setbox\tw@\hbox to\z@{#1}\ht\tw@\z@\dp\tw@\z@\box\tw@}\def
\CD@fH#1{\overprint{\hbox to\z@{#1}}}\def\CD@qH{\kern0.11em}\def\CD@pH{\kern0%
.35em}

\def\dblvert{\def\CD@rH{\kern.5\PileSpacing}}\def\CD@rH{}

\def\SEpbk{\make@pbk{\CD@qH\CD@rH\vrule depth 2.87ex height -2.75ex width 0.%
95em \vrule height -0.66ex depth 2.87ex width 0.05em \hss}}

\def\SWpbk{\make@pbk{\hss\vrule height -0.66ex depth 2.87ex width 0.05em
\vrule depth 2.87ex height -2.75ex width 0.95em \CD@qH\CD@rH}}

\def\NEpbk{\make@pbk{\CD@qH\CD@rH\vrule depth -3.81ex height 4.00ex width 0.%
95em \vrule height 4.00ex depth -1.72ex width 0.05em \hss}}

\def\NWpbk{\make@pbk{\hss\vrule height 4.00ex depth -1.72ex width 0.05em
\vrule depth -3.81ex height 4.00ex width 0.95em \CD@qH\CD@rH}}

\def\puncture{{\setbox0\hbox{A}\vrule height.53\ht0 depth-.47\ht0 width.35\ht
0 \kern.12\ht0 \vrule height\ht0 depth-.65\ht0 width.06\ht0 \kern-.06\ht0
\vrule height.35\ht0 depth0pt width.06\ht0 \kern.12\ht0 \vrule height.53\ht0
depth-.47\ht0 width.35\ht0 }}

\def\NEclck{\overprint{\raise2.5ex\rlap{ \CD@rH$\scriptstyle\searrow$}}}
\def\NEanti{\overprint{\raise2.5ex\rlap{ \CD@rH$\scriptstyle\nwarrow$}}}
\def\NWclck{\overprint{\raise2.5ex\llap{$\scriptstyle\nearrow$ \CD@rH}}}
\def\NWanti{\overprint{\raise2.5ex\llap{$\scriptstyle\swarrow$ \CD@rH}}}
\def\SEclck{\overprint{\lower1ex\rlap{ \CD@rH$\scriptstyle\swarrow$}}}
\def\SEanti{\overprint{\lower1ex\rlap{ \CD@rH$\scriptstyle\nearrow$}}}
\def\SWclck{\overprint{\lower1ex\llap{$\scriptstyle\nwarrow$ \CD@rH}}}
\def\SWanti{\overprint{\lower1ex\llap{$\scriptstyle\searrow$ \CD@rH}}}

\def\rhvee{\mkern-10mu\greaterthan}
\def\lhvee{\lessthan\mkern-10mu}
\def\dhvee{\vboxtoz{\vss\hbox{$\vee$}\kern0pt}}
\def\uhvee{\vboxtoz{\hbox{$\wedge$}\vss}}
\newarrowhead{vee}\rhvee\lhvee\dhvee\uhvee

\def\dhlvee{\vboxtoz{\vss\hbox{$\scriptstyle\vee$}\kern0pt}}
\def\uhlvee{\vboxtoz{\hbox{$\scriptstyle\wedge$}\vss}}
\newarrowhead{littlevee}{\mkern1mu\scriptaxis\rhvee}{\scriptaxis\lhvee}%
\dhlvee\uhlvee\ifx\boldmath\CD@qK
\newarrowhead{boldlittlevee}{\mkern1mu\scriptaxis\rhvee}{\scriptaxis\lhvee}%
\dhlvee\uhlvee\else
\def\dhblvee{\vboxtoz{\vss\boldscript\vee\kern0pt}}
\def\uhblvee{\vboxtoz{\boldscript\wedge\vss}}
\newarrowhead{boldlittlevee}{\mkern1mu\boldscriptaxis\rhvee}{\boldscriptaxis
\lhvee}\dhblvee\uhblvee
\fi

\def\rhcvee{\mkern-10mu\succ}
\def\lhcvee{\prec\mkern-10mu}
\def\dhcvee{\vboxtoz{\vss\hbox{$\curlyvee$}\kern0pt}}
\def\uhcvee{\vboxtoz{\hbox{$\curlywedge$}\vss}}
\newarrowhead{curlyvee}\rhcvee\lhcvee\dhcvee\uhcvee

\def\rhvvee{\mkern-13mu\gg}
\def\lhvvee{\ll\mkern-13mu}
\def\dhvvee{\vboxtoz{\vss\hbox{$\vee$}\kern-.6ex\hbox{$\vee$}\kern0pt}}
\def\uhvvee{\vboxtoz{\hbox{$\wedge$}\kern-.6ex \hbox{$\wedge$}\vss}}
\newarrowhead{doublevee}\rhvvee\lhvvee\dhvvee\uhvvee

\def\rhtriangle{\triangleright\mkern1.2mu}
\def\lhtriangle{\triangleleft\mkern.8mu}
\def\uhtriangle{\vbox{\kern-.2ex \hbox{$\scriptscriptstyle\bigtriangleup$}%
\kern-.25ex}}
\def\dhtriangle{\vbox{\kern-.28ex \hbox{$\scriptscriptstyle\bigtriangledown$}%
\kern-.1ex}}
\def\dhblack{\vbox{\kern-.25ex\nointerlineskip\hbox{$\blacktriangledown$}}}%
\def\uhblack{\vbox{\kern-.25ex\nointerlineskip\hbox{$\blacktriangle$}}}%
\def\dhlblack{\vbox{\kern-.25ex\nointerlineskip\hbox{$\scriptstyle
\blacktriangledown$}}}
\def\uhlblack{\vbox{\kern-.25ex\nointerlineskip\hbox{$\scriptstyle
\blacktriangle$}}}
\newarrowhead{triangle}\rhtriangle\lhtriangle\dhtriangle\uhtriangle
\newarrowhead{blacktriangle}{\mkern-1mu\blacktriangleright\mkern.4mu}{%
\blacktriangleleft}\dhblack\uhblack\newarrowhead{littleblack}{\mkern-1mu%
\scriptaxis\blacktriangleright}{\scriptaxis\blacktriangleleft\mkern-2mu}%
\dhlblack\uhlblack

\def\rhla{\hbox{\setbox0=\lnchar55\dimen0=\wd0\kern-.6\dimen0\ht0\z@\raise
\axisheight\box0\kern.1\dimen0}}
\def\lhla{\hbox{\setbox0=\lnchar33\dimen0=\wd0\kern.05\dimen0\ht0\z@\raise
\axisheight\box0\kern-.5\dimen0}}
\def\dhla{\vboxtoz{\vss\rlap{\lnchar77}}}
\def\uhla{\vboxtoz{\setbox0=\lnchar66 \wd0\z@\kern-.15\ht0\box0\vss}}
\newarrowhead{LaTeX}\rhla\lhla\dhla\uhla

\def\lhlala{\lhla\kern.3em\lhla}
\def\rhlala{\rhla\kern.3em\rhla}
\def\uhlala{\hbox{\uhla\raise-.6ex\uhla}}
\def\dhlala{\hbox{\dhla\lower-.6ex\dhla}}
\newarrowhead{doubleLaTeX}\rhlala\lhlala\dhlala\uhlala

\def\hhO{\scriptaxis\bigcirc\mkern.4mu} \def\hho{{\circ}\mkern1.2mu}%
\newarrowhead{o}\hho\hho\circ\circ
\newarrowhead{O}\hhO\hhO{\scriptstyle\bigcirc}{\scriptstyle\bigcirc}

\def\rhtimes{\mkern-5mu{\times}\mkern-.8mu}\def\lhtimes{\mkern-.8mu{\times}%
\mkern-5mu}\def\uhtimes{\setbox0=\hbox{$\times$}\ht0\axisheight\dp0-\ht0%
\lower\ht0\box0 }\def\dhtimes{\setbox0=\hbox{$\times$}\ht0\axisheight\box0 }%
\newarrowhead{X}\rhtimes\lhtimes\dhtimes\uhtimes\newarrowhead+++++

\newarrowhead{Y}{\mkern-3mu\Yright}{\Yleft\mkern-3mu}\Ydown\Yup

\newarrowhead{->}\rightarrow\leftarrow\downarrow\uparrow

\newarrowhead{=>}\Rightarrow\Leftarrow{\@cmex7F}{\@cmex7E}

\newarrowhead{harpoon}\rightharpoonup\leftharpoonup\downharpoonleft
\upharpoonleft

\def\twoheaddownarrow{\rlap{$\downarrow$}\raise-.5ex\hbox{$\downarrow$}}
\def\twoheaduparrow{\rlap{$\uparrow$}\raise.5ex\hbox{$\uparrow$}}
\newarrowhead{->>}\twoheadrightarrow\twoheadleftarrow\twoheaddownarrow
\twoheaduparrow

\def\ltvee{\mkern-1mu{\lessthan}\mkern.4mu}
\newarrowtail{vee}\greaterthan\ltvee\vee\wedge

\newarrowtail{littlevee}{\scriptaxis\greaterthan}{\mkern-1mu\scriptaxis
\lessthan}{\scriptstyle\vee}{\scriptstyle\wedge}\ifx\boldmath\CD@qK
\newarrowtail{boldlittlevee}{\scriptaxis\greaterthan}{\mkern-1mu\scriptaxis
\lessthan}{\scriptstyle\vee}{\scriptstyle\wedge}\else\newarrowtail{%
boldlittlevee}{\boldscriptaxis\greaterthan}{\mkern-1mu\boldscriptaxis
\lessthan}{\boldscript\vee}{\boldscript\wedge}\fi

\newarrowtail{curlyvee}\succ{\mkern-1mu{\prec}\mkern.4mu}\curlyvee\curlywedge

\def\rttriangle{\mkern1.2mu\triangleright}
\newarrowtail{triangle}\rttriangle\lhtriangle\dhtriangle\uhtriangle
\newarrowtail{blacktriangle}\blacktriangleright{\mkern-1mu\blacktriangleleft
\mkern.4mu}\dhblack\uhblack\newarrowtail{littleblack}{\scriptaxis
\blacktriangleright\mkern-2mu}{\mkern-1mu\scriptaxis\blacktriangleleft}%
\dhlblack\uhlblack

\def\rtla{\hbox{\setbox0=\lnchar55\dimen0=\wd0\kern-.5\dimen0\ht0\z@\raise
\axisheight\box0\kern-.2\dimen0}}
\def\ltla{\hbox{\setbox0=\lnchar33\dimen0=\wd0\kern-.15\dimen0\ht0\z@\raise
\axisheight\box0\kern-.5\dimen0}}
\def\dtla{\vbox{\setbox0=\rlap{\lnchar77}\dimen0=\ht0\kern-.7\dimen0\box0%
\kern-.1\dimen0}}
\def\utla{\vbox{\setbox0=\rlap{\lnchar66}\dimen0=\ht0\kern-.1\dimen0\box0%
\kern-.6\dimen0}}
\newarrowtail{LaTeX}\rtla\ltla\dtla\utla

\def\rtvvee{\gg\mkern-3mu}
\def\ltvvee{\mkern-3mu\ll}
\def\dtvvee{\vbox{\hbox{$\vee$}\kern-.6ex \hbox{$\vee$}\vss}}
\def\utvvee{\vbox{\vss\hbox{$\wedge$}\kern-.6ex \hbox{$\wedge$}\kern\z@}}
\newarrowtail{doublevee}\rtvvee\ltvvee\dtvvee\utvvee

\def\ltlala{\ltla\kern.3em\ltla}
\def\rtlala{\rtla\kern.3em\rtla}
\def\utlala{\hbox{\utla\raise-.6ex\utla}}
\def\dtlala{\hbox{\dtla\lower-.6ex\dtla}}
\newarrowtail{doubleLaTeX}\rtlala\ltlala\dtlala\utlala

\def\utbar{\vrule height 0.093ex depth0pt width 0.4em}
\let\dtbar\utbar
\def\rtbar{\mkern1.5mu\vrule height 1.1ex depth.06ex width .04em\mkern1.5mu}%
\let\ltbar\rtbar
\newarrowtail{mapsto}\rtbar\ltbar\dtbar\utbar
\newarrowtail{|}\rtbar\ltbar\dtbar\utbar

\def\rthooka{\raisehook{}+\subset\mkern-1mu}
\def\lthooka{\mkern-1mu\raisehook{}+\supset}
\def\rthookb{\raisehook{}-\subset\mkern-2mu}
\def\lthookb{\mkern-1mu\raisehook{}-\supset}

\def\dthooka{\shifthook{}+\cap}
\def\dthookb{\shifthook{}-\cap}
\def\uthooka{\shifthook{}+\cup}
\def\uthookb{\shifthook{}-\cup}

\newarrowtail{hooka}\rthooka\lthooka\dthooka\uthooka\newarrowtail{hookb}%
\rthookb\lthookb\dthookb\uthookb

\ifx\boldmath\CD@qK\newarrowtail{boldhooka}\rthooka\lthooka\dthooka\uthooka
\newarrowtail{boldhookb}\rthookb\lthookb\dthookb\uthookb\newarrowtail{%
boldhook}\rthooka\lthooka\dthookb\uthooka\else\def\rtbhooka{\raisehook
\boldmath+\subset\mkern-1mu}
\def\ltbhooka{\mkern-1mu\raisehook\boldmath+\supset}
\def\rtbhookb{\raisehook\boldmath-\subset\mkern-2mu}
\def\ltbhookb{\mkern-1mu\raisehook\boldmath-\supset}
\def\dtbhooka{\shifthook\boldmath+\cap}
\def\dtbhookb{\shifthook\boldmath-\cap}
\def\utbhooka{\shifthook\boldmath+\cup}
\def\utbhookb{\shifthook\boldmath-\cup}
\newarrowtail{boldhooka}\rtbhooka\ltbhooka\dtbhooka\utbhooka\newarrowtail{%
boldhookb}\rtbhookb\ltbhookb\dtbhookb\utbhookb\newarrowtail{boldhook}%
\rtbhooka\ltbhooka\dtbhooka\utbhooka\fi

\def\dtsqhooka{\shifthook{}+\sqcap}
\def\ltsqhooka{\mkern-1mu\raisehook{}+\sqsupset}
\def\rtsqhooka{\raisehook{}+\sqsubset\mkern-1mu}
\def\utsqhooka{\shifthook{}+\sqcup}
\newarrowtail{sqhook}\rtsqhooka\ltsqhooka\dtsqhooka\utsqhooka

\newarrowtail{hook}\rthooka\lthookb\dthooka\uthooka\newarrowtail{C}\rthooka
\lthookb\dthooka\uthooka

\newarrowtail{o}\hho\hho\circ\circ
\newarrowtail{O}\hhO\hhO{\scriptstyle\bigcirc}{\scriptstyle\bigcirc}

\newarrowtail{X}\lhtimes\rhtimes\uhtimes\dhtimes\newarrowtail+++++

\newarrowtail{Y}\Yright\Yleft\Ydown\Yup

\newarrowtail{harpoon}\leftharpoondown\rightharpoondown\upharpoonright
\downharpoonright

\newarrowtail{<=}\Leftarrow\Rightarrow{\@cmex7E}{\@cmex7F}

\newarrowfiller{=}=={\@cmex77}{\@cmex77}
\def\vfthree{\mid\!\!\!\mid\!\!\!\mid}
\newarrowfiller{3}\equiv\equiv\vfthree\vfthree

\def\vfdashstrut{\vrule width0pt height1.3ex depth0.7ex}
\def\vfthedash{\vrule width\CD@LF height0.6ex depth 0pt}
\def\hfthedash{\CD@AJ\vrule\horizhtdp width 0.26em}
\def\hfdash{\mkern5.5mu\hfthedash\mkern5.5mu}
\def\vfdash{\vfdashstrut\vfthedash}
\newarrowfiller{dash}\hfdash\hfdash\vfdash\vfdash

\newarrowmiddle+++++

\iffalse
\newarrow{To}----{vee}
\newarrow{Arr}----{LaTeX}
\newarrow{Dotsto}....{vee}
\newarrow{Dotsarr}....{LaTeX}
\newarrow{Dashto}{}{dash}{}{dash}{vee}
\newarrow{Dasharr}{}{dash}{}{dash}{LaTeX}
\newarrow{Mapsto}{mapsto}---{vee}
\newarrow{Mapsarr}{mapsto}---{LaTeX}
\newarrow{IntoA}{hooka}---{vee}
\newarrow{IntoB}{hookb}---{vee}
\newarrow{Embed}{vee}---{vee}
\newarrow{Emarr}{LaTeX}---{LaTeX}
\newarrow{Onto}----{doublevee}
\newarrow{Dotsonarr}....{doubleLaTeX}
\newarrow{Dotsonto}....{doublevee}
\newarrow{Dotsonarr}....{doubleLaTeX}
\else
\newarrow{To}---->
\newarrow{Arr}---->
\newarrow{Dotsto}....>
\newarrow{Dotsarr}....>
\newarrow{Dashto}{}{dash}{}{dash}>
\newarrow{Dasharr}{}{dash}{}{dash}>
\newarrow{Mapsto}{mapsto}--->
\newarrow{Mapsarr}{mapsto}--->
\newarrow{IntoA}{hooka}--->
\newarrow{IntoB}{hookb}--->
\newarrow{Embed}>--->
\newarrow{Emarr}>--->
\newarrow{Onto}----{>>}
\newarrow{Dotsonarr}....{>>}
\newarrow{Dotsonto}....{>>}
\newarrow{Dotsonarr}....{>>}
\fi

\newarrow{Implies}===={=>}
\newarrow{Project}----{triangle}
\newarrow{Pto}----{harpoon}
\newarrow{Relto}{harpoon}---{harpoon}

\newarrow{Eq}=====
\newarrow{Line}-----
\newarrow{Dots}.....
\newarrow{Dashes}{}{dash}{}{dash}{}

\newarrow{SquareInto}{sqhook}--->

\newarrowhead{cmexbra}{\@cmex7B}{\@cmex7C}{\@cmex3B}{\@cmex38}
\newarrowtail{cmexbra}{\@cmex7A}{\@cmex7D}{\@cmex39}{\@cmex3A}
\newarrowmiddle{cmexbra}{\braceru\bracelu}{\bracerd\braceld}{\vcenter{%
\hbox@maths{\@cmex3D\mkern-2mu}}}
{\vcenter{\hbox@maths{\mkern2mu\@cmex3C}}}
\newarrow{@brace}{cmexbra}-{cmexbra}-{cmexbra}
\newarrow{@parenth}{cmexbra}---{cmexbra}
\def\rightBrace{\d@brace[thick,cmex]}
\def\leftBrace{\u@brace[thick,cmex]}
\def\upperBrace{\r@brace[thick,cmex]}
\def\lowerBrace{\l@brace[thick,cmex]}
\def\rightParenth{\d@parenth[thick,cmex]}
\def\leftParenth{\u@parenth[thick,cmex]}
\def\upperParenth{\r@parenth[thick,cmex]}
\def\lowerParenth{\l@parenth[thick,cmex]}

\let\hEq\rEq
\let\vEq\uEq

\def\labelstyle{
\ifincommdiag
\textstyle
\else
\scriptstyle
\fi}
\let\objectstyle\displaystyle

\newdiagramgrid{pentagon}{0.618034,0.618034,1,1,1,1,0.618034,0.618034}{1.%
17557,1.17557,1.902113,1.902113}

\newdiagramgrid{perspective}{0.75,0.75,1.1,1.1,0.9,0.9,0.95,0.95,0.75,0.75}{0%
.75,0.75,1.1,1.1,0.9,0.9}

\diagramstyle[
dpi=300,
vmiddle,nobalance,
loose,
thin,
pilespacing=10pt,%
shortfall=4pt,
]

\ifx\CD@qK\else\CD@PK\relax\CD@FF\CD@e\fi\fi

\CD@vE\CD@hK\else\fi\else\fi\cdrestoreat
\usepackage{amssymb}
\usepackage{mathrsfs}
\usepackage{cite}
\usepackage{tikz-cd}
\usepackage{MnSymbol}
\usepackage{a4wide}

\DeclareMathOperator\C{\mathbb C}
\DeclareMathOperator\Z{\mathbb Z}

\newtheorem{theorem}{Theorem}[section]
\newtheorem{lemma}[theorem]{Lemma}

\newtheorem{prop}[theorem]{Proposition}
\theoremstyle{definition}

\theoremstyle{remark}
\newtheorem{remark}[theorem]{Remark}

\numberwithin{equation}{section}

\newcommand{\dontprint}[1]\relax

\newcommand{\iBun}{\mathit{Bun}}
\newcommand{\Th}{\Theta}

\newcommand{\De}{\Delta}
\newcommand{\La}{\Lambda}
\newcommand{\Ga}{\Gamma}
\newcommand{\Aut}{\operatorname{Aut}}
\newcommand{\und}{\underline}
\newcommand{\Pic}{\operatorname{Pic}}

\newcommand{\we}{\wedge}

\renewcommand{\P}{{\mathbb P}}
\newcommand{\A}{{\mathbb A}}
\renewcommand{\AA}{{\mathcal A}}
\newcommand{\wt}{\widetilde}
\newcommand{\ot}{\otimes}
\newcommand{\Hom}{\operatorname{Hom}}
\newcommand{\Ext}{\operatorname{Ext}}

\newcommand{\Om}{\Omega}

\newcommand{\II}{{\mathcal I}}

\renewcommand{\SS}{{\mathcal S}}

\newcommand{\HH}{{\mathcal H}}

\newcommand{\BB}{{\mathcal B}}
\newcommand{\GG}{{\mathcal G}}
\newcommand{\LL}{{\mathcal L}}
\newcommand{\MM}{{\mathcal M}}
\newcommand{\OO}{{\mathcal O}}
\newcommand{\PP}{{\mathcal P}}
\newcommand{\RR}{{\mathcal R}}

\newcommand{\si}{\sigma}
\newcommand{\de}{\delta}
\newcommand{\sub}{\subset}

\newcommand{\Res}{\operatorname{Res}}
\newcommand{\ov}{\overline}

\newcommand{\om}{\omega}
\newcommand{\la}{\lambda}
\renewcommand{\a}{\alpha}
\renewcommand{\b}{\beta}

\newcommand{\tr}{\operatorname{tr}}

\newcommand{\GL}{\operatorname{GL}}

\newcommand{\G}{{\mathbb G}}
\renewcommand{\th}{\theta}
\newcommand{\ga}{\gamma}
\newcommand{\lan}{\langle}
\newcommand{\ran}{\rangle}

\newcommand{\rk}{{\operatorname{rk}}}

\newcommand{\SL}{{\operatorname{SL}}}
\newcommand{\XX}{{\mathcal X}}

\newcommand{\fg}{{\mathfrak g}}

\newcommand{\Bun}{{\operatorname{Bun}}}
\newcommand{\End}{{\operatorname{End}}}
\newcommand{\vol}{{\operatorname{vol}}}

\newcommand{\PGL}{{\operatorname{PGL}}}

\newcommand{\eps}{\epsilon}
\newcommand{\R}{{\mathbb R}}

\newcommand{\cha}{{\operatorname{char}}}
\newcommand{\ess}{{\operatorname{ess}}}
\newcommand{\diag}{{\operatorname{diag}}}
\newcommand{\vareps}{\varepsilon}
\newcommand{\Si}{\Sigma}
\newcommand{\Gr}{{\operatorname{Gr}}}

\title{Compactness of Hecke operators for $\PGL_2$-bundles over local fields}

\author{Alexander Polishchuk}
\thanks{Partially supported by the NSF grant DMS-2349388 and by the Simons Travel grant MPS-TSM-00002745}
\address{
    Department of Mathematics, 
    University of Oregon, 
    Eugene, OR 97403, USA}
  \email{apolish@uoregon.edu}

\begin{document}

\begin{abstract} We prove compactness of Hecke operators on the $L^2$-spaces associated with $\PGL_2$-bundles with parabolic structures at $N$ marked points for a curve of genus $g$ (where $N/2+g-1>0$) over a local field (assuming that the characteristic is zero in the case $N=0$), 
confirming the conjecture of \cite{EFK1,EFK2}. 
\end{abstract}

\maketitle

\section{Introduction}

Let $K$ be a local field of characteristic $\neq 2$,
and let $C$ be a smooth geometrically connected projective curve over $K$ with distinct marked $K$-points $t_1,\ldots,t_N$.
Below we always assume that $N/2+g-1>0$, so either $g\ge 2$, or $g=1$ and $N\ge 1$ or $g=0$ and $N\ge 3$.

Recall that a stable parabolic $\PGL_2$-bundle is {\it regularly stable} if it has no nontrivial automorphisms. 
Let $\MM^{rs}_i$ (where $i=0,1$) denote the degree-parity $i$ component of the Deligne-Mumford stack of regularly stable parabolic $\PGL_2$-bundles on $C$ with parabolic
structures of the weights $(0,1/2)$ at each $t_i$, and let $M^{rs}_i$ be their coarse moduli spaces (which are smooth). 
For every $x\in C(K)$, distinct from $t_i$, there is a partially defined Hecke operator 
$$H_x: L^2(M^{rs}_i(K))\dashrightarrow L^2(M^{rs}_{1-i}(K))$$ 
(see \cite{EFK1}). 
Here we consider the $L^2$-spaces of half-densities. 

It was conjectured in \cite{EFK1} that each $H_x$ extends to a compact operator of the $L^2$-spaces. 
Our main result proves this conjecture (assuming that $\cha(K)=0$ if $N=0$).

\bigskip

\noindent
{\bf Theorem A}. {\it Assume that either $N\ge 1$ or $\cha(K)=0$. Then $H_x$ extends uniquely to a bounded operator of the $L^2$-spaces. Furthermore, this operator is compact.
}

%

\bigskip

Theorem A was known for genus $0$ (see \cite{EFK2}) and for genus $1$ and $K=\C$ (see \cite{Klyuev}).
An analog of Theorem A is also expected to hold for other reductive groups $G$.
It forms a part of the conjectural {\it analytic Langlands program} (see \cite{BK}, \cite{EFK1}) that claims that the Hecke operators associated with $G$-bundles over $C$ have a discrete joint spectrum that should have a description in terms of the Langlands dual group (a conjectural description is known for $K=\C$). 

Another part of this picture, in the case when $K$ is non-archimedean, identifies the algebraic span of Hecke eigenfunctions with a certain Schwartz space associated with 
the stack of $G$-bundles.
Motivated by this connection, we introduced in \cite{KP-L2} the $L^2$ property of an algebraic stack $\XX$ over $K$ 
(stating that a certain $L^2$-norm is finite on the Schwartz space of $\XX$). In an updated version of \cite{KP-L2} we will show that for non-archimedean $K$ (of characteristic zero if $N=0$) and for $C$ (such that $C(K)\neq \emptyset$) the stack of parabolic $\PGL_2$-bundles for $(C,t_1,\ldots,t_N)$ has the $L^2$-property.

The proof of Theorem A 
combines an idea from \cite{EFK2} to use the fact that a sufficiently high power of the Hecke correspondence becomes dominant with an analytic criterion of compactness
of integral operators (see Lemma \ref{Schur-test-lem}). 
The latter criterion is based on $L^s$-bounds for the kernel for $s>1$, which hold in our situation by the result of Glazer, Hendel and Sodin \cite{GHS} 
(see Proposition \ref{Ls-estimate-prop}).




The text is organized as follows. After stating some general results on parabolic $\PGL_2$-bundles in Section \ref{gen-par-bun-sec},
in Section \ref{outline-sec} we give the proof of Theorem A in the case when the number of points $N$ is odd, starting with the case $N\ge 3$. The argument in this case is simpler but all the main features (such as the reference to the results of \cite{GHS}) show up already in this case. The necessary changes for $N=1$ are discussed in 
Sec.\ \ref{N=1-sec}.
Then in Section \ref{even-sec} we give the proof in the case when $N$ is even, $N\ge 2$, by using a simple trick to reduce this to the case of odd $N$.
Finally, in Sec.\ \ref{unmarked-sec} we deal with the technically most difficult case $N=0$. Here we need to assume the characteristic of $K$ to be zero (in order to use Luna's slice theorem).

\medskip

\noindent
{\it Conventions and notation}. We always assume that the characteristic of $K$ is $\neq 2$. 
We denote by $||x||$ the normalized absolute value of $x\in K$ (in particular, for $K=\C$ this is the square of the usual absolute value).

\medskip

\noindent
{\it Acknowledgment and AI statement}. I am grateful to Alexander Braverman, Pavel Etingof and David Kazhdan for useful discussions.
This work was supported in part by a grant of access to OpenAI models through the ChatGPT for Academic Researchers program.
Some of the key proofs were proposed by ChatGPT.
The paper was written by the author, who is responsible for its correctness.

\section{Moduli of parabolic $\PGL_2$-bundles}\label{gen-par-bun-sec}

\subsection{Density result}

Let $(C,t_1,\ldots,t_N)$ be a curve with marked points over $K$, as in the introduction.

Recall that a quasiparabolic bundle structure for a rank $2$ vector bundle $E$ over $C$ is a choice of lines $\ell_i\sub E|_{t_i}$ for $i=1,\ldots,N$.
We consider stable parabolic bundles corresponding to choices of weights $(0,w_i)$, with $0<w_i<1$, at each point. Since the lowest weight is always going to be zero,
in what follows we will only specify $w_i$'s. Recall that we view each line $\ell_i\sub E|_{t_i}$ as defining a filtration 
$$E|_{t_i}=F^0E|_{t_i}\supset F^{w_i}E|_{t_i}=\ell_i\supset F^1E|_{t_i}=0,$$
which is then used to define the induced parabolic structures on line sub- and quotient- bundles (as well as the parabolic degree).

Etingof, Frenkel and Kazhdan in \cite{EFK1}, when defining the $L^2$-spaces on which the Hecke operators are supposed to act, 
work with the coarse moduli ${\iBun}^0_G(C,t_1,\ldots,t_N)$ of regular stable parabolic $G$-bundles, i.e., 
those stable $G$-bundles whose group of automorphisms is equal to the center $Z(G)$ of $G$. 
In the case $G=\PGL_2$ the corresponding stack coincides with its coarse moduli since (due to triviality of the center).
They make a density assumption of the regular stable locus inside the entire moduli stack of quasiparabolic $G$-bundles and state that
it holds for $N/2+g-1>0$ (for the parabolic weights $1/2$).
Since we couldn't find references for this density statement 
in arbitrary characteristic (see however \cite{Faltings}, \cite{BLS}, \cite[App.\ C]{BMW} for the case $g\ge 2$ in characteristic zero),
so we will give the proof for $G=\PGL_2$, allowing more general weights than $1/2$.

\begin{prop}\label{density-prop}
Let \(C\) be a smooth projective geometrically connected curve of genus \(g\) over a field of characteristic \(\neq 2\), with \(N\) distinct marked points $t_1,\ldots,t_N$. 
Fix parabolic weights \(0<w_i<1\) and suppose that
$$g-1+\sum_{i=1}^N\min(w_i,1-w_i)>0.$$
Then the locus of stable bundles is open and dense in each connected component of the stack of quasiparabolic $\PGL_2$-bundles.
The codimension of the complement to regularly stable locus in the stable locus is at least $2g-2+N$.
\end{prop}

\begin{proof}
We can work with parabolic bundles of fixed determinant $\La$ over an algebraically closed field.

We need to estimate the dimension of the locus of parabolic bundles $(E,\ell_1,\ldots,\ell_N)$ admitting a destabilizing sequence 
$$0\to L\to E\to Q=\La L^{-1}\to 0$$
where $\deg(L)=e$.

Let $I\sub\{1,N\}$ be the set of indices such that $L|_{t_i}=\ell_i$.
Then the induced parabolic structure on $L$ is given by $F^{w_i}L|_{t_i}=L|_{t_i}$ for $i\in I$ and $F^{w_j}L|_{t_j}=0$ for $j\not\in I$.
The induced parabolic structure on $Q$ is given by $F^{w_i}Q|_{t_i}=0$ for $i\in I$ and $F^{w_j}Q|_{t_j}=Q|_{t_j}$ for $j\not\in I$.
Hence, the sheaf $\und{\Hom}_{par}(Q,L)$ of parabolic morphisms is given by
$$\und{\Hom}_{par}(Q,L)\simeq LQ^{-1}(-\sum_{j\not\in I}t_j)\simeq L^2\La^{-1}(-\sum_{j\not\in I}t_j).$$

The dimension of the stack of parabolic exact sequences as above (taking into account automorphisms) is 
\begin{align*}
&g+\dim\Ext^1_{par}(Q,L)-1-\dim\Hom_{par}(Q,L)=g-1-\chi(C,\und{\Hom}_{par}(Q,L)\\
&=g-1-\chi(C,L^2\La^{-1}(-\sum_{j\not\in I}t_j))=2g-2+d-2e+N-|I|,
\end{align*}
where $d=\deg(\La)$.

On the other hand, the parabolic degrees are given by
$$p\deg(E)=d+\sum_{i=1}^Nw_i,$$
$$p\deg(L)=e+\sum_{i\in I}w_i,$$
so $L$ is destabilizing if and only if 
$$2e+2\sum_{i\in I}w_i\ge d+\sum_{i=1}^Nw_i,$$
or equivalently,
$$2e-d+|I|\ge \sum_{i\in I}(1-w_i)+\sum_{i\not\in I}w_i.$$

Thus, in this case the dimension is bounded of the extension stack is bounded above
by 
$$2g-2+N-\sum_{i\in I}(1-w_i)-\sum_{i\not\in I}w_i\le 2g-2+N-\sum_i \min(w_i,1-w_i)<3g-3+N,$$
where the last inequality follows from our assumption on the weights.
This shows that unstable loci have positive codimension.

A stable parabolic bundle $E$ defines a regularly stable $\PGL_2$-bundle if and only if $E\not\simeq E\ot \eta$ (as a parabolic bundle) for all nontrivial order $2$ line bundles $\eta$.
Let us fix such $\eta$, and let 
$$\pi:\wt{C}\to C$$
denote the unramified double cover associated with $\eta$. 
We need to bound the dimension of the locus of parabolic bundles such that $E\simeq E\ot \eta$.

For a vector bundle $E$ such that $E\simeq E\ot\eta$ there exists a line bundle $M$ on $\wt{C}$ such that 
$E\simeq \pi_*M$. Then necessarily $\La=\det(E)\simeq \operatorname{Nm}(M)$. In order for the isomorphism $E\simeq E\ot \eta$ to be compatible with parabolic structures,
the corresponding lines in $E|_{t_i}$ should come from the fibers of $M$ at one of the preimages of $t_i$, so there is finitely many such choices.
Thus, the dimension is bounded by $g(\wt{C})-g=g-1$. Hence, its codimension is $\ge 2g-2+N$.
\end{proof}

\begin{remark}
Another option to associate an $L^2$-space to a stack of quasiparabolic bundles is to consider the (partially defined) $L^2$-norm on the Schwartz space of this stack as in 
\cite{KP-L2} and pass to the completion. The $L^2$-property of this stack for $N/2+g-1>0$, together with the argument of \cite[Lem.\ 2.12]{KP-L2}, 
will imply that the resulting $L^2$-space is the same as the one associated with regular stable locus.
\end{remark}

\subsection{Fixing the determinants}

To analyze Hecke operators it is more convenient to work with moduli stacks of all stable parabolic $\PGL_2$-bundles, not only on the regularly stable locus.
However, the corresponding coarse moduli spaces are generally singular, so we will use the $L^2$-spaces attached to the moduli spaces of bundles with fixed determinants
and pass to invariants under a finite group action (see below).
The density provided by Proposition \ref{density-prop} will ensure that the corresponding $L^2$-space of half-densities is the same as for the moduli of regular stable bundles
considered in \cite{EFK1}.

For a line bundle $\La$ on $C$, let $\MM_\La$ denote the stack of rank $2$ stable parabolic bundles $E$ 
(with parabolic structures at $t_1,\ldots,t_N$ of given weights) with a fixed isomorphism $\det(E)\simeq\La$.
Since the automorphism group of every such bundle is $\mu_2$, by \cite[Thm.\ 5.1.5]{ACV} we get a morphism
$$\MM_\La\to M_\La$$
to the corresponding rigidified stack $M_\La$, which is also a coarse moduli space of $\MM_\La$.

Let $\Ga=J[2]$ denote the subgroup of order $2$ points in the Jacobian $J$ of $C$.
The group $\Ga$ acts on $M_\La$ by tensoring, and the stacks of stable parabolic $\PGL_2$-bundles are identified with the quotients
$[M_\La/\Ga]$, where we take $\La$ with $\deg\La\equiv i\mod 2$ (this is proved similarly to the characteristic zero case considered in \cite{BCD}).

The groupoid of $K$-points in $[M_\La/\Ga]$ is then given as
$$[M_{\La}/\Ga](K)=\sqcup_{[T]\in H^1(K,\Ga)} [M_{\La,T}(K)/\Aut_{\Ga}(T)],$$
where $M_{\La,T}$ is a twisted form of $M_{\La}$ associated with the Galois cohomology class $[T]$ (we think of $[T]$ as isomorphism classs of
$\Ga$-torsors over $K$).
Note that here $H^1(K,\Ga)$ is finite (since $K$ is local and $\Ga$ is finite).

Let us set
$$L^2([M_{\La}/\Ga](K)):=\bigoplus_{[T]\in H^1(K,\Ga)}L^2(M_{\La,T}(K))^{\Aut_{\Ga}(T)}.$$
Since the regularly stable locus in $[M_{\La}/\Ga]$ is Zariski dense, we see that this $L^2$-space agrees with the $L^2$-space of the regularly stable locus $M^{rs}_i$ 
in the $\PGL_2$-moduli, where $i\equiv \deg(\La) \mod(2)$.

Thus, our strategy will be to work with spaces $M_{\La}$, as well as their twists $M_{\La,T}$, and Hecke correspondences between them. All the constructions will be
$\Aut_{\Ga}(T)$-equivariant, so this will lead to the claimed results for $\PGL_2$-bundles.
In what follows we focus on the picture with $M_\La$ itself. The results for the twisted forms follow since they are based on geometric properties which are preserved by twisting. 

\section{The case of odd $N$}\label{outline-sec}

Here we consider the case when the number of parabolic points $N$ is odd. First, we assume that $N\ge 3$ and then we will separately consider the case $N=1$ in 
Sec.\ \ref{N=1-sec}.
We also exclude the simple case $(g,N)=(0,3)$ (treated in \cite{EFK2}).


\subsection{Geometry for $N\ge 3$}

There are two geometric inputs: the first is the use of the variation of GIT picture, and the second
is the relative dominance of sufficiently high powers of Hecke correspondences.

Recall that the Hecke modification at $x\in C(K)$ starts with a rank $2$ vector bundle $E$ on $C$, together with a line $\ell\sub E|_x$ and produces
a new rank $2$ vector bundle $E'$, together with a line $\ell'\sub E'|_x$, such that we have an exact sequence of coherent sheaves on $C$,
\begin{equation}\label{Hmod-eq}
0\to E\to E'\to \ell\ot \OO_C(x)/\OO_C\to 0
\end{equation}
and $\ell'$ is the image of the induced map $E|_x\to E'|_x$.
If $E$ in addition has a parabolic structure at $t_1,\ldots,t_N\in C(K)$, and $x\neq t_i$, this parabolic structure carries over to $E'$.
Note that $\deg(E')=\deg(E)+1$.
In this situation we say that $E'$ is an {\it upper Hecke modification of} $E$, and $E$ is an {\it lower Hecke modification of } $E'$.

For a line bundle $\La$ on $C$ let $\MM_\La$ denote the moduli space of stable parabolic rank $2$ bundles on $C$ with determinant $\La$ with parabolic
structures of weights $(0,1/2)$ at each $t_i$. The assumption that $N$ is odd implies that $\MM_\La$ is proper (since in this case stability coincides with semistability).

Let $\pi_\La:\PP_\La\to \MM_\La$ denote the $\P^1$-bundle with the fiber $\P(E|_x)$ over $E$.
Then the Hecke modification at $x$ gives a birational map between these proper spaces
\begin{equation}\label{Hecke-phi-map}
\phi:\PP_\La\dasharrow \PP_{\La'},
\end{equation}
where $\La'=\La(x)$.
The main geometric idea is that we can view the birational map \eqref{Hecke-phi-map} as a particular case of the wall-crossing when a stability condition passes through a wall.
Indeed, for a real number $w$, $0<w<1$, let $\PP_{\La,w}$ denote the moduli space of stable rank $2$ bundles with determinant $\La$, with parabolic structures at $t_1,\ldots,t_N,x$,
where the weights at each $t_i$ are $(0,1/2)$, while the weights at $x$ are $(0,w)$. We also have similar moduli spaces $\PP_{\La',w}$.

\begin{lemma}\label{Hecke-mod-oddN-lem}
(i) The Hecke modification at $x$ gives an isomorphism
$$\PP_{\La,w}\rTo{\sim} \PP_{\La',1-w}.$$

\noindent
(ii) For $0<w<1/2$ one has $\PP_{\La,w}=\PP_\La$ (resp., $\PP_{\La',w}=\PP_{\La'}$).
\end{lemma} 

\begin{proof}
(i) Recall that the stability for $\PP_{\La,w}$ is determined using the parabolic degree functions
$$p\deg_w(E)=\deg(E)+\frac{N}{2}+w,$$
$$p\deg_w(L)=\deg(L)+\frac{\sum_i \eps_{t_i}(L)}{2}+w\cdot \eps_x(L)$$
for a line subbundle $L\sub E$, where for a parabolic point $y$ ($y=t_i$ or $x$), $\eps_y(L)=1$ if $L|_y\sub E|_y$ coincides with the
parabolic line $\ell_y\sub E|_y$ and $\eps_y(L)=0$ otherwise.

Consider the Hecke modification 
$$0\to E\to E'\to \ell_x\ot \OO_C(x)/\OO_C\to 0$$
of a parabolic bundle $(E,\ell_{t_i},\ell_x)$ in $\PP_{\La,w}$,
and let us equip $E'$ with the induced parabolic structure $(E',\ell_{t_i},\ell'_x)$.

There is a bijection between line subbundles of $E$ and of $E'$ defined as follows.
If $L\sub E$ is a line subbundle such that $L|_x\neq \ell_x$ then the composition $L|_x\to E|_x\to E'|_x$ is injective, so
the image $L'$ of the embedding $L\to E\to E'$ is a line subbundle of $E'$. Note that in this case $L'|_x=\ell'_x$.

On the other hand, if $L\sub E$ is such that $L|_x=\ell_x$ then we define $L'\sub E'$ as the saturation of the subsheaf $L\sub E'$, and in this case
the map $L\to L'$ induces an isomorphism $L'\simeq L(x)$. In this case $L'|_x\neq \ell'_x$.

Note that under this correspondence between $L\sub E$ and $L'\sub E'$ we have
$$\eps_{t_i}(L)=\eps_{t_i}(L'), \ \ \eps_x(L)=1-\eps_x(L'),$$
$$\deg(L')=\deg(L)+\eps_x(L).$$
Together with $\deg(E')=\deg(E)+1$ this leads to the identity
$$\frac{p\deg_{w'}(E')}{2}-p\deg_{w'}(L')=\frac{p\deg_w(E)}{2}-p\deg_w(L),$$
where $w'=1-w$. This implies that $w$-stability of $E$ is equivalent to $w'$-stability of $E'$, as claimed.

\noindent
(ii) We need to check that $p\deg_w(E)-2p\deg_w(L)>0$ if and only if $p\deg_0(E)-2p\deg_0(L)>0$, provided $0<w<1/2$.
But this follows from the fact that $p\deg_0(E)-2p\deg_0(L)\in 1/2+\Z$ and
$$p\deg_w(E)-2p\deg_w(L)=[p\deg_0(E)-2p\deg_0(L)]+w(1-2\eps_x(L)),$$
where $|w(1-2\eps_x(L))|<1/2$.
\end{proof}

Thus, the birational map \eqref{Hecke-phi-map} can be viewed as the birational transition  
$$\PP_-(\La):=\PP_{\La,1/2-\vareps}\dasharrow \PP_+(\La):=\PP_{\La,1/2+\vareps},$$ 
where $\vareps>0$ is small (when $\La$ is clear we will skip it from the notation).
Note that $\PP_+(\La)\simeq \PP_-(\La(x))$ by Lemma \ref{Hecke-mod-oddN-lem}.

It is known that such transitions can be viewed as an instance of the variation of GIT quotient.
More precisely, according to \cite{Thaddeus}, our birational map is a flip, with an explicit resolution 
\begin{equation}\label{bir-map-res-eq}
\PP_- \lTo{q_-} \wt{\PP}\rTo{q_+} \PP_+,
\end{equation}
where $q_{\pm}$ is the blow up of a smooth locus $Z_{\pm}\sub \PP_{\pm}$, with the common exceptional divisor $D=q_-^{-1}(Z_-)=q_+^{-1}(Z_+)$. 
In this context we will denote the map $\pi_\La:\PP_\La\to \MM_\La$ and a similar map for $\La(x)$ as $\pi_\pm:\PP_\pm\to \MM_\pm$.

Let $N=2r+1$. A rank $2$ vector bundle $E$ with determinant $\La$, with parabolic structures $\ell_i, \ell_x$ at $t_i,x$ is strictly semistable (for the weight $w=1/2$) 
if and only if $E$ has a line subbundle $L\sub E$, such that 
\begin{equation}\label{str-ss-par-eq}
2\deg(L)+k+\vareps_x(L)=\deg(\La)+r+1,
\end{equation}
where $k=\#\{i\ |\ \ell_i=L|_{t_i}\}$, $\vareps_x(L)=1$ if $\ell_x=L|_x$ and $0$ otherwise. In this case we have an exact sequence of parabolic bundles of equal parabolic slopes,
\begin{equation}\label{par-E-ext-eq}
0\to L\to E\to Q\to 0
\end{equation}
Note that \eqref{str-ss-par-eq} implies that
$$\deg(Q)=\deg(L)+k+\vareps_x(L)-r-1.$$
 
For a nonsplit extension of parabolic bundles \eqref{par-E-ext-eq}, $L$ is a unique destablizing parabolic line subbundle since any other such subbundle would split
the extension. The parabolic bundle $E$ fitting into this extension 
remains stable for $w=1/2-\vareps$ if $\vareps_x(L)=1$ (since $L$ does not destabilize $E$ in the stability corresponding to $w$). 
Thus, the components of $Z_-\sub \PP_-$ are numbered by subsets $I\sub \{1,\ldots,N\}$ such that $|I|\equiv \deg(\La)+r \mod 2$: 
the component $Z_{-,I}\sub Z_-$ corresponds to parabolic bundles in $\PP_-$ such that $\{i:\ |\ \ell_i=L|_{t_i}\}=I$ (and such that $L|_x=\ell_x$).
These components are disjoint for different $I$.

Each component $Z_{-,I}$ is a projective bundle $\P(\AA_I)$ over the Jacobian $J_d$ of degree $d=(\deg(\La)+r-|I|)/2$ with the fiber 
$\P(\Ext^1_{par}(Q,L))$ over $L$, where $Q=\La\ot L^{-1}$ (so $\deg(Q)=\deg(L)+|I|-r$), $L$ and $Q$ are equipped with parabolic structures as in the extension \eqref{par-E-ext-eq}. 

As in the proof of Proposition \ref{density-prop} we have
$$\und{\Hom}_{par}(L,Q)=QL^{-1}(-x-T_I), \ \ \und{\Hom}_{par}(Q,L)=LQ^{-1}(-T_{I^c}),$$
where $T_I=\sum_{i\in I} t_i$ and $T_{I^c}=\sum_{j\not\in I} t_j$, 
Thus, 
$$\deg(\und{\Hom}_{par}(L,Q))=\deg(\und{\Hom}_{par}(Q,L))=-r-1,$$
Since the spaces of parabolic extensions are obtained by taking $H^1$ of $\und{\Hom}_{par}$, by Riemann-Roch we get that 
$$\dim \Ext^1_{par}(Q,L)=\dim \Ext^1_{par}(L,Q)=g+r.$$

Thus, the vector bundle $\AA_I$ over the Jacobian $J_d$ with the fibers $\Ext^1_{par}(Q,L)$ has rank $g+r$,
as does the similar bundle $\BB_I$ over $J_d$ with the fibers $\Ext^1_{par}(L,Q)$. The projectivization of $\BB_I$ gives a connected component
$$Z_{+,I}\simeq \P(\BB_I)\sub Z_+,$$ 
such that 
\begin{equation}\label{DI-product-eq}
D_I:=q_-^{-1}(Z_{-,I})=q_+^{-1}(Z_{+,I})\simeq \P(\AA_I)\times_{J_d} \P(\BB_I).
\end{equation}
Here $Z_{+,I}$ corresponds to parabolic bundles in $\PP_+$ equipped with $Q\sub E$ that becomes destabilizing at $w=1/2$ and such that
$\{i:\ |\ \ell_i=Q|_{t_i}\}=I^c$ and $\ell_x\neq Q|_x$. Note that when we identify $\PP_+=\PP_+(\La)$ with $\PP_-(\La(x))$ then for the parabolic bundle $E'\in \PP_-(\La(x))$ 
associated with $E\in \PP_+(\La)$, is still equipped with the subbundle $Q\sub E'$ but this time $Q|_x$ coincides with the parabolic structure on $E'|_x$ (see the proof of
Lemma \ref{Hecke-mod-oddN-lem}(i)). 

Note that $\dim\PP_\pm=3g+2r-1$, $\dim Z_{\pm,I}=2g+r-1$, so the codimension of $Z_{\pm,I}$ is $g+r$.
Hence, by \cite[Thm.\ 4.8 and Sec.\ 7]{Thaddeus}, 
the transformation $\PP_-\dasharrow \PP_+$ near this component is a standard $(m,m)$-flop (where $m=g+r-1$) blowing up the projective bundle $Z_{-,I}$ to $D_I$
and then blowing down in a different direction. Furthermore, one has
\begin{equation}\label{normal-bun-eq}
\OO(D_I)|_{D_I}\simeq \OO(-1,-1)
\end{equation}
(see the proof of \cite[Thm.\ 1.15]{Thaddeus}).

\begin{lemma}\label{fin-unram-lem}
Assume $N\ge 3$. Then the projections $Z_\pm\to \MM_\pm$ are finite unramified representable (so become closed embeddings of each branch after \'etale localization).
\end{lemma}

\begin{proof}
We consider the map $Z_-\to \MM_-$; the case of the second projection is similar. Recall that this projection associates with a parabolic extension \eqref{par-E-ext-eq} the parabolic bundle $E$, where we consider only the parabolic structures at the points $(t_j)$. Hence, the kernel of its tangent map is
$$\Hom_{par}(L,Q)=H^0(QL^{-1}(-\sum_{i\in I} t_i)).$$
Since $\deg(QL^{-1}(-\sum_{i\in I} t_i))=-r\le -1$, this space is zero. 

The projection is representable because automorphisms of the pair $(L\sub E)$ are determined by automorphisms of $E$.
It is also proper, hence finite. 
\end{proof}

The definition of the Hecke operator involves the Beilinson-Drinfeld determinant isomorphism: for a fixed trivialization of $T_xC$,
we have
$$\a_{BD}:\phi^*\pi_+^*\om_{\MM_+}\rTo{\sim}\pi_-^*\om_{\MM_-}\ot \om_{\PP_-/\MM_-}^2$$
on the domain of $\phi$, i.e., on $\PP_-\setminus Z_-$. 

\begin{lemma}\label{BD-order-lem} 
We can view $\a_{BD}$ as a morphism 
\begin{equation}\label{a-BD-isom-pm-eq}
\a_{BD}:q_+^*\pi_+^*\om_{\MM_+}|_U\rTo{\sim} q_-^*(\pi_-^*\om_{\MM_-}\ot \om_{\PP_-/\MM_-}^2)|_U,
\end{equation}
where $U=\wt{\PP}\setminus D$.
Then $\a_{BD}$ has a pole of order $1$ on each connected component $D_I$ of the exceptional divisor $D$.
\end{lemma}

\begin{proof}
Since $\a_{BD}$ is an isomorphism over the complement of $D$, we know that
$$q_-^*(\pi_-^*\om_{\MM_-}\ot \om_{\PP_-/\MM_-}^2)\simeq q_+^*\pi_+^*\om_{\MM_+}(c_ID_I)$$
in a neighborhood of $D_I$ for some $c_I\in\Z$ and we need to check that $c_I=-1$.
Since the birational transformation from $\PP_-$ to $\PP_+$ is a flop, we have
$$q_+^*\om_{\PP_+}\simeq q_-^*\om_{\PP_-}.$$
Hence, we can rewrite the above isomorphism as
\begin{equation}\label{a-BD-isom-pole-aux-eq}
q_-^*\om_{\PP_-/\MM_-}\ot q_+^*\om_{\PP_+/\MM_+}\simeq \OO_{\wt{\PP}}(c_ID_I).
\end{equation}

Recall (see \eqref{DI-product-eq}) that $D_I$ is isomorphic to the fibered product of two projective bundles over $J_d$, and
$$\OO(D_I)|_{D_I}\simeq \OO(-1,-1).$$
Let us fix a line bundle $L\in J_d$ and consider the corresponding embedding 
$$\P(A)\sub \P(A)\times \P(B)\sub D_I,$$
where $A=\AA_I|_L$, $B=\BB_I|_L$.
Then $\OO(D_I)|_{\P(A)}\simeq \OO(-1)$, while $q_+$ contracts $\P(A)$ to a point. Hence, to find $c_I$, we only have to calculate
the restriction of $\om_{\PP_-/\MM_-}$ to $\P(A)$.

For a parabolic family $(E, \ell\sub E|_x)$, we have
\begin{equation}\label{rel-om-line-formula-eq}
\om_{\PP_-/\MM_-}\simeq \det(E|_x)^{-1}\ot \ell^2.
\end{equation}
For our family over $\P(A)$, the universal bundle $E$ over $C\times \P(A)$ fits into an exact sequence
$$0\to L\boxtimes \OO(1)\to E\to Q\to 0,$$
where $Q=\La\ot L^{-1}$, and the universal line in $E|_x$ is given by $L|_x\ot \OO(1)$. We have 
$$\det(E|_x)\simeq L|_x\ot Q|_x\ot \OO(1), \ \ \ell\simeq L|_x\ot \OO(1), \ \text{ hence}$$
$$\om_{\PP_-/\MM_-}|_{\P(A)}\simeq L|_x\ot Q^{-1}|_x\ot \OO(1).$$

Thus, restricting \eqref{a-BD-isom-pole-aux-eq} to $\P(A)$, we get $\OO(1)\simeq \OO(-c_I)$, which gives $c_I=-1$.
\end{proof}


One final geometric ingredient (which shows up already in the genus $0$ case considered in \cite{EFK2}) is the following observation.
Let 
$$\MM_-\lTo{p_-} \HH^{st}=\HH^{st}_x\rTo{p_+}\MM_+$$ 
be the stable Hecke correspondence (corresponding to simple modifications at $x$) between the stable loci 
($\HH^{st}$ is common open locus in $\PP_\pm$).
Note that the maps $p_\pm$ are smooth and open and their fibers are nonempty open subsets of $\P^1$ (the fact that they are nonempty follows from Lemma \ref{fin-unram-lem}).

\begin{lemma}\label{dominance-lem} Assume $\cha(K)\neq 2$.
Let $\MM_+\lTo{q} \HH^{2m}\rTo{p} \MM_+$ denote the $(2m)$-th power of the stable Hecke correspondence $\HH^{st}$. Then there exists $m\ge 1$ such that 
for each geometric point $E\in \MM_+$, the map $q^{-1}(E)\to \MM_+$, induced by $p$, is dominant and generically smooth.
\end{lemma}

\begin{proof}
Let $Q_r(E)$ denote the space of all chains $E=E_0\to E_1\to\ldots\to E_r$ of $r$ elementary Hecke modifications at $x$, starting with $E$ (where we view all $E_i$ as $\PGL_2$-bundles).
These spaces are smooth and geometrically irreducible (as iterated $\P^1$-bundles).
Let $C_r(E)\sub Q_r(E)$ denote the open locus where all $E_{i}$ are stable. For $r=2m$, we consider the map
$$e_{2m,E}:C_{2m}(E)\to \MM_+$$
sending the chain $E\to E_1\to \ldots\to E_{2m}$ to $E_{2m}$. 

We claim that there exists $m=m_E\ge 1$, such that the map
$$C_{2m}(E)\to \MM_+$$
is dominant and smooth on a dense open subset in $C_{2m_E}(E)$.
Indeed, it follows from the results of Heinloth (see \cite[Prop.\ 4(4), Lem.\ 6, and Cor.\ 8]{H}) that there exists an irreducible smooth variety $U$ and a smooth morphism $U\to \MM_+$ which factors through a morphism $h:U\to Q_{2m}(E)$ for some $m$. 
More precisely, we consider the parahoric group scheme $\GG_E$ of automorphisms of $E$ of determinant $1$, preserving the parabolic structures at all $t_i$.
Heinloth's result gives $U$ as above with a smooth morphism $U\to \GG_E$ factoring through the affine Grassmannian $\Gr_{\SL_2}$.
Shrinking $U$ we can assume that the obtained parabolic bundles are stable. Let $m$ be the smallest such that $f:U\to \Gr_{\SL_2}$ factors through the closure of the Schubert cell
$\Gr_{\le m}$. Since $Q_{2m}(E)\to \Gr_{\le m}$ is an isomorphism over the top Schubert cell, shrinking $U$, we get that $f$ factors through $Q_{2m}(E)$. 

Since the composed map $U\to \MM_+$ has surjective differential, it follows that at any point in $h(U)$ the map
$Q_{2m}(E)\to \MM_+$ has surjective differential. Hence, the map $Q_{2m}(E)\to \MM_+$ is generically smooth. Since the locus $C_{2m}(E)\sub Q_{2m}(E)$ is open dense,
the same is true about the map $C_{2m}(E)\to \MM_+$. Since smooth maps are open, we also get that the latter map is dominant.

Now we need to prove the existence of $m$ as above independent of $E$.
Let $W_m\sub \HH^{2m}$ denote the open subset of points $x$ at which the morphism $q^{-1}(q(x))\to \MM_+$ induced by $p$ has surjective differential. Then the above argument
shows that $\cup_m q(W_m)=\MM_+$. 

Furthermore, it is easy to see that $q(W_m)\sub q(W_{m+1})$. Indeed, suppose $Q_{2m}(E)\to \MM_+$ has surjective differential at some point $x$, and let 
$\wt{Q}_{2m}(E)\sub Q_{2m+2}(E)$ denote a closed subscheme such that the last two Hecke modifications are opposite. Then we have a commutative diagram
\begin{diagram}
\wt{Q}_{2m}(E)&\rTo{}&Q_{2m+2}(E)\\
\dTo{\wt{q}}&&\dTo{p}\\
Q_{2m}(E)&\rTo{p}&\MM_+
\end{diagram}
where $\wt{q}$ is smooth. This implies that the differential of $p:Q_{2m+2}(E)\to\MM_+$ is surjective at any point of $\wt{Q}_{2m}(E)$ over $x$.

Since $\MM_+$ is quasicompact and $q(W_m)$ are open, it follows that there exists $m$ such that $q(W_m)=\MM_+$.
\end{proof}

\subsection{Operator norm bounds}\label{boundedness-sec}

We will first give a proof of boundedness. and then apply the same argument to show that the Hecke operators are approximated in the operator norm on $L^2$
by the regularized Hecke operators (see \eqref{Hecke-reg-op-eq} below).

The Hecke operator $H_x:\SS(U_+)\to L^2(\MM_-)$ (where $U_+\sub \MM_+$ is a nonempty open locus) is given by 
$$H_x(f)=\pi_{-*}(||\a_{BD}||^{1/2}\phi^*\pi_+^*f).$$  
Hence, to show boundedness of $H_x$ it is enough to prove existence of a constant $C>0$
such that for smooth half-densities with compact supports $f_+$ and $f_-$ on $\MM_+$ and $\MM_-$,
\begin{equation}\label{operator-norm-integral-eq}
\int_{U}q_-^*\pi_-^*|f_-|\cdot ||\a_{BD}||^{1/2}q_+^*\pi_+^*|f_+|\le C ||f_-||_2\cdot ||f_+||_2.
\end{equation}

We can use a partition of unity on $\wt{\PP}$ and work with localized Hecke operators (in which $\wt{\PP}(K)$ is replaced by a small compact subset $\Omega\sub \wt{\PP}(K)$),
so that we can use a local equation $\tau=0$
for the exceptional divisor $D$. Since $q_\pm:\wt{\PP}\to \PP_\pm$ are both blow ups in codimension $m+1$, pull-backs of regular top forms
under $q_\pm$ acquire zeros of order $m$. On the other hand, $\a_{BD}$ has a pole of order $1$ at each component of $D$.

Therefore, choosing smooth positive measures on all our spaces, we can bound the above integral by a constant multiple of the integral of the form
$$\int_{\Om} ||\tau||^{m-1/2} (\pi_-q_-)^*|f_-|\cdot (\pi_+q_+)^*|f_+|\cdot d\la,$$
where $f_\pm$ are now functions on $\MM_{\pm}$ and $d\la$ is a smooth nonnegative measure on $\wt{\PP}$.
Note that here the pull-back of the half-density on each side contributes the factor $||\tau||^{m/2}$, while $||\a_{BD}||^{1/2}$ contributes $||\tau||^{-1/2}$.
By the Cauchy-Schwarz inequality, we are reduced to bounding each of the integrals
$$\int_{\Om} ||\tau||^{m-1/2} (\pi_\pm q_\pm)^*|f_\pm|^{2} d\la.$$
In other words, we need bounds on the push-forwards $(\pi_\pm q_\pm)_*(||\tau||^{m-1/2}d\la)$ on $\MM_\pm$.
These bounds are easily obtained from the local model for the map $\pi_\pm q_\pm$: it looks like the composition
\begin{equation}\label{local-blow-up-eq}
f: B_{(x_1=\ldots=x_m=u=0)}(\A^{n+m+1}_{a,x,u})\to \A^{n+m+1}_{a,x,u}\to A^{n+m}_{a,x},
\end{equation}
where in the middle we consider the affine space with coordinates $a_1,\ldots,a_n,x_1,\ldots,x_m,u$ and the source is the blow up
of the locus $x_1=\ldots=x_m=u=0$. The following lemma then gives the needed bound.

\begin{lemma}\label{blow-up-bound-lem}
Let $\tau=0$ be an equation of the exceptional divisor over some Zariski open subset in the source of the map \eqref{local-blow-up-eq},
and let $d\la$ denote a smooth density compactly supported in the domain of $\tau$. Then for any $\de$, $0<\de<1/2$, the push-forward
$f_*(||\tau||^{m-1/2-\de})$ has bounded density.
\end{lemma}

\begin{proof}
Let us analyze the map from each of the affine charts on the blow-up. Namely, on the $u$-chart, we have
coordinates $(a_1,\ldots,a_n,y_1,\ldots,y_m,\tau)$ such that $u=\tau$ and $x_i=\tau y_i$. Then we have
$$da dy du=||\tau||^{-m} da dx d\tau,$$
so the statement follows from boundedness of the integral of $||\tau||^{-1/2-\de}d\tau$ over a uniformly bounded subset. 

On the $x_1$-chart, set $x_1=\tau$, $x_j=\tau y_j$ for $j>1$, and $u=\tau v$.
Then we use $(a,y_2,\ldots,y_m,\tau,v)$ as coordinates. Since
$$da dy d\tau dv = ||\tau||^{-m+1} da dx' d\tau dv,$$
we are reduced to boundedness of the integral of $||\tau||^{1/2-\de}d\tau$.
\end{proof}

For the proof of compactness we need to consider the regularized (localized) Hecke operators $H_{x,\vareps}$ for $\vareps>0$, given by
\begin{equation}\label{Hecke-reg-op-eq}
H_{x,\vareps}(f)=\pi_{-*}(\varphi\cdot\chi_\vareps\cdot ||\a_{BD}||^{1/2}\phi^*\pi_+^*f),
\end{equation}
where $\varphi$ is one of the compactly supported smooth functions from a partition of unity on $\wt{\PP}$ (below we will stop mentioning $\varphi$ for brevity),
$\chi_\vareps$ is a cutoff function on $\Om\sub\wt{\PP}(K)$ of the form $\chi_\vareps=\chi(||\tau||/\vareps)$, where $\chi$ is a smooth function on $\R$
such that $0\le \chi\le 1$, $\chi(x)=0$ if $x\le 1/2$ and $\chi(x)=1$ if $x\ge 1$. 
In particular, for $\de>0$ we have
\begin{equation}\label{chi-vareps-bound}
1-\chi_\vareps\le \vareps^\de\cdot ||\tau||^{-\de}.
\end{equation}

This implies that the above argument also gives a bound 
\begin{equation}\label{Hecke-reg-appr-eq}
||H_{x,\vareps}-H_x||\le C\cdot \vareps^{\de}
\end{equation}
for $0<\de<1/2$. Indeed, using \eqref{chi-vareps-bound}, we see that in the above argument the factor $||\tau||^{m-1/2}$ gets replaced by
$\vareps^{\de}\cdot ||\tau||^{m-\de-1/2}$, and we can apply Lemma \ref{blow-up-bound-lem}.

\subsection{Compactness}

As in \cite{EFK2}, we check compactness of the sufficiently high power of the Hecke operators. More precisely,
we use regularized Hecke operators $H_{x,\vareps}$ depending on $\vareps>0$ (see \eqref{Hecke-reg-op-eq}) and setting
$$P_{x,\vareps}=H^*_{x,\vareps}H_{x,\vareps}: L^2(\MM_+)\to L^2(\MM_+),$$
first prove compactness
of $P_{x,\vareps}^d$ for sufficiently large $d$. This implies compactness of $H_{x,\vareps}$ and then we deduce compactness of $H_x$
from \eqref{Hecke-reg-appr-eq}.

The operator $H^*_{x,\vareps}$ adjoint to $H_{x,\vareps}:L^2(\MM_+)\to L^2(\MM_-)$ can be identified with a similar regularized Hecke operator 
$L^2(\MM_-)\to L^2(\MM_+)$. Thus, $P_{x,\vareps}^d$ corresponds to the compositions of $2d$ regularized Hecke operators. 

The proof of compactness of $P_{x,\vareps}^d$ is based on the following simple consequence of the Schur test.

\begin{lemma}\label{Schur-test-lem}
Let $(X,\mu_X)$ and $(Y,\mu_Y)$ be measure spaces of finite volume, and let $K(x,y)$ be a measurable function on $X\times Y$. 
Assume that there exists $s>1$, such that
$$\ess \sup_{x\in X} \int_Y |K(x,y)|^s\mu_Y<\infty, \ \ \ess \sup_{y\in Y} \int_X |K(x,y)|^s\mu_X<\infty.$$
Then 
$$H_K:f(x)\mapsto \int_X f(x)K(x,y)\mu_X$$
is a compact operator $L^2(X)\to L^2(Y)$.   
\end{lemma}

\begin{proof}
For each $R>0$, let us set $K^{\le R}:=K\cdot \de_{|K|\le R}$. Since $K^{\le R}$ is bounded and the volumes are finite, it follows that $K^{\le R}$ is square-integrable on $X\times Y$.
Hence, for each $R>0$ the operator $H_{K^{\le R}}$ is Hilbert-Schmidt, hence compact.

Next, we will estimate the $L^2$ operator norm of $H_K-H_{K^{\le R}}$. Since $s>1$, we have
$$|K-K^{\le R}|=|K|\cdot \de_{|K|>R}\le |K|^s\cdot R^{1-s}.$$
Therefore, there exists $C>0$, such that for almost all $y\in Y$,
$$\int_X |K-K^{\le R}|(x,y) \mu_X\le R^{1-s} \int_X |K(x,y)|^s \mu_X\le R^{1-s}\cdot C,$$
and for almost $x\in X$,
$$\int_Y |K-K^{\le R}|(x,y) \mu_Y\le R^{1-s} \int_Y |K(x,y)|^s \mu_Y\le R^{1-s}\cdot C.$$
By the Schur test (see e.g.\ \cite[Thm.\ 5.2]{HS}), this implies the inequality for the $L^2$ operator norm
$$||H_K-H_{K^{\le R}}||_{L^2}\le R^{1-s}\cdot C.$$
This goes to zero as $R\to \infty$, hence, $H_{K^{\le R}}\to H_K$ with respect to the operator norm. It follows that $H_K$ is compact.
\end{proof}

To check that the assumptions of Lemma \ref{Schur-test-lem} are satisfied for the kernel $K=K_{d,\vareps}$ on $\MM_+\times \MM_+$ giving the operator $P_{x,\vareps}^d$,
we will use Lemma \ref{dominance-lem} together with the following result (cf.\ \cite{GHS}).

\begin{prop}\label{Ls-estimate-prop} 
Suppose we have a diagram with smooth $K$-varieties,
\begin{diagram}
X&\rTo{f}&Y\\
\dTo{\pi}\\
B
\end{diagram}
where $\pi$ is smooth of relative dimension $n$ with irreducible fibers and $m=\dim Y\le n$. 
We think of $f$ as a family of morphisms $f_b:X_b=\pi^{-1}(b)\to Y$ parametrized by $b\in B$.
Let $\Om\sub X(K)$ be compact. Assume that for every $x\in \Om$, the map $f_{\pi(x)}$ is dominant and generically smooth.
Then for a smooth nonnegative relative density $\mu_{X/B}$ supported on $\Om$ and a smooth positive density $\mu_Y$ on $Y$,
there exists $s>1$ such that for any $b\in B(K)$, one has
$$f_{b*}(\mu_{X/B}|_{X_b})=k_b(y)\cdot \mu_Y$$
for a measurable function $k_b(y)$ on $B\times Y$ such that
$$\ess \sup_{b\in B(K)} ||k_b(y)||_{L^s(Y)} <\infty.$$
\end{prop}

\medskip

\begin{proof}[Proof of Theorem A for $N$ odd, $N\ge 3$]
Applying Proposition \ref{Ls-estimate-prop} to $B=Y=\MM_+$ and $X=\HH^{2d}$ with $d$ sufficiently large as in Lemma \ref{dominance-lem}, $n=2d$ and $m=d$, where the needed dominance and generic smoothness follow from
Lemma \ref{dominance-lem}, gives the assumptions needed for Lemma \ref{Schur-test-lem} to conclude that $P_{x,\vareps}^d$ is compact.
Note that we apply Proposition \ref{Ls-estimate-prop} to both orientations of the Hecke correspondence to check both assumptions in Lemma \ref{Schur-test-lem}.
It follows that $H_{x,\vareps}$ is compact, and therefore, by \eqref{Hecke-reg-appr-eq}, $H_x$ is compact.
\end{proof}

It remains to prove Proposition \ref{Ls-estimate-prop} (essentially following \cite{GHS}). One can argue \'etale locally on $X$, so we can assume that
$$X=\A^{n+k}_{b_1,\ldots,b_k,x_1\ldots,x_n}, \ \ B=\A^k_{b_1,\ldots,b_k}, \ \ Y=\A^m_{y_1,\ldots,y_m},$$ 
$\pi$ is the natural projection $(b,x)\mapsto b$, and $f(b,x)=(f_1(b,x),\ldots,f_m(b,x))$. 
We work near some point $(b_0,x_0)\in X$. 

The generic smoothness assumption guarantees that one of the minors 
$$M_I=\det\left(\frac{\partial(f_1,\ldots,f_m)}{\partial(x_i)_{i\in I}}\right)$$
is not identifically zero on $X_{b_0}$, where $I\sub \{1,\ldots,n\}$, $|I|=m$. 
We denote by $r\ge 0$ the order of the first nonzero homogeneous term of the expansion of $M_I(b_0,x)$ at $x=x_0$. 
The case $r=0$ (i.e., when $M_I$ is invertible near $(b_0,x_0)$) is easy. In the case $r\ge 1$
 we claim that the assertion holds (with $X$ replaced by a neighborhood of $(b_0,x_0)$) for any $s$, $1<s<1+1/r$.
Without loss of generality we can assume $I=\{1,\ldots,m\}$.

The idea is to consider the change of variables
$$F_I:(b,x_1,\ldots,x_n)\mapsto (b,y_1,\ldots,y_m,z)=(b,f_1,\ldots,f_m,x_{m+1},\ldots,x_n),$$
which is quasi-finite on the open $M_I\neq 0$.
We have $dx_1\ldots dx_n=||M_I||^{-1}\cdot dy dz$. Let $\mu_{X/B}=\varphi(b,x)dx_1\ldots dx_n$.
We can view $\varphi(b,x)$ as a multivalued function of $(b,y,z)$, and we 
are interested in the $L^s$-norms of $k_b(y)=\int \varphi(b,y,z)||M_I||^{-1} dz$.
Since the integrand is supported on $Y(K)\times Z_0$ for some compact $Z_0\sub Z(K)$, by H\"older inequality, we have
$$|k_b(y)|^s\le C\cdot \int \varphi(b,y,z)^s||M_I||^{-s}dz.$$
Hence,
$$||k_b(y)||^s_{L^s}\le C'\cdot \int_{F_I(\Om)} ||M_I||^{-s}dydz=C'\cdot \int_{\Om\cap X_b} ||M_I||^{-(s-1)}dx$$
(to be precise the last equality has to be modifed slightly on the strata where the inverse to $F_I$ has more than one branch). 

To bound the latter integral, we change the coordinates $x_1,\ldots,x_n$ linearly so that the coefficient of $x_1^r$ in the expansion of $M_I(b_0,x)$
is nonzero. Shrinking the neighborhood of $(b_0,x_0)$ and using the Weierstrass preparation theorem (see \cite[Sec.\ 5.2]{BGR} in the non-archimedean case),
we can assume that $M_I=u(b,x)\cdot P_{b,x_2,\ldots,x_n}(x_1)$, where $u$ is invertible and $P$ is a monic polynomial in $x_1$ of degree $r$.
It remains to integrate first in the $x_1$ direction and use the estimate below.

\begin{lemma}\label{monic-int-lem} 
Let $P(t)\in K[t]$ be a monic polynomial of degree $r\ge 1$, and let $0<\th<1/r$. Then for any $c>0$, there exists a constant $C=C(c,r,\th)$
such that 
$$\int_{|t|\le c} ||P(t)||^{-\th}dt\le C.$$
\end{lemma}

\begin{proof}
Factoring $P$ over $\ov{K}$ and using H\"older inequality, we reduce ourselves to the degree one case $P(t)=t-a$ (where $a$ is possibly from an algebraic extension of $K$).
In this case the assertion follows from the inequality
$$\int_{|t|\le c} ||t-a||^{-\th}dt\le \int_{||t-a||\le 1}||t-a||^{-\th}dt+\vol(||t||\le c).$$
\end{proof}

The above argument also works for the proof of the following result that we will use later.

\begin{lemma}\label{ideal-norm-int-lem}
Let $\pi:X\to S$ be a smooth morphism of smooth varieties over $K$, and let $\Om\sub X(K)$ be compact. Suppose $\II\sub \OO_X$ is a sheaf of ideals, such that
for every $x\in \Om$, the restriction of $\II$ to $X_{\pi(x)}\sub X$ has a nonzero stalk at $x$. Let $\de$ denote a norm of the ideal $\II$, 
which a continuous function, locally comparable to
the maximum of the absolute values of local generators of $\II$. Let $\mu_{X_s}$ denote a smooth positive relative density for $\pi$.
Then there exist $\th>0$ and $C>0$ such that for any $s\in S(K)$,
$$\int_{\Om\cap X_s(K)} \de^{-\th}\mu_{X_s}\le C.$$ 
\end{lemma}

\begin{proof} 
We can assume that $X=S\times \A^n$, and as above, reduce to a neighborhood of a point $(s_0,x_1,\ldots,x_n)$ where there is $f\in \II$ 
such that $f(s_0,x_1,\ldots,x_n)$ has a nonzero expansion in $x_1,\ldots,x_n$ (for fixed $s_0$). Let $r$ denote the smallest order of a monomial in this expansion.
We can assume $r>0$. Then changing variables and applying the Weierstrass preparation theorem, as above we show (using Lemma \ref{monic-int-lem}) that $\th<1/r$ works.
\end{proof}
 
\subsection{The case $N=1$}\label{N=1-sec}
 
Here we consider the case $N=1$ (and $g\ge 1$).
In this case the description of the Hecke correspondence in terms of the birational map \eqref{bir-map-res-eq} between the parabolic moduli spaces is still valid,
however, some arguments have to be modified. For $g>1$, 
there is only one component in the exceptional divisor $D\sub\wt{P}$ in this case: $D=D_I$ where $|I|=0$ if $\deg(\La)$ is even and
$|I|=1$ if $\deg(\La)$ is odd. 

The case $g=1$ is special since in this case $Z_\pm\sub \PP_\pm$ are Cartier divisors (both isomorphic to $\Pic^0(C)$), so we have identifications
of both $\PP_-$ and $\PP_+$ with $\wt{\PP}$, and $Z_-=Z_+=D$ under these identifications.
Thus, in this case $D\simeq Z_\pm$. We have the following analog of Lemma \ref{BD-order-lem}.

\begin{lemma}\label{BD-order-ell-lem}
In the case $g=1$, $N=1$, the isomorphism $\a_{BD}$ over $\wt{\PP}\setminus D$ (see \eqref{a-BD-isom-pm-eq}) has a pole of order $1$ at the wall divisor $D$.
\end{lemma} 

\begin{proof} Without loss of generality, we can assume that $\deg(\La)=1$. We have $D=D_{\{1\}}$, so $\deg(L)=0$, and $Z_-\sub \PP_-$ 
is the projectivized space of extensions
$$0\to L\to E\to Q\to 0,$$
where $Q=\La L^{-1}$, with the parabolic structure at $t_1$ (resp., at $x$) given by $\ell_1=L|_{t_1}$ (resp., by $\ell_x=L|_x$).
Thus, 
$$\AA|_L=\Ext^1_{par}(Q,L)\simeq H^1(C,\La^{-1}L^2),$$
or universally over $\Pic^0(C)$,
$$\AA\simeq R^1\pi_*(p_C^*\La^{-1}\ot \LL^2),$$
where $\LL$ is the normalized Poincar\'e line bundle over $C\times\Pic^0(C)$, $p_C$ and $\pi$ are projections to $C$ and $\Pic^0(C)$, respectively.

Similarly, $Z_+\sub \PP_+(\La)\simeq \PP_-(\La(x))$ is the projectivization of the space of parabolic extensions of $L(x)$ by $Q=\La L^{-1}$, so  
$$\BB\simeq R^1\pi_*(p_C^*(\La(-x-t_1)\ot \LL^{-2})).$$

The fiber at $x$ of the universal parabolic bundle $E$ over $C\times Z_-\simeq C\times \Pic^0(C)$ is an extension of $Q|_x$ by $L|_x\ot \AA^{-1}$, with 
$\ell_x=L|_x\ot \AA^{-1}$.
Hence, using \eqref{rel-om-line-formula-eq}, we get
$$\om_{\PP_-/\MM_-}\simeq Q|_x^{-1}\ot L|_x\ot \AA^{-1}.$$

Similarly,  the fiber at $x$ of the universal bundle $E$ over $C\times Z_+$ is an extension of $L(x)|_x$ by $Q|_x\ot \BB^{-1}$, with $\ell'_x=Q|_x\ot \BB^{-1}$.
Thus (trivializing $\OO(x)|_x$), we get
$$\om_{\PP_+/\MM_+}\simeq L|_x^{-1}\ot Q|_x\ot \BB^{-1}.$$
Therefore,
$$\om_{\PP_-/\MM_-}\ot \om_{\PP_+/\MM_+}\simeq \AA^{-1}\ot\BB^{-1}.$$

On the other hand, the flip picture of \cite[Thm.\ 4.8, proof of Thm.\ 1.15]{Thaddeus} implies that
$$\OO(D)|_D\simeq \AA\ot \BB$$
(see also \eqref{normal-bun-eq}).
We claim that $\deg(\AA\ot \BB)\neq 0$. As in Lemma \ref{BD-order-lem}, this would imply that $\a_{BD}$ has pole of order $1$ at $D$.
To prove the claim, we observe that
$$\AA\simeq [2]^*\SS(\La^{-1})[1], \ \ \BB\simeq[-2]^*\SS(\La(-x-t_1))[1]$$
where $[n]$ is the morphism of multiplication by $n$ on $\Pic^0(C)$, and $\SS$ is the Fourier-Mukai transform.
We have 
$$\deg(\SS(\La^{-1})[1])=\rk(\La^{-1})=1, \ \ \deg(\SS(\La(-x-t_1))[1])=\rk(\La(-x-t_1))=1.$$
Hence,
$$\deg(\AA)=\deg(\BB)=4,$$
which implies our claim.
\end{proof}
 
In the case $N=1$ the projections $\pi_\pm:Z_\pm\to \MM_\pm$ are no longer unramified: below we will see that 
this is only true away from some special points in the base $J_d$ of our projective bundles
$\P(\AA)$ and $\PP(\BB)$. The statement is symmetric with respect to the two sides of the correspondence, so we can assume $\deg(\La)$ is odd.
Then $d=\deg(L)=(\deg(\La)-1)/2$, so 
$$R_L:=QL^{-1}(-t_1)=\La L^{-2}(-t_1)\in \Pic^0(C).$$
Consider the following two finite disjoint subsets of $J_d$:
$$\Si_-:=\{L\in J_d \ | \ R_L\simeq\OO_C\}, \ \ \Si_+:=\{L\in J_d \ |\ R_L\simeq \OO_C(x-t_1)\}.$$
For each point $z\in Z_\pm$ set 
$$e_z(Z_\pm,\pi_\pm):=\ell_z(Z_\pm\cap \pi_\pm^{-1}(\pi_\pm(z))),$$
where we take the length at $z$ of the scheme-theoretic intersection $Z_\pm$ with the fiber of $\pi_\pm$ (we will see that this length is always finite).

\begin{lemma}\label{N1-contact-lem} Assume $\deg(\La)$ is odd.

\noindent
(i) The maps $\pi_\pm:Z_\pm\to \MM_\pm$ are unramified away from the preimage of $\Si_\pm$. 

\noindent
(ii) Let $\wt{\Si}_\pm\sub Z_\pm$ denote the preimage of $\Si_\pm$.
For every $z\in \wt{\Si}_\pm$ one has $e_z(Z_\pm,\pi_\pm)=2$. 

\noindent
(iii) One has $q_+^{-1}(\wt{\Si}_+)\cap q_-^{-1}(\wt{\Si}_-)=\emptyset$.
\end{lemma}
 
\begin{proof} (i) Recall that since $\deg(\La)$ is odd we have 
$$Z_-=Z_{-,\{1\}}(\La), \ \ Z_+=Z_{+,\{1\}}(\La)=Z_{-,\emptyset}(\La(x)),$$
where in the last equality we use the identification $\PP_+(\La)=\PP_-(\La(x))$.
Hence, as in the proof of Lemma \ref{fin-unram-lem}, the relative tangent space of $Z_-\to\MM_-$ is identified with $H^0(C,R_L)$, where $R_L=QL^{-1}(-t_1)$.
Furthermore, $\deg(L)=(\deg(\La)-1)/2$, $\deg(Q)=(\deg(\La)+1)/2$. Thus, $\deg(R_L)=0$, so the above relative tangent space is zero unless
$R_L$ is trivial.

To deal with the case of $\pi_+$ we use the identification $\PP_+(\La)=\PP_-(\La(x))$. Then the bundles corresponding to points of $Z_-(\La(x))$ fit into 
$$0\to Q\to E'\to L(x)\to 0,$$
where the parabolic line at $t_1$ is different from $Q|_{t_1}$ while the line at $x$ is $Q|_x$. Thus the relative tangent space to $Z_-(\La(x))\to \MM_-(\La(x))$ is
identified with 
$$H^0(C,LQ^{-1}(x))=H^0(C,R_L^{-1}(x-t_1)),$$
which is zero unless $R_L\simeq \OO(x-t_1)$.

(ii) In the case $R_L=\OO$, we have $Q\simeq L(t_1)$, so $E$ is a nontrivial extension
$$0\to L\to E\to L(t_1)\to 0,$$
where the line in $E|_x$ is $L|_x$.

Let us fix such $E$ with its parabolic structure $\ell_1\sub E|_{t_1}$.
The scheme-theoretic intersection $Z(E,\ell_1)$ of $Z_-$ with the fiber of $\pi_-$ is the scheme of line subbundles $L'$ in a fixed bundle $E$ as above, such that $L'|_{t_1}$ is the fixed
line $\ell_1\sub E$. 
We need to check that this (zero-dimensional) scheme has length $2$ near the inital subbundle $L\to E$. 

The tangent space to $Z(E,\ell_1)$ at $L$ is the kernel of the restriction map
$$\Hom(L,E/L)\to \Hom(L|_{t_1},E/L|_{t_1}).$$
Hence, it can be identified with the canonical map $H^0(C,\OO(t_1))\to H^0(C,\OO(t_1)|_{t_1})$. Since $g\ge 1$, this map is zero
and the kernel is $1$-dimenional. This shows that the length of the subscheme is $\ge 2$.

It remains to show that a non-trivial deformation of the line subbundle $L\to E$ over $K[\eps]/(\eps^2)$ does not extend to $K[\eps]/(\eps^3)$.
Consider the elementary modification
$$0\to F\to E\to L(t_1)|_{t_1}\to 0$$
Then line subbundles $L'$ with $L'|_{t_1}=L|_{t_1}$ are exactly line subbundles of $F$.
Also, $F$ is an extension of $L$ by $L$, which is nontrivial since the natural map $\Ext^1(L(t_1),L)\to \Ext^1(L,L)$ is an isomorphism.

Thus, our scheme $Z(E,\ell_1)$ can be identified with the scheme of line subbundles in $F$.
Equivalently, we can study subbundles of $F'=F\ot L^{-1}$, which is a nontrivial extension of $\OO$ by $\OO$. 
Let us choose local trivializations of $F$ compatible with the extension structure. Then the transition functions have
form $\left(\begin{matrix} 1 & a_{ij} \\ 0 & 1\end{matrix}\right)$, where $a_{ij}$ is a $1$-cocycle with values in $\OO$ giving the class of
the extension. A deformation of an embedding $\OO\to F'$ over $K[\eps]/(\eps^n)$ is given by $1\mapsto (1,f_i(\eps))$ such that
$$f_i=\frac{f_j}{1+a_{ij}f_j} \mod (\eps^n).$$

The nontrivial deformation modulo $\eps^2$ is given by $f_i=\eps$.
Its extension modulo $\eps^3$ would have form $f_i=\eps(1+b_i\eps)$.
We get an equation
$$1+b_i\eps=\frac{1+b_j\eps}{1+a_{ij}\eps}\mod (\eps^2),$$
which is equivalent to $a_{ij}=b_j-b_i$.
But this is impossible since $a_{ij}$ is not a coboundary.

In the case $R_L\simeq \OO(x-t_1)$, we have $Q\simeq L(x)$. Using the identification $\PP_+(\La)=\PP_-(\La(x))$, we get that the corresponding 
parabolic bundle $E'$ is a nontrivial extension 
$$0\to Q\to E'\to Q\to 0,$$
where the parabolic structure at $t_1$ is different from $Q|_{t_1}$. Now, as above we check that the scheme of line subbundles of $E'$ has length $2$ near 
$Q\sub E'$.

\noindent
(iii) Recall that $D\simeq \P(\AA)\times_{J_d}\P(\BB)$, and $q_\pm$ are the projections on the two factors. Thus, under this identification
$$q_-^{-1}(\wt{\Si}_-)=\wt{\Si}_-\times_{J_d}\P(\BB)=p^{-1}(\Si_-),$$
where $p:D\to J_d$ is the projection. Similarly, $q_+^{-1}(\wt{\Si}_+)=p^{-1}(\Si_+)$. Now the assertion follows from the fact that $\Si_-$ and $\Si_+$ are disjoint.
\end{proof}
 
The order $2$ contact of $Z_\pm$ with the fibers of $p_\pm$ asserted in Lemma \ref{N1-contact-lem} leads to the following local model near points of $Z_\pm$.
 Recall that we assume the characteristic to be different from $2$.
 
 \begin{lemma}\label{contact2-lem}
 Let $p:X\to Y$ be a smooth morphism of relative dimension $1$, and let $Z\sub X$ be a smooth closed subvariety.
 Suppose for some $z\in Z(K)$ we have $e_z(Z,p)=2$. Then there exists $f\in I_Z$ defined near $z$, which is a part of the regular sequence generating $I_Z$,
 such that in local analytic coordinates $(u,y_1,\ldots,y_n)$ near $z$,
 where $y_1,\ldots,y_n$ are local coordinates on $Y$ and $u$ is a relative coordinate, one has 
 $$f=c\cdot (u^2-y_1),$$
 for a constant $c\in K^*$.
 \end{lemma}
 
 \begin{proof}
Start with any coordinates $(v,y_1,\ldots,y_n)$ on $X$ centered at $z$, where $(y_1,\ldots,y_n)$ are local coordinates on $Y$.
Since $Z$ is smooth, we have $I_Z=(f_1,\ldots,f_r)$ near $z$, with $df_1,\ldots,df_r$ linearly independent at $z$.
The assumption $e_z(Z,p)=2$ means that $(f_j)_v(z)=0$ for all $j$ and there exists $f=f_i$ with $f_{vv}(z)\neq 0$.

Applying the implicit function theorem to $f_v$ we can find locally an analytic function $y\mapsto c_0(y)$ such that $f_v(c_0(y),y)=0$ and $c_0(0)=0$,
i.e., $c_0(y)$ is a critical point of $f(\cdot,y)$. Changing $v$ to $v-c_0(y)$ we can assume that $c_0=0$, so we can write
$$f(v,y)=a(y)+v^2h(v,y),$$
where $h(z)=c\neq 0$.

Next, we can write $h=c\cdot g^2$ near $z$. Then changing $v$ to $u=vg$, we get
$$f(v,u)=c(u^2-b(y))$$
for some $b(y)$. Since $df(z)\neq 0$, we can include $b(y)$ into a system of local coordinates on $Y$. 
\end{proof}

In the presence of points where $e_z(Z,p)=2$, we have new estimates for the push-forwards of the relevant densities from the blow up $\wt{\PP}$ to $\MM_\pm$
(similar to those in Sec.\ \ref{boundedness-sec}).

\begin{lemma}\label{e2-bound-lem}
Let $p:X\to Y$ be a smooth morphism of relative dimension $1$, $Z\sub X$ is smooth of codimension $m+1$. Consider the blow up $r:\wt{X}\to X$ along $Z$, and let $d\la$ be a smooth nonnegative measure on $\wt{X}(K)$, with support contained in a compact $\Om\sub\wt{X}(K)$
Assume that for every $z\in Z(K)$, one has $e_z(Z,p)\le 2$.  
Assume that $\tau=0$ is a local equation of
the execptional divisor near $\Om$. Then the push-forward 
\begin{equation}\label{e2-pushforward-eq}
(pr)_*(||\tau||^{m-s}d\la)
\end{equation}
has bounded density for $0\le s<1/2$.
\end{lemma}
 
\begin{proof}
The case when $p|_Z$ is unramified was considered before in Sec.\ \ref{boundedness-sec}.
We can work in a neighborhood of a point $z$ such that $e_z(Z,p)=2$. Furthermore, by Lemma \ref{contact2-lem}, we can assume that 
the ideal $I_Z$ is $I_Z=(f_0,\ldots,f_m)$ where $f_0=c(u^2-y)$, where $u$ is a fiber coordinate for $X\to Y$ and $y$ extends to local analytic coordinates on $Y$.

Let $\de_Z:=\max_j ||f_j||$.
Over $\Om$ we have $||\tau||\asymp r^*\de_Z$. 

Let $d\la_0$ be a smooth positive measure on $\wt{X}(K)$ dominating $d\la$ on $\Om$.
If $\mu_X$ is a smooth positive measure on $X$ then $r^*\mu_X\asymp ||\tau||^m d\la_0.$
Therefore, we can replace \eqref{e2-pushforward-eq} with $p_*(\de_Z^{-s}\mu_X)$.
In a neighborhood of $z$ we have $\de_Z^{-s}\le C\cdot ||u^2-y_1||^{-s}$. Now the assertion follows from the uniform boundedness of 
$$\int_{|u|\le C} ||u^2-y||^{-s}$$
for $0<s<1/2$ as $y$ varies in a compact.
\end{proof} 
 
\medskip

\begin{proof}[Proof of Theorem in A for $N=1$]
As before we set $m=g-1$, so that $\PP_-\dasharrow \PP_+$ is a standard $(m,m)$-flop for $m\ge 1$, and is an isomorphism for $m=0$, i.e., $g=1$.
As in the case of $N\ge 3$, using Proposition \ref{Ls-estimate-prop} for the large power of the Hecke correspondence (where the assumptions are provided by 
Lemma \ref{dominance-lem}), we deduce
compactness of the regularized Hecke operators $H_{x,\vareps}$. It remains to check that 
\begin{equation}\label{Hecke-reg-appr-N1-eq}
||H_x-H_{x,\vareps}||\le C\cdot \vareps^{\de}
\end{equation}
for $0<\de<1/4$.
As in the case of $N\ge 3$ (using Lemma \ref{BD-order-lem} and Lemma \ref{BD-order-ell-lem}), we reduce ourselves to proving an inequality of the form
$$\int_{\Om}||\tau||^{m-1/2-\de}(\pi_-q_-)^*|f_-|\cdot (\pi_+q_+)^*|f_+|\cdot d\la<C\cdot ||f_-||_2\cdot ||f_+||_2$$
for a small $0<\de<1/4$.

In a neighborhood of a point  $x\in D$ such that $\pi_\pm$ are unramified at $q_\pm(x)$, as before we use boundedness of the pushforwards
$$(\pi_\pm q_\pm)_*(\varphi ||\tau||^{m-1/2-\de}d\la).$$

In a neighborhood of $x\in D$ such that $\pi_+|_{Z_+}$ is unramified at $q_+(x)$ while $e_{q_-(x)}(Z_-,\pi_-)=2$, we write
$$||\tau||^{m-1/2-\de}=||\tau||^{(m-s_-)/2+(m-s_+)/2} \ \text{ with } s_-=\frac{2}{3}(1/2+\de) \text{ and } s_+=\frac{4}{3}(1/2+\de).$$
Then Cauchy-Schwarz inequality shows that it is enough to prove boundedness of
$$(\pi_- q_-)_*(\varphi ||\tau||^{m-s_-} d\la) \ \ \text{ and } \ \ (\pi_+ q_+)_*(\varphi ||\tau||^{m-s_+} d\la).$$
Boundedness of the latter follows as before since $s_+<1$ for $\de<1/4$.
Boundedness of the former follows Lemma \ref{e2-bound-lem}.

We treat symmetrically points $x\in D$ such that $\pi_-|_{Z_-}$ is unramified at $q_-(x)$ while $e_{q_+(x)}(Z_+,\pi_+)=2$.
By Lemma \ref{N1-contact-lem}(iii), it is impossible to have both indices $e_{q_\pm(x)}(Z_\pm,\pi_\pm)$ to be $2$.
\end{proof} 
 
\section{The case of even $N\ge 2$}\label{even-sec}

\subsection{Parabolic moduli spaces and the Hecke correspondence}\label{small-wt-par-mod-sec}

In the case of odd $N$ we were working with stable parabolic bundles with respect to the weights $1/2$ at all points.
In the case of even $N=2k$, we will instead work with weights $(1/2,\ldots,1/2,\b)$, where $0<\b<1/2$. Since the last point plays a special role we denote it as $y\in C$
(and the first $2k-1$ as $t_1,\ldots,t_{2k-1}$). We also fix a point $x\in C(K)$ different from $t_i$ and $y$.

Let $\MM(\b)$ denote the moduli stack of parabolic bundles on $(C,t_1,\ldots,t_{2k-1},y)$ stable with respect to the weights $(1/2,\ldots,1/2,\b)$.

\begin{lemma}\label{even-par-lem}
A parabolic bundle $(E,\ell_1,\ldots,\ell_{2k-1},\ell_y)$ defines a point of $\MM(\b)$ for $0<\b<1/2$
if and only if the corresponding parabolic bundle $(E,\ell_1,\ldots,\ell_{2k-1})$ is stable with respect to $(1/2,\ldots,1/2)$.
The stack $\MM(1/2)$ is a dense open substack in $\MM(\b)$ for $0<\b<1/2$. 
\end{lemma}  

\begin{proof} For a subbundle $L\sub E$, let $a(L)$ be the number of $i\le 2k-1$ such that $L|_{t_i}=\ell_i$.
Let us denote by $p'\deg$ the parabolic degree with respect to $t_1,\ldots,t_{2k-1}$, and by $p\deg$ the one with respect to all $2k$ points.
Then
$$\de'(L):=\frac{1}{2}p'\deg(E)-p'\deg(L)=\frac{\deg(E)}{2}+\frac{2k-1}{4}-\deg(L)-\frac{a(L)}{2}\in \frac{2\Z+1}{4},$$
whereas
$$\de(L,\b):=\frac{1}{2}p\deg(E)-p\deg(L)=\de'(L)+\b(1/2-\eps_y(L)).$$
The difference $\de(L,\b)-\de'(L)$ has absolute value $<1/4$ (for $0<\b<1/2$), so $\de(L,\b)$ always has the same sign as $\de'(L)$.

Furthermore, we have $\de(L,1/2)\in \frac{1}{2}\Z$, and for $0<\b<1/2$,
$$|\de(L,1/2)-\de(L,\b)|=(1/2-\b)|1/2-\eps_y(L)|<1/4.$$ 
Thus, if $\de(L,1/2)>0$ then $\de(L,1/2)\ge 1/2$, which implies that $\de(L,\b)>0$. 
This shows the inclusion $\MM(1/2)\sub \MM(\b)$.

Similarly, if $\de(L,1/2)<0$ then $\de(L,\b)<0$. Thus, any $E$ in $\MM(\b)$ is semistable with respect to the last weight $1/2$.
Since the locus of strictly semistable bundles has codimension $\ge 1$ in $\MM(1/2)$ (see Proposition \ref{density-prop}), our density assertion follows.
\end{proof}

It follows from the above Lemma that the $L^2$-spaces associated with $\MM(1/2)$ and $\MM(\b)$ for $0<\b<1/2$ can be identified, so we can work with
$\MM(\b)$ when studying the Hecke operators.

Let
$$\MM_-\lTo{\pi_-}\PP_-\stackrel{\phi}{\dasharrow} \PP_+\rTo{\pi_+}\MM_+$$
denote the Hecke correspondence between the parabolic moduli for $(C,t_1,\ldots,t_{2k-1})$, and let
$$\widehat{\MM}_\pm\to \MM_\pm$$ 
denote the $\P^1$-bundles given as $\P(E|_y)$.
By Lemma \ref{even-par-lem}, we can view $\widehat{\MM}_\pm$ as moduli of stable parabolic bundles for $(C,t_1,\ldots,t_{2k-1},y)$ for weights $(1/2,\ldots,1/2,\b)$ for $0<\b<1/2$.

Let $\PP^0\sub \PP_-$ denote the domain of $\phi$, which we view as a correspondence from $\MM_-$ to $\MM_+$, and let $\widehat{\PP}^0\to \PP^0$ denote the $\P^1$-bundle
given as $\P(E|_y)$.
Since the Hecke modification $\phi$ does not change $E$ outside $x$, it preserves the fiber $E|_y$.
Hence, 
a commutative diagram with cartesian squares
\begin{equation}\label{even-Hecke-diagram-eq}
\begin{diagram}
\widehat{\MM}_-&\lTo{\hat{p}_-}&\widehat{\PP}^0&\rTo{\hat{p}_+}&\widehat{\MM}_+\\
\dTo{\rho}&&\dTo{\rho}&&\dTo{\rho}\\
\MM_-&\lTo{}&\PP^0&\rTo{}&\MM_+
\end{diagram}
\end{equation}
in which the top line agrees with the Hecke correspondence between the parabolic stacks for $(C,t_1,\ldots,t_{2k-1},y)$. 

Furthermore, the Beilinson-Drinfeld isomorphism $\widehat{\a}_{BD}$ over $\widehat{\PP}^0$ can be compared with the pull-back
of $\a_{BD}$ over $\PP^0$ as follows. 
We have a natural isomorphism
$$\b:\hat{p}_+^*\om_{\widehat{\MM}_+/\MM_+}\rTo{\sim} \hat{p}_-^*\om_{\widehat{\MM}_-/\MM_-}$$
due to the fact that we have cartesian squares in \eqref{even-Hecke-diagram-eq}. More precisely,
for a fixed point $x\in\widehat{\PP}^0$, the isomorphism
$$\b|_x:\om_{\rho^{-1}(\rho p_+(x))}|_{p_+(x)}\rTo{\sim} \om_{\rho^{-1}(\rho p_-(x))}|_{p_-(x)}$$
is induced by the geometric isomorphism $\rho^{-1}(\rho p_+(x))\simeq \rho^{-1}(\rho p_-(x))$.

Now $\widehat{\a}_{BD}$ is given as the product
\begin{equation}\label{extra-line-BD-eq}
\om_{\widehat{\MM}_+}\simeq \om_{\widehat{\MM}_+/\MM_+}\ot \om_{\MM_+}\rTo{\b\cdot \a_{BD}}\om_{\widehat{\MM}_-/\MM_-}\ot \om_{\MM_-}\ot \om^2_{\PP^0/\MM_-}\simeq
\om_{\widehat{\MM}_-}\ot \om^2_{\widehat{\PP}^0/\widehat{\MM}_-},
\end{equation}
where we skipped the pull-back notation for brevity.

\subsection{Hecke operators}

The Hecke operator $\widehat{H}_x$ as a partially defined operator from $L^2(\widehat{\MM}_+)$ to $L^2(\widehat{\MM}_-)$ is defined using the Hecke correspondence
$\widehat{\PP}^0$ and the Beilinson-Drinfeld isomorphism over it. As in Sec.\ \ref{boundedness-sec}, we consider regularized operators 
$\widehat{H}_{x,\vareps}$ using the cutoff function $\chi_\vareps$ pulled back from $\PP^0$. Thus, the kernel on $\widehat{\PP}^0$ defining the operator
$\widehat{H}_x$ (resp., $\widehat{H}_{x,\vareps}$) is the pull-back of the kernel on $\PP^0$ defining $H_x$ (resp., $H_{x,\vareps}$). 

We claim that for smooth half-densities $\hat{f}_\pm$ on $\widehat{\MM}_\pm$ one has
\begin{equation}\label{extra-line-norm-bound-eq}
\int_{\widehat{\PP}^0}(1-\chi_\vareps)|\hat{f}_-|\cdot ||\widehat{\a}_{BD}||^{1/2}|\hat{f}_+|\le C\cdot \vareps^{\de}\cdot ||\hat{f}_-||_2\cdot ||\hat{f}_+||_2
\end{equation}
for $0<\de<1/4$.
Indeed, first, we integrate along the fibers of the map $\widehat{\PP}^0\to \PP^0$.
Applying the Cauchy-Schwarz inequality fiberwise we get as an upper bound for the left-hand side of \eqref{extra-line-norm-bound-eq} of the form
$$\int_{\PP^0}(1-\chi_\vareps)f_-\cdot \wt{f},$$
where $f_\pm$ are positive half-densities on $\MM_\pm$ such that $f_\pm^2$ is the push-forward of $\hat{f}_\pm^2$ under $\widehat{\MM}_\pm\to \MM_\pm$,
and $\wt{f}$ is the positive section of $|\om_{\MM_-}|^{1/2}\ot |\om_{\PP^0/\MM_-}|$, such that $\wt{f}^2$ is the push-forward of $||\widehat{\a}_{BD}||\hat{f}_+^2$
under $\widehat{\PP}^0\to \PP^0$.

Using the expression \eqref{extra-line-BD-eq} for $\widehat{\a}_{BD}$ and the geometric nature of $\b$, we get
$$\wt{f}_+=||\a_{BD}||^{1/2}f_+.$$
Thus, we get an upper bound for the left-hand side of \eqref{extra-line-norm-bound-eq} of the form
$$\int_{\PP^0}(1-\chi_\vareps)f_-\cdot ||\a_{BD}||^{1/2}f_+.$$
Now, since $||\hat{f}_\pm||_2=||f_\pm||_2$, the required bound follows in the case $N\ge 4$ (resp., $N=2$) from the bound \eqref{Hecke-reg-appr-eq} 
(resp., \eqref{Hecke-reg-appr-N1-eq}) for the norm $||H_x-H_{x,\vareps}||$.

\medskip

\begin{proof}[Proof of Theorem A for $N$ even, $N\ge 2$]
As in Sec.\ \ref{small-wt-par-mod-sec}, we use the proper moduli spaces $\widehat{\MM}_\pm$ of stable parabolic bundles with weights $(1/2,\ldots,1/2,\b)$, where $0<\b<1/2$.
Recall that these moduli spaces are $\P^1$-bundles over the moduli spaces of parabolic bundles corresponding to the first $N-1$ points. 
As before, using the inequalities \eqref{extra-line-norm-bound-eq}, we are reduced to
proving compactness of a sufficiently high power $\widehat{P}_{x,\vareps}^d$ of $\widehat{P}_{x,\vareps}:=\widehat{H}_{x,\vareps}^*\widehat{H}_{x,\vareps}$.

The analog of Lemma \ref{dominance-lem} holds (with the same proof) for a sufficiently higher power of the Hecke correspondence with $2N$ parabolic points and weights
$(1/2,\ldots,1/2,\b)$, so for $d$ large enough the assumptions of Proposition \ref{Ls-estimate-prop} hold for the correspondence from $\widehat{\MM}_+$ to itself giving rise to the operator $\widehat{P}_{x,\vareps}$.
Hence, applying Proposition \ref{Ls-estimate-prop} together with Lemma \ref{Schur-test-lem} we deduce compactness of $\widehat{P}_{x,\vareps}^d$.
\end{proof}

\section{The proof in the unmarked case}\label{unmarked-sec}

\subsection{Operator norm bound}

Here we formulate a general criterion for estimating the operator norm of an operator given by a correspondence.

Let $Y\lTo{q} Z\rTo{p} X$ be a correspondence between spaces with positive measures $\mu_X$, $\mu_Y$ and $\mu_Z$.
Suppose $a$ is a measurable function on $Z$ with $|a|\le 1$. We consider the corresponding pairing between test functions $f$ and $g$ on $Y$ and $X$,
$$H_a(f,g)=\int_Z a\cdot q^*f\cdot \ov{p^*g}\cdot \mu_Z.$$
If we have an estimate of the form 
$$|H_a(f,g)|\le C\cdot ||f||_2\cdot ||g||_2$$ 
then the above pairing defines a pair of adjoint bounded operators between the $L^2$-spaces on $X$ and $Y$, which have the norm $\le C$.

Let us fix a measurable subset $U\sub Y$ such that $a$ vanishes outside $q^{-1}(U)$, and 
let $r$ be a measurable function on $Y$ such that
$$q_*\mu_Z=r\cdot \mu_Y.$$

\begin{lemma}\label{operator-norm-lem}
Suppose $W$ is a positive measurable function on $Y$ such that
$$p_*(q^*W\cdot \mu_Z)\le C\cdot \mu_X$$
for a constant $C>0$. Then the pairing $H_a$ satisfies
$$|H_a(f,g)|\le C^{1/2}\bigl(\ess\sup_{y\in U} \frac{r(y)}{W(y)}\bigr)^{1/2}\cdot ||f||_2\cdot ||g||_2.$$
\end{lemma}

\begin{proof} 
By Cauchy-Schwarz inequality we have 
$$|\int_Z a\cdot q^*f\cdot \ov{p^*g}\cdot \mu_Z|\le \bigl(\int_Z |p^*g|^2\cdot q^*W\cdot \mu_Z\bigr)^{1/2}\cdot \bigl(\int_{q^{-1}(U)}|q^*f|^2\cdot q^*W^{-1}\cdot \mu_Z\bigr)^{1/2}.$$
Now we observe that
$$\int_Z |p^*g|^2\cdot q^*W\cdot \mu_Z=\int_X |g|^2 p_*(q^*W\cdot \mu_Z)\le C\cdot \int_X |g|^2\mu_X$$
by assumption. On the other hand,
$$\int_{q^{-1}(U)}|q^*f|^2\cdot q^*W^{-1}\cdot \mu_Z=\int_U |f|^2\cdot W^{-1}\cdot r\cdot \mu_Y\le C'\cdot \int_Y |f|^2\mu_Y,
$$
where $C'=\ess\sup_{y\in U} \frac{r(y)}{W(y)}$.
\end{proof}

For example, one can apply Lemma \ref{operator-norm-lem} with $W=1$ if one has bounds on 
$p_*(\mu_Z)/\mu_X$ and $q_*(\mu_Z)/\mu_Y$. This is exactly what we did in Sec.\ \ref{boundedness-sec}.
But we will also need apply it with a non-trivial choice of $W$.

\subsection{Geometry of the Hecke correspondence}\label{unmarked-case-sec}

Let $A$ be the coarse moduli space of rank 2 stable vector bundles with determinant $\La$, where $\deg(\La)=-1$,
and let $p:P\to A$ denote the $\P^1$-bundle over it corresponding to choosing a line in the fiber over $x\in C(K)$.
More precisely, since we consider bundles $E$ of degree $1$, and so $\chi(E)=1-2g$ is odd, the automorphism group $\mu_2$ acts
nontrivially on the line $\det R\Ga(E)$. Therefore, it acts trivially on $E|_x\ot {\det}^{-1} R\Ga(E)$, which therefore, descends to $A$. 

Let $\ov{B}$ denote the coarse moduli space of rank $2$ semistable vector bundles with determinant $\La'=\La(x)$.
We denote by $B\sub \ov{B}$ the open locus of stable bundles, and by $\Sigma=\ov{B}\setminus B$ the strictly semistable locus.
Note that given a rank 2 stable bundle $E$ of determinant $\La$, and a line $\ell\sub E|_x$, its upper Hecke modification $E'$ (fitting into \eqref{Hmod-eq})
has determinant $\La'$. 

\begin{lemma}\label{A-B-P-lem}
(i) There is a natural proper morphism $q:P\to \ov{B}$ given by considering upper Hecke modifications at $x$.
For every $a\in A$, only finitely many upper Hecke modifications at $x$ are strictly semistable, i.e., $p^{-1}(a)\cap q^{-1}(\Sigma)$ is finite.

\noindent
(ii) For every weight $0<\b<1$, we can identify $P$ with the coarse moduli space of stable (=semistable) parabolic bundles of determinant $\La'$, where the parabolic structure at $x$
has weights $(0,\b)$. Set $P^0:=q^{-1}(B)\sub P$.
Then the projection $P^0\to B$ is a Brauer-Severi curve (\'etale locally trivial $\P^1$-fibration).
\end{lemma}

\begin{proof}
(i) It is straightforward to see 
that any upper Hecke modification of a stable bundle of degree $-1$ is semistable. In particular, we get a morphism $q:P\to \ov{B}$ which is proper since $P$ is proper.

Let $E$ be a stable rank $2$ bundle corresponding to $a\in A$, and let $E\sub F$ be its upper modification. 
Suppose $F$ is strictly semistable. Then there exists a line subbundle of degree zero, $M\sub F$. Since we cannot have $M\sub E$ by stability,
the corresponding subbundle of $E$, $L=M\cap E$ is isomorphic to $M(-x)$ and satisfies $\ell_x=L|_x$, where $\ell_x\sub E|_x$ is the line defining the Hecke modification.

We claim that there is only finitely many subbundles of degree $-1$ in $E$ and hence, only finitely many choices of $\ell_x$ leading to strictly semistable bundles.
We can assume that $E$ is a (necessarily nontrivial) extension
$$0\to L\to E\to Q\to 0$$
where $\deg(L)=-1$, $\deg(Q)=0$. Any degree $-1$ subbundle in $E$, other than $L$, has a nonzero projection to $Q$, so it corresponds to a splitting of the above
extension over $Q(-p)$ for some point $p\in C(K)$. Note that we cannot have $Q(-p)\simeq L$, since in this case such a splitting does not exist (as the natural map
$H^1(C,\OO(-p))\to H^(C,\OO)$ is an isomorphism). Hence, $\Hom(Q(-p),L)=0$ and a splitting is over $Q(-p)$ is unique when it exists. It remains to prove that there is finite number of $p$ such that our extension splits over $Q(-p)$. 

Let $e\in H^1(C,Q^{-1}L)$ be the class of the extension. By Serre duality, it corresponds to a point $[e]$ in the projective space
$\P H^0(\om_C QL^{-1})^*$. The class $e$ becomes trivial in $H^1(C,Q^{-1}L(p))$ if and only if $p$ maps to $[e]$ under the map given by the linear system $|\om_C QL^{-1}|$ of
degree $2g-1$. Hence, there is only finitely many such $p$ (over $\ov{K}$).

\noindent
(ii) It is easy to check that for such $\b$ parabolic stability of $(F,\ell\sub F|_x)$ is equivalent to semistability of $F$ together with the condition that for any degree $0$ line subbundle $L\sub F$ one has $\ell\neq L|_x$. The latter condition is equivalent to the condition that the lower modification of $F$ at $\ell$ is stable. This leads to the claimed identification.

If $F$ is a stable bundle with determinant $\La'$ then its every lower Hecke modification is stable. This gives the second statement.
\end{proof}

Thus, we have to study the correspondence 
$$A\lTo{p} P\rTo{q} \ov{B}$$
and the Beilinson-Drinfeld isomorphism over $P^0$,
\begin{equation}\label{BD-unmarked-eq}
\a_{BD}:p^*\om_A\ot q^*\om_B\rTo{\sim} \om^2_{P^0}.
\end{equation}

\begin{lemma}\label{N0-unram-lem}
For every $a\in A$ (over $\ov{k}$), the morphism $p^{-1}(a)\to \ov{B}$, induced by $q$, is unramified.
\end{lemma}

\begin{proof}
Let $\Theta$ denote the determinant line bundle on $\ov{B}$, given as the inverse of the determinant of cohomology of the bundle corresponding to $b\in \ov{B}$, tensored with a fixed line bundle $M$ of degree $g-1$.
By a theorem of Raynaud \cite[Thm.\ 1.6.2]{Ray}, $\Theta$ is globally generated.

We claim that $q^*\Th|_{p^{-1}(a)}\simeq \OO(1)$. By global generation, this would immediately imply that the composed map 
$$\P^1\simeq p^{-1}(a)\to \ov{B}\rTo{|\Th|}\P H^0(\Th)^*$$
is a closed embedding. To prove the claim let us consider the family of upper modifications
$$0\to E\to F\to \ell\ot \OO_x\to 0$$
with fixed $E$. Tensoring with $M$ and applying $R\Ga$ we get an exact triangle
$$R\Ga(E\ot M)\to R\Ga(F\ot M)\to \ell\ot M|_x\to\ldots$$
which leads to
$${\det}^{-1} R\Ga(F\ot M)\simeq {\det}^{-1} R\Ga(E\ot M)\ot \ell^{-1}\ot M^{-1}|_x.$$
Since $E$ and $M$ are fixed, the right-hand side is isomorphic to $\OO(1)$.
\end{proof}

\begin{lemma}\label{BD-unmarked-K0-lem}
The canonical line bundle over the semistable locus $\Bun^{ss}_{\La'}\sub \Bun_{\La'}$ descends to a line bundle $K_0$ on $\ov{B}$.
Furthermore, the Beilinson-Drinfeld isomorphism over $P^0$ extends to an isomorphism of line bundles over $P$,
\begin{equation}\label{BD-unmarked-bis}
\ov{\a}_{BD}:p^*\om_A\ot q^*K_0\rTo{\sim} \om^2_P.
\end{equation}
\end{lemma} 

\begin{proof}
By the descent criterion for a good moduli space \cite[Thm.\ 10.3]{Alper} applied to the map $\Bun^{ss}_{\La'}\to \ov{B}$, 
we need to check that the automorphism group of any stable or polystable bundle $E$ acts trivially on
the fiber of $\om_{\Bun}$ at $E$, which is $\det R\Ga(\und{\End}_0(E))$. This is clear for stable $E$. 

In the case $E=L\oplus M$,
$L\not\simeq M$, the automorphism group is a $1$-dimensional torus $T$. The decomposition of $H^1(\und{\End}_0(E))$ into $T$-weight subspaces has two components of
nonzero opposite weights: $H^1(LM^{-1})$ and $H^1(ML^{-1})$, which have the same dimension $g-1$. Hence, the determinant character of $T$ is trivial.

In the case $E=L\oplus L$, the automorphism group does not have nontrivial characters.

To get an isomorphism \eqref{BD-unmarked-bis}, we use the similar Beilinson-Drinfeld isomorphism on the stack of Hecke modifications
and apply \cite[Thm.\ 10.3]{Alper} again to descend it to an isomorphism on $P$.
\end{proof}

\begin{lemma}\label{unmarked-local-model-lem} 
Near a polystable point $E=L\oplus M$ in $\ov{B}$, after a strong \'etale base change, the map $q:P\to \ov{B}$ is modeled by
the morphism
$$(V\times\P^1)^{st}/H\to V/H,$$
where $V=H^1(C,\und{\End}_0 E)$ and $H=\Aut(E)/\G_m$ acting on $V$. Here $V/H$ is the categorical quotient; 
$(V\times\P^1)^{st}$ is the stable locus with respect to the GIT-stability corresponding to the linearization given by the $H$-equivariant bundle $\OO(2)$ on $\P^1$
(pulled back to the product), and we take its geometric quotient by $H$ (which is smooth).

In the case $L\not\simeq M$, we have $H=\G_m$ and $V$ has weight decomposition $V=V_{-1}\oplus V_0\oplus V_1$, with $\dim V_0=g$, $\dim V_{\pm 1}=g-1$; $\G_m$ acts on $\P^1$ as a maximal torus of $\PGL_2$, and if $u$ is an affine coordinate on $\A^1\sub\P^1$ of weight $-1$, then
a point $(v,u)\in V\times\P^1$ is stable if and only if $(v_{-1},u)\neq 0$. The boundary locus $\Sigma\sub \ov{B}$ corresponds to $0\oplus V_0\oplus 0\sub V/\G_m$.

In the case $L\simeq M$, we have $H=\PGL_2$ and $V\simeq (\mathfrak{sl}_2)^{\oplus g}$. A point $(X_1,\ldots,X_g,\ell)\in V\times\P^1$ is stable if and only if $X_i$ does not preserve the line $\ell$ for some $i$. The boundary locus $\Sigma\sub \ov{B}$ corresponds to the locus $D\sub V/\PGL_2$ corresponding to $(X_1,\ldots,X_g)$ which are simultaneously triangularizable (over an algebraic closure).
\end{lemma}

\begin{proof} This uses the Luna slice theorem (applicable due to the characteristic zero assumption). 
Note that for $E=L\oplus M$ with $L\not\simeq M$, we have $H=(\G_m)^2/\G_m\simeq \G_m$ and 
$$V\simeq H^1(L^{-1}M)\oplus H^1(\OO)\oplus H^1(LM^{-1}),$$
with $\G_m$-weights $-1$, $0$ and $1$. Similarly for $E=L\oplus L$, we have $H=\PGL_2$ and $V\simeq \mathfrak{sl}_2\ot H^1(\OO)$.

Let $U\sub \ov{B}$ be an affine open, and let $\wt{U}$ be the $\mu_2$-rigidified stack of rank $2$-semistable bundles corresponding to points in $U$.
We consider the fibration $R\to \wt{U}$ corresponding
to fixing a trivialization of $\P(E|_x)$. Then $R$ is a smooth algebraic space (semistablity implies that points of $R$ have trivial automorphisms).
Since the good moduli map $\wt{U}\to U$ is cohomologically affine, so is the composed map $R\to U$. Hence, $R$ is an affine scheme.

The group $G=\PGL_2$ acts on $R$ by changing the trivializations and $[R/G]$ is identified with $\wt{U}$,
while the good quotient $R/G$ is identified with $U$.

The stack of Hecke modifications over $U$ is identified with $[R\times\P^1/G]$ and $P_U=q^{-1}(U)$ is the corresponding stable moduli space. 
Recall that $P$ can be thought of as a moduli of semistable parabolic bundles of determinant $\La'$ with the weights $(0,\b)$ (see Lemma \ref{A-B-P-lem}(ii)). 

Using the standard GIT construction of the parabolic moduli space (see \cite[Sec.\ 7]{Thaddeus}) we can identify $P_U$ with the GIT quotient of $R\times\P^1$ by $G$, associated with the $G$-equivariant line bundle of the form $\pi^*M\ot p_2^*\OO(2d)$ for some $d>0$, where $\pi$ is the projection to $U$ and $\OO(2)$ is equipped with a natural $\PGL_2$-equivariant structure. 
Shrinking $U$ if necessary we can assume that $M$ is trivial, and hence, we can change $d$ to $1$.

Thus, $P_U$ is the $\operatorname{Proj}$ of the graded algebra
$$\RR:=\bigoplus_{n\ge 0} (K[R]\ot W_n)^G,$$
where $W_n:=H^0(\P^1,\OO(2n))$,
with the degree $0$ component $K[R]^G=K[U]$.

Let $H\sub G$ be a stabilizer of a point $r_0\in R$ with a closed orbit (corresponding to our polystable bundle $E$). 
Luna's slice theorem (see \cite[Thm.\ 10.4]{AHR}) gives an $H$-invariant slice $S\sub R$ such that
$$G\times^H S\to R$$
is strongly \'etale, so $T:=S/H\to R/G=U$ is \'etale and 
\begin{equation}\label{GHS-RUT-eq}
G\times^H S\simeq R\times_U T.
\end{equation}

Then after an \'etale change $T\to U$, the quotient stack $[R\times\P^1/G]$ gets replaced by $[S\times\P^1/H]$, where the $H$-action on $\P^1$ is the restriction of
the $G$-action. Then the base change $P_T:=P_U\times_U T$ can be identified with the $\operatorname{Proj}$ of the graded algebra $\RR_T:=\RR\ot_{K[U]} K[T]$ 
(see \cite[Lem.\ 27.16.10]{Stacks}). We have
$$\RR_T=\bigoplus_{n\ge 0} \bigl((K[R]\ot_{K[U]}K[T])\ot W_n)\bigr)^G.$$
Using \eqref{GHS-RUT-eq} we see that the degree $n$ component is isomorphic to
$$(K[G\times^H S]\ot W_n)^G\simeq (K[S]\ot W_n)^H.$$
In other words, $P_T$ is identified with the GIT quotient of $S\times\P^1$ by $H$ (with respect to the polarization $\OO(2)$).

Using smoothness of $R$, by the slice theorem, after shrinking the slice, we get a strongly \'etale $H$-equivariant map
$$S\to V$$
sending $r_0$ to $0$, where $V$ is the normal space to the orbit at $r_0$, so $V\simeq H^1(C,\und{\End}_0 E)$.
Thus, $P_T$ is obtained by an \'etale base change $T\to V/H$ from the GIT quotient of $V\times\P^1$ by $H$, as claimed. 

It remains to identify explicitly the semistable locus in $V\times\P^1$.  Note that stability here coincides with semistability as follows from Hilbert-Mumford criterion
using the fact that any nontrivial $1$-parameter subgroup of $\PGL_2$ acts with nonzero weights on tangent spaces at its fixed points in $\P^1$.

Assume first that $H=\G_m$ acting on $\P^1$ by $\la\cdot [s:t]=[\la s:t]$, and let $V=V_{-1}\oplus V_0\oplus V_1$.
Note that the canonical $\GL_2$-equivariant structure on $\OO(2)$ that descends to $\PGL_2$ includes a twist by the determinant,
so the sections of $\OO(2)$,
$$st, \ \ (v_{-1})_js^2, \ \ (v_1)_jt^2$$
are invariant (where $(v_{-1})_j$ and $(v_1)_j$ are coordinates of $v_{-1}$ and $v_1$).
This shows that $(v,[s:t])$ can be unstable only if either $s=0$ and $v_1=0$ or $t=0$ and $v_{-1}=0$.
Conversely, using Hilbert-Mumford criterion it is easy to check that such points are unstable.

Now assume that $H=\PGL_2$ and $V=(\mathfrak{sl}_2)^{\oplus g}$. In this case 
$$(X_1,\ldots,X_g,t\in \ell)\mapsto \det(X_it,t)$$
are invariant sections of $\OO(2)$, so the only possibly unstable points are those for which $X_i\ell\sub\ell$.
Conversely, in the case when all $X_i$ belong to the Borel subgroup corresponding to $\ell$, instability can be checked using Hilbert-Mumford criterion.
\end{proof}

\subsection{Cut-off and norm functions}
\label{cutoff-sec}

In the situation of Sec.\ \ref{unmarked-case-sec} we choose a cut-off function $\rho$ for $\Si(K)\sub \ov{B}(K)$, $0\le \rho\le 1$, zero on $\Si(K)$ and positive and smooth off that locus,
such that for some covering of $\ov{B}(K)$ by compact subsets $K_s$ contained in affine open subsets $U_s$, one
has 
$$\rho|_{K_s}\asymp \max_i ||f_{si}||$$ 
(resp., $\asymp\bigl(\sum_i f_{si}^2\bigr)^{1/2}$ for $K=\R$; resp., $\asymp \sum_i f_{si}\ov{f}_{si}$ for $K=\C$)
where $(f_{si})$ are generators of the ideal of $\Si$ over $U_s$.
 
Inside $\Si$ we have a finite {\it scalar polystable} locus $\Si_{sc}\sub \Si$ consisting of {\it scalar bundles} of the form $L\oplus L$, where $L^2\simeq \La'$. 
For every point $s_j\in \Si_{sc}$, we similarly pick a local norm function $R_j$ for $s_j$ (defined in a neighborhood of $s_j$),
using local generators of the maximal ideal corresponding to $s_j$.

We fix once and for all, a smooth function $\chi(t)$ on $\R_{\ge 0}$, such that $\chi=1$ for $t\le 1$ and $\chi=0$ for $t\ge 2$ (in the nonarchimedian case we can take $\chi=\de_{t\le 1}$)
We then consider a function $\zeta_j$ on $\ov{B}(K)$, supported on a small neighborhood of $s_j$ and such that in this neighborhood 
$\zeta_j=\chi(R_j/\de_j)$, for some small $\de_j>0$.

Recall that near each scalar point $s_j$, $\ov{B}$ is modeled by the neighborhood of the origin in 
$$Y:=(\mathfrak{sl}_2)^{\oplus g}/\PGL_2.$$
In characteristic zero, the invariant algebra
$$\OO(Y)=\OO((\mathfrak{sl}_2)^{\oplus g})^{\PGL_2}$$
is generated by the functions
$$q_{ab}:=\frac{1}{2}\tr(X_aX_b), \ \ t_{abc}=\tr(X_aX_bX_c),$$
where $X_1,\ldots,X_g\in (\mathfrak{sl}_2)^{\oplus g}$, $1\le a,b,c\le g$ (see e.g. \cite{dC-P}). Set
$$R(X_1,\ldots,X_g):=\max_{ab} ||q_{ab}||.$$
The identity
$$\tr(X_{a_1}X_{a_2}X_{a_3})^2=-\frac{1}{2}\det(\tr(X_{a_i}X_{a_j}))_{1\le i,j\le 3}$$
shows that
$$||t_{abc}||\le C\cdot R^{3/2}$$ 
for some $C>0$.
Hence, we have $R_j\asymp R$ in a small neighborhood of $s_j$ identified with a small neighborhood of the origin in $Y$.

Let also set 
$$\Delta(X_1,\ldots,X_g):=\max_{i,j,k,l}||q_{ik}q_{jl}-q_{il}q_{jk}||.$$

\begin{lemma}\label{triangular-lem}
One has $\Delta(X_1,\ldots,X_g)=0$ if and only $(X_1,\ldots,X_g)\in D$, i.e., $(X_1,\ldots,X_g)$ are simultaneously triangularizable over an algebraic closure.
\end{lemma}

\begin{proof} It is clear that $\Delta(X_1,\ldots,X_g)=0$ if and only if the Gram matrix of $X_1,\ldots,X_g$ with respect to the trace pairing has rank $\le 1$.
Let $W=\lan X_1,\ldots,X_g\ran\sub\mathfrak{sl}_2$. If $\dim W\le 1$ then the tuple is triangularizable. If $\dim W=2$ and the Gram rank is $\le 1$ then $W^\perp$ is an isotropic line,
so $W^\perp$ is the span of a nonzero nilpotent element $n$. Hence, $W=\lan n\ran^\perp$ is the Borel subalgebra preserving $\ker(n)$.
Conversely, the trace pairing restricted to a Borel subalgebra has rank one.
\end{proof}

\begin{lemma}\label{Delta-rho-ineq}
In a compact chart around a scalar point one has
$$\log^+(\frac{1}{\Delta})\le C\bigl(1+\log(\frac{1}{\rho})\bigr).$$
\end{lemma}

\begin{proof} This follows essentially from the fact that boundary locus $\Sigma\sub \ov{B}$ corresponds to
the (reduced) locus $D\sub Y$, where the Gram matrix has rank $\le 1$ in the local model around a scalar point.
More precisely, consider the ideal 
$$J=(q_{ik}q_{jl}-q_{il}q_{jk} \ | i,j,k,l).$$
Then the ideal of $D$ is the radical of $J$, so 
$$I_D^N\sub J\sub I_D.$$
Now the cut-off function $\rho$ is defined in terms of local generators $(f_1,\ldots,f_s)$ of $I_D$, and the inclusions
$f_i^N\in J$ give the inequality 
$$\rho^N\le C_1\cdot \De.$$
Hence, 
$$\log^+(\frac{1}{\De})\le \log^+(C_1\rho^{-N})\le C\bigl(1+\log(\frac{1}{\rho})\bigr).$$
\end{proof} 

\subsection{Push-forwards in local models}

\subsubsection{Local model at a generic point of the boundary}

Recall that near a bundle $L\oplus M$ where $L\not\simeq M$ our local model for $q:P\to \ov{B}$ is the product of the identity map on the $g$-dimensional affine space with the map
$$q_{\G_m}:(V_\pm\times \P^1)^{st}/\G_m\to Y:=V_\pm/\G_m,$$
where $V_\pm=V_1\oplus V_{-1}$ a $\G_m$-representation, $\dim V_1=\dim V_{-1}=n:=g-1$.
Identifying $V_1$ and $V_{-1}$ with $K^n$, we can write elements of $V_\pm$ as pairs of vectors $(a,b)$, where $a\in V_1$, $b\in V_{-1}$. The algebra of $\G_m$-invariant functions
is generated by the products $a_ib_j$. Let $Y_{reg}\sub Y$ denote the complement to the origin. Note that $Y$ (resp., $Y_{reg}$) can be identified with the space of $n\times n$ matrices of rank $\le1$ (resp., $1$).
Set
$$\si(a,b):=\max_{i,j} ||a_ib_j||.$$
This is a well defined function on $Y(K)$, positive on $Y_{reg}(K)$, and we have 
$$\si\asymp \rho.$$
The top volume form $dadb$ on $V_{\pm}$ defines a top volume form $\om_{Y_{reg}}$ given by contracting $dadb$ with the invariant vector field on $\G_m$.

\begin{lemma}\label{torus-local-bound-lem} 
Let $\eta$ be a nonnegative smooth compactly supported density on $(V_\pm\times\P^1)^{st}/\G_m$. Then
one has $q_{\G_m,*}(\eta)|_{Y_{reg}}=r(y)\cdot |\om_{Y_{reg}}|$, where
$$r(y)\le C_1+C_2\log^+(\frac{1}{\si(y)})
$$
for some $C_1>0$, $C_2>0$. Here $\log^+(t)=\max(\log(t),0)$. This estimate is uniform in compact families.
\end{lemma}

\begin{proof}
First, assume that $\eta$ is supported on the open set $(V_\pm\times \G_m)/\G_m\simeq V_\pm$.
Then $q_{\G_m}$ is just given by the projection $(a,b)\mapsto a\ot b$. Let us work on the subset where $||a_1||=\max_i ||a_i||$.
Then $(u_i:=a_i/a_1)_{i>1}$ and $(v_j:=a_1b_j)$ are coordinates on $Y_{reg}$ such that $|\om_{Y_{reg}}|=dudv$.
We have
$$dadb=\frac{da_1}{||a_1||}\cdot dudv.$$
On the compact support of $\eta$ all the functions $u_i$, $a_i$ and $b_j$ are bounded. 
Furthermore,
$$\si(a,b)=\max(||v_j||,||u_iv_j||)\asymp \max(||v_j||).$$
Hence, one has
$$\si(y)\le C\cdot ||a_1||$$
for some $C>1$. Also, we can assume that $||a_1||\le C$.
Thus, 
$$r(y)\le C\cdot \int_{\si(y)/C\le ||a_1||\le C}\frac{da_1}{||a_1||}\le C_1+C_2\log^+(\frac{1}{\si(y)}).$$

Next, assume $\eta$ is supported near $(a,b,0)\in V_\pm\times\mathbb{A}^1\sub V_\pm\times \P^1$, where $\mathbb{A}^1$ has affine coordinate $u$ of weight $-1$. The stability condition on 
$(a,b,u)$ on this chart is $(b,u)\neq 0$. Near a point where $u=0$, the stable locus is $b\neq 0$. 
Without loss of generality we can work on a subset where $b_1\neq 0$. Rescaling by $\G_m$ so that $b_1=1$, we get the coordinates
$$A_i:=a_ib_1, \ \ B_j=b_j/b_1, \ j>1, \ \ w=u/b_1$$
on $(V_\pm\times\A^1)^{st}/\G_m$, where $(A_i,B_j)$ are coordinates on $Y_{reg}$ such that $|\om_{Y_{reg}}|=dAdB$.
Thus, the relative density is $dw$, so in this case $r(y)$ is uniformly bounded. 

The case when $\eta$ is supported near $(a,b,\infty)$ follows by exchanging the roles of $a$ and $b$.
\end{proof}

There are also polystable $K$-points on $\Si\sub \ov{B}$, corresponding to bundles $E$ such that $E\simeq L\oplus L'$ over a quadratic extension $F/K$, but $E$ does not
split over $K$ (so $L$ and $L'$ are Galois-conjugate). In this case the effective automorphism group is 
$$H=\Aut(E)/\G_m=\Res_{F/K}(\G_m)/\G_m,$$ 
which is an anisotropic torus over $K$ with the compact group of $K$-points
$H(K)=F^*/K^*$.

The map $q:P\to \ov{B}$ is still modeled near such a point by the morphism $(V\times U)^{st}/H\to V/H$,
where $U\sub \P^1$ is the complement to the $F$-point corresponding to a pair of lines coming from $L$ and $L'$.
Furthermore, the action of $H$ on $U$ is simply transitive, so the model is just the averaging morphism $V\to Y=V/H$.
A top form $dv$ is $H$-invariant, and on the free locus $\iota_\xi dv$, where $\xi$ is a generator of $\operatorname{Lie} H$, descends to a top form $\om$ on the regular
locus $Y_{reg}\sub Y$. Then compactness of $H(K)$ implies that the push-forward of $\phi(v)|dv|$ to $Y$, for smooth compactly supported $\phi$, has a bounded density
(with the bound depending on $||\phi||_\infty$).

\subsubsection{Local model near a scalar bundle}

Near a bundle $L\oplus L$  our local model for $q:P\to \ov{B}$ is the map
$$q_{\PGL_2}:(\mathfrak{sl}_2^g\times \P^1)^{st}/\PGL_2\to Y:=\mathfrak{sl}_2^g/\PGL_2,$$
where the stability condition means that one of $X_i\in \mathfrak{sl}_2$ does not preserve the line $\ell\in \P^1$.

We denote $Y_{reg}\sub Y$ the complement to $D$, i.e., the open subset where the Gram matrix of $X_1,\ldots,X_g$ has rank $>1$, or equivalently, $X_1,\ldots,X_g$ are not
simultaneously triangularizable over $\ov{K}$ (see Lemma \ref{triangular-lem}).

Let $\vol$ denote the natural volume form $da\we db\we dc$ on $\mathfrak{sl}_2$ (where we write matrices in $\fg$ as
$\left(\begin{matrix} a & b \\ c & -a\end{matrix}\right)$). Then $\vol^{\boxtimes g}$ is the top form on $\mathfrak{sl}_2^g$.
Let $(e,h,f)$ denote the standard basis of $\mathfrak{sl}_2$. Contracting this form by the corresponding vector fields, we get a top form on $Y_{reg}$,
$$\om_{Y_{reg}}:=\iota_e\iota_h\iota_f \vol^{\boxtimes g}.$$

Fixing a point $\lan e_1\ran$ in $\P^1$ we get an identification
$$(\mathfrak{sl}_2^g\times \P^1)^{st}/\PGL_2\simeq (\mathfrak{sl}_2^g)^{st}/B,$$
where $B\sub \PGL_2$ is the Borel subgroup preserving $\lan e_1\ran$, and
$$(\mathfrak{sl}_2^g)^{st}=\{(X_1,\ldots,X_g) \ | \ (c_1,\ldots,c_g)\neq 0\}.$$
Then the form
$$\om_j:=\iota_e\iota_h \vol^{\boxtimes g}/c_j$$
descends to a top volume form on the chart $c_j\neq 0$ in $(\mathfrak{sl}_2^g)^{st}/B$.

The fiber of $q_{\PGL_2}$ over $(X_1,\ldots,X_g)$ is identified with the closure of the orbit of the subgroup $U_-\sub \PGL_2$ on $(X_1,\ldots,X_g)$ (modulo the diagonal $B$-action).
More precisely, denoting by $g_u\in U_-$ the matrix associated with $u\in K$, we have equivalence of $\PGL_2$-orbits
$$(X_1,\ldots,X_g,\lan e_1+ue_2\ran)\sim (\wt{X}_1,\ldots,\wt{X}_g,\lan e_1\ran),$$
where $\wt{X}=g_u^{-1}X_ig_u$ have the $c$-entries 
$$\wt{c}_i=Q(X_i,u):=c_i-2a_iu-b_iu^2.$$

Let $T\to Y_{reg}$ be a generically \'etale map with dense image such that there exists a section 
$$T\to \mathfrak{sl}_2^g: t\mapsto (X_1(t),\ldots,X_g(t))$$ 
of the projection $\mathfrak{sl}_2^g\to Y$.
Then we have a generically \'etale map 
$$\A^1\times T\to (\mathfrak{sl}_2^g)^{st}/B: (u,t)\mapsto (g_u^{-1}X_1(t)g_u,\ldots,g_u^{-1}X_g(t)g_u)$$

\begin{lemma}
One has an equality of top forms on $\A^1\times T$,
$$\om_j=\pm \frac{du}{Q(X_j,u)}\we q_{\PGL_2}^*\om_{Y_{reg}}.$$
\end{lemma}

\begin{proof}
Given a top form $\eta_T$ on $T$, any top form $\eta$ on $\A^1\times T$ can be written as 
$$\eta=f\cdot du\we \eta_T,$$
for a rational function $f$ on $\A^1\times T$. Furthermore, $f$ is determined from
$$\iota_{\partial_u}\eta=f\cdot \eta_T.$$
In our case, $\partial_u$ corresponds the vector field $\pm\iota_f$ on $\mathfrak{sl}_2^g$, and the pull-back of $c_j$ to $\A^1\times T$ is $Q(X_j,u)$,
so applying the above calculation to the pull-back of $\om_j$ to $\A^1\times T$ gives the desired formula.
\end{proof}

Therefore when estimating the push forward of a smooth compactly supported measures under $q$, we get a bound in terms of
the function
$$I(X_1,\ldots,X_g)=\int_K \frac{du}{\max_j ||Q(X_j,u)||}.$$
Below we estimate this function in terms of the norms $R$ and $\Delta$ introduced in Sec.\ \ref{cutoff-sec}.

\begin{lemma}\label{scalar-local-bound-lem}
(i) For any $h\in \GL_2(K)$, one has 
$$I(hX_1h^{-1},\ldots,hX_gh^{-1})=I(X_1,\ldots,X_g).$$
 
\noindent
(ii) For $(X_1,\ldots,X_g)\in \mathfrak{sl}_2(K)$ lying over $Y_{reg}(K)$, one has
$$I(X_1,\ldots,X_g)\le CR^{-1/2}\cdot \bigl(1+\log^+\frac{CR^2}{\De}\bigr)$$
for some constant $C>0$ depending only on $K$ and $g$.
\end{lemma}

\begin{proof} (i) For $h=\left(\begin{matrix} \a & \b \\ \ga & \de\end{matrix}\right)$, consider the transformation 
$$\phi(u)=\frac{\ga+\de u}{\a+\b u}.$$
Then the required invariance of the integral follows from the identity
$$Q(hX_ih^{-1},\phi(u))=\frac{\det(h)}{(\a+\b u)^2}Q(X_i,u)=\phi'(u)Q(X_i,u).$$

\noindent (ii)
Since $4q_{ab}=\tr((X_a+X_b)^2)-\tr(X_a^2)-\tr(X_b^2)$, we have either $R\asymp ||\tr(X_a^2)||$ for some $a$, or $R\asymp ||\tr((X_a+X_b)^2)||$ for
some $a\neq b$. Note that for an invertible linear change $(X_1,\ldots,X_g)\mapsto (X'_1,\ldots,X'_g)$ changes
$\max ||Q(X_j,u)||$ by a bounded factor uniformly in $u$.

Thus, it is enough to prove the estimate on the region where $R\asymp ||\tr(X_a^2)||$ for some $a$. We can assume that $a=1$.
Note that since $\tr(X_1^2)\neq 0$, the element $X_1$ is semisimple. 

Assume that $X_1$ is split. Consider first the case when $X_1=\diag(1,-1)$. Hence, $q_{ij}$ and $q_{1i}=a_i$ are bounded (since $R\asymp 1$ by assumption)
and so is $\De$.
Consider the Gram minors
\begin{equation}\label{Sij-bc-formula}
S_{ij}=q_{11}q_{ij}-q_{1i}q_{1j}=q_{ij}-a_ia_j=\frac{b_ic_j+b_jc_i}{2}.
\end{equation}
Then for $i,j,k,l>1$,
$$||q_{ij}q_{kl}-q_{ik}q_{jl}||=||(S_{ij}+a_ia_j)(S_{kl}+a_ka_l)-(S_{ik}+a_ia_k)(S_{jl}+a_ja_l)||\le C\cdot \max ||S_{ab}||,$$
$$||q_{1j}q_{kl}-q_{1k}q_{jl}||=||a_j(S_{kl}+a_ka_l)-a_k(S_{jl}+a_ja_l)||\le C\cdot \max ||S_{ab}||.$$
Hence, we deduce that
$$\De\asymp \max ||S_{ij}||.$$

Furthermore, we claim that
$$\max ||S_{ij}||\asymp B_*\cdot C_*,$$
where $B_*=\max ||b_i||$, $C_*=\max ||c_i||$.
Indeed, we have
$$(b_ic_j)^2-2S_{ij}(b_ic_j)+S_{ii}S_{jj}=0,$$
which gives by the quadratic formula
$$||b_ic_j||\le c\cdot ||\max (S_{ij},S_{ii},S_{jj})||.$$
On the other hand, from \eqref{Sij-bc-formula},
$$||S_{ij}||\le c\cdot B_*\cdot C_*.$$

Note that  replacing $X_i$ by $DX_iD^{-1}$, where $D=\diag(t,-1)$, changes $B_*$ to $||t||B_*$ and $C_*$ to $||t||^{-1}C_*$. Hence,
after such a change with $||t||$ close to $(C_*/B_*)^{1/2}$, we can assume that 
$$B_*\asymp C_*\asymp \De^{1/2}.$$
Note that this implies that $B_*$ and $C_*$ are uniformly bounded (since $q_{ij}$ are bounded).

We have $Q(X_1,u)=-2u$, hence $\max ||Q(X_i,u)||\ge c\cdot ||u||$ for some $c>0$. On the other hand, for $||u||\le 1$, we have
$$||c_i||=||Q(X_i,u)+2a_iu+b_iu^2||\le C\cdot \max ||Q(X_i,u)||$$
for some $C>0$ (since $a_i$ and $B_*$ are bounded).
Therefore, for $||u||\le 1$, one has
$$\max ||Q(X_i,u)||\ge c\cdot \max(||u||,\De^{1/2}).$$
Hence,
\begin{align*}
&\int_{||u||\le 1} \frac{du}{\max ||Q(X_i,u)||}\le C\cdot \int_{||u||\le 1} \frac{du}{\max(||u||,\De^{1/2})}\\
&=C\cdot \int_{||u||< \De^{1/2}} \frac{du}{\De^{1/2}}+C\cdot \int_{\De^{1/2}\le ||u||\le 1}\frac{du}{||du||}\le C_1+C_2\cdot \log^+(1/\De).
\end{align*} 

For $||u||\ge 1$, we make the change of variables $u=v^{-1}$ and observe that
$$Q(X_i,v^{-1})=v^{-2}(v^2c_i-2a_iv-b_i),$$
so the integral over $||v||\le 1$ looks as the one above with $b_i$ and $c_i$ interchanged.
Thus, in the case $X_1$ is split and $\tr(X_1^2)=1$,
we get the estimate 
$$I(X_1,\ldots,X_g)\le C_1+C_2\cdot \log^+(1/\De).$$

Note that 
$$I(tX_1,\ldots,tX_g)=||t||^{-1}I(X_1,\ldots,X_g),
$$
while 
$$||R(tX_1,\ldots,tX_g)||=||t||^2\cdot ||R(X_1,\ldots,X_g)||, \ \ \De(tX_1,\ldots,tX_g)=||t||^4\De(X_1,\ldots,X_g).$$
Hence, $R^2/\De$ is invariant under such rescaling.  Also, $R$ and $\De$ are invariant under simultaneous conjugation of $(X_1,\ldots,X_g)$.
Thus, in the general case when $X_1$ is split, we get
$$I(X_1,\ldots,X_g)\le R^{-1/2}\bigl(C_1+C_2\cdot \log^+(R^2/\De)\bigr).$$

Now assume $X_1$ is a non-split semisimple. Up to resclaing, we can take $X_1=\left(\begin{matrix} 0 & d \\ 1 & 0\end{matrix}\right)$, with $d$ in a finite set of representatives of $K^*/(K^*)^2$.
Then 
$$I(X)\le \int_K \frac{du}{||Q(X_1,u)||}=\int_K \frac{du}{||1-du^2||}\le C,$$
hence, rescaling we get
$$I(X_1,\ldots,X_g)\le CR^{-1/2}.$$
\end{proof}

\subsection{Operator norm estimates}

Consider the pairing between test half-densities on $A$ and $B$ given by
$$H_x(f,g)=\int_{P^0(K)}||\a_{BD}||^{1/2}(p^*f\cdot \ov{q^*g}),$$
where $\a_{BD}$ is the Beilinson-Drinfeld isomorphism (see \eqref{BD-unmarked-eq}). 
Once we prove boundedness, this pairing will correspond to a pair of adjoint Hecke operators between the spaces of half-densities on $A$ and on $B$.
For $\eps>0$, we consider the regularized pairing given by 
$$H_{x,\eps}(f,g)=\int_{P^0(K)}q^*\kappa_\eps\cdot ||\a_{BD}||^{1/2}(p^*f\cdot \ov{q^*g}),$$
where $\kappa_\eps$ is a monotone real cut-off function, vanishing on $\rho\le \eps$ and equal to $1$ on $\rho\ge 2\eps$.

Our goal is to show that $||H_{x,\eps}-H_x||_{L^2}\to 0$ as $\eps\to 0$ and that each $H_{x,\eps}$ is compact using Lemma \ref{operator-norm-lem}.
To do this we have to start with some choices $\mu_A$ and $\mu_B$ of smooth positive densities on $A(K)$ and $B(K)$.

We choose any $\mu_A$, and we choose $\mu_B$ associated with a smooth positive metric on the line bundle $K_0$ over $\ov{B}(K)$.
(Note that $\ov{B}$ is a singular variety, so we use a closed embedding of $\ov{B}$ in a smooth variety and consider restrictions of smooth functions.)
By Lemma \ref{BD-unmarked-K0-lem}, from the half-densities $\mu^{1/2}_A$ and $\mu^{1/2}_B$ we get a density 
$$\nu:=||\a_{BD}||^{1/2}(p^*\mu^{1/2}_A\ot q^*\mu^{1/2}_B)$$
on $P^0(K)$ which extends smoothly to $P(K)$.

Then we can think of $H_x$ and $H_{x,\eps}$ as pairings on test functions on $A$ and $B$, given by
$$H_x(f,g)=\int_{P^0(K)}p^*f\cdot q^*g\cdot \nu, \ \ \  H_{x,\eps}(f,g)=\int_{P^0(K)}p^*f\cdot q^*(\kappa_\eps\cdot g)\cdot \nu.$$
Recall (see Sec.\ \ref{cutoff-sec}) that we choose a cut-off function $\rho$ for $\Sigma(K)\sub \ov{B}(K)$ (so $\rho=0$ on $\Sigma(K)$), and
the functions $\zeta_j$ which are equal to $1$ near the scalar bundle $s_j$ and are zero away from a small neighborhood of $s_j$.
In addition, on a small neighborhood of $s_j$ we have the norm function $R_j$ (which is zero on $s_j$).

\begin{lemma}\label{r-b-rho-estimate}
One has $q_*\nu=r(b)\mu_B$ on $B(K)$, where
$$r(b)\le C\cdot \bigl(1+\sum_j \zeta_j(b)R_j(b)^{-1/2}\bigr)\cdot \bigl(1+\log\frac{1}{\rho(b)}\bigr).$$
\end{lemma}

\begin{proof}
This follows from the local bounds obtained in Lemmas \ref{torus-local-bound-lem} and \ref{scalar-local-bound-lem}.
Note that in a small neighborhood of a scalar point $s_j$ (which corresponds to a neighborhood of the origin in the local model) we have $R\le R_0$, so
$$\log^+(R^2/\De)\le \log^+(R_0^2)+\log^+(1/\De)\le C\cdot \bigl(1+\log(1/\rho)\bigr),$$
where we used Lemma \ref{Delta-rho-ineq}.
\end{proof}

For $\th>0$, set
\begin{equation}\label{W-th-b-eq}
W_\th(b):=\bigl(1+\sum_j \zeta_j(b)R_j(b)^{-3/4}\bigr)\cdot \rho(b)^{-\th}.
\end{equation}
We will prove that for sufficiently small $\th$ the assumptions of Lemma \ref{operator-norm-lem} will be satisfied for $W_\th$.

\begin{lemma}\label{N0-push-forward-lem}
Let $d\la_a$ be a smooth positive relative density for $p:P\to A$. 

\noindent
(i) There exist $\eta_0>0$ and $C_1>0$  such that for any $a\in A(K)$ one has
$$\int_{p^{-1}(a)(K)} (q^*\rho)^{-\eta_0} d\la_a \le C_1.$$

\noindent
(ii) For $0<\ga<1$, there exists $C_2>0$ such that for any $a\in A(K)$ one has (for each $j$)
$$\int_{p^{-1}(a)(K)} q^*(\zeta_jR_j^{-\ga}) d\la_a \le C_2.$$
\end{lemma}

\begin{proof}
(i) This follows from Lemma \ref{ideal-norm-int-lem} to the morphism $p:P\to A$ and the ideal $\II:=q^{-1}\II_{\Sigma}\cdot \OO_P$ (and $\Om=P(K)$).
Indeed, we only have to check that the restriction of the ideal $\II$ to every fiber of $p$ (which is isomorphic to $\P^1$) is nonzero. But this follows from the fact
that $q^{-1}(\Sigma)$ has finite intersection with every fiber of $p$ (see Lemma \ref{A-B-P-lem}).

\noindent
(ii) Fix $a_0\in A(K)$.
By Lemma \ref{N0-unram-lem}, the map $p^{-1}(a_0)\to \ov{B}$ is unramified. Hence, for any $x\in p^{-1}(a_0)$, such that $q(x)=s_j$, there exists a regular function $f$ in a neighborhood of $s_j$, vanishing at $s_j$, such that $u:=q^*f$ has nonzero derivative at $x$ in the direction of $p^{-1}(a_0)$. Hence, there exists a small neighborhood $V$ of $a_0$ in $A(K)$, and a small ball $D\sub K$ centered at $0$, such that $(p,u)$ induces an isomorphism of a neighborhood $W$ of $x$ in $P$ with $V\times D$. Thus, we can view $(a,u)$ as analytic coordinates near $x$ on $P$, 
so that $p(a,u)=a$. Now the definition of $R_j$ implies that $||f||\le C\cdot R_j$ near $s_j$, hence we can assume that $q^*R_j\ge c\cdot ||u||$ on $W$. Since $0\le \zeta_j\le 1$,
we get for $a\in V$,
$$\int_{W\cap p^{-1}(a)(K)} q^*(\zeta_jR_j^{-\ga}) d\la_a\le M\cdot c^{-\ga}\int_D ||u||^{-\ga} du,$$
where the constant $M>0$ arises from comparing $d\la_a$ with $du$. 
Now the assertion follows from finiteness of the integral of $||u||^{-\ga}$ for $0<\ga<1$.
\end{proof}

\begin{prop}\label{N0-norm-convergence-prop} 
One has $\lim ||H_{x,\eps}-H_x||_{L^2}\to 0$ as $\eps\to 0$.
\end{prop}

\begin{proof} 
We will apply Lemma \ref{operator-norm-lem} to the correspondence $B(K)\lTo{q}P^0(K)\rTo{p}X(K)$, with positive smooth densities $\mu_A$, $\mu_B$ and $\nu$ on 
$A(K)$, $B(K)$ and $P(K)$, chosen as above.
Let $\eta_0$ be as in Lemma \ref{N0-push-forward-lem}(i).
We claim that the assumptions of Lemma \ref{operator-norm-lem} are satisfied for $W_\th$ given by \eqref{W-th-b-eq} provided $0<\th<\eta_0/6$.
For this we have to check that for $d\la_a=\nu/p^*\mu_A$ one has
\begin{equation}\label{W-th-C-ineq}
\int_{p^{-1}(a)} q^*W_\th d\la_a\le C.
\end{equation}
Indeed, by H\"older inequality with $1/p=5/6$ and $1/q=1/6$, we get
$$\int_{p^{-1}(a)} q^*(\zeta_jR_j^{-3/4})\cdot q^*\rho^{-\th} d\la_a\le \bigl(\int_{p^{-1}(a)} q^*\zeta_j^{6/5}q^*R_j^{-9/10}d\la_a\bigr)^{5/6}\cdot
\bigl(\int_{p^{-1}(a)} q^*\rho^{-6\th} d\la_a\bigr)^{1/6}\le C_2^{5/6}\cdot C_1^{1/6},$$
where we used the inequalities of Lemma \ref{N0-push-forward-lem}. Since by the same Lemma, we have
$$\int_{p^{-1}(a)} q^*\rho^{-\th} d\la_a\le \int_{p^{-1}(a)} q^*\rho^{-\eta_0}d\la_a\le C_1,$$
we deduce \eqref{W-th-C-ineq}.

Now Lemma \ref{operator-norm-lem} gives
$$||H_{x,\eps}-H_x||_{L^2}\le C\cdot \bigl(\ess\sup_{b\in B: \rho(b)\le \eps} \frac{r(b)}{W_{\th}(b)}\bigr)^{1/2}.$$
Since $R_j^{-1/2}\le C\cdot R_j^{-3/4}$ on the chosen neighborhoods, 
the estimate for $r(b)$ given by Lemma \ref{r-b-rho-estimate} implies that
$$\frac{r(b)}{W_{\th}(b)}\le C\cdot\rho(b)^{\th}\bigl(1+\log\frac{1}{\rho(b)}\bigr).$$
Thus, we get
$$||H_{x,\eps}-H_x||_{L^2}\le C\cdot \bigl(\eps^{\th}\bigl(1+\log\frac{1}{\eps}\bigr)\bigr)^{1/2}\to 0$$
as $\eps\to 0$.
\end{proof}


\medskip

\begin{proof}[Proof of Theorem A for $N=0$ and characteristic zero]
Using  Proposition \ref{N0-norm-convergence-prop} we see that it is enough to
prove compactness of $H_{x,\eps}$. As before, to this end we apply 
the criterion of Lemma \ref{Schur-test-lem} to a sufficiently high power of the Hecke correspondence to check
compactness of $(H_{x,\eps}^*H_{x,\eps})^d$. The assumptions of this Lemma follow from Proposition \ref{Ls-estimate-prop},
which itself is applicable due to Lemma \ref{dominance-lem}.
\end{proof}


\begin{thebibliography}{9}
\bibitem{ACV} D.~Abramovich, A.~Corti, A.~Vistoli, {\it Twisted bundles and admissible covers}, Comm. Algebra 31 (2003), no. 8, 3547--3618.
\bibitem{Alper} J.~Alper, {\it Good moduli spaces for Artin stacks}, Ann. Inst. Fourier 63 (2013), 2349--2402.
\bibitem{AHR} J.~Alper, J.~Hall, D.~Rydh, {\it The \'etale local structure of algebraic stacks}, Ann. Sci. \'Ec. Norm. Sup\'er. (4) 59 (2026), no. 1, 125--198.
\bibitem{BLS} A.~Beauville, Y.~Laszlo, C.~Sorger, {\it The Picard group of the moduli of \(G\)-bundles on a curve}, Compositio Math. 112 (1998), no. 2, 183--216.
\bibitem{BD} A.~Beilinson, B.~Drinfeld, {\it Quantization of Hitchin's integrable system and Hecke eigensheaves},
preprint http://www.math.uchicago.edu/$\tilde{\phantom{x}}$drinfeld/langlands/QuantizationHitchin.pdf
\bibitem{BCD} I.~Biswas, S.~Chakraborty, A.~Dey, {\it Brauer group of moduli stack of stable parabolic \(\mathrm{PGL}(r)\)-bundles over a curve},
Internat. J. Math. 35 (2024), no. 1, Paper No. 2350095.
\bibitem{BMW} I.~Biswas, S.~Mukhopadhyay and R.~Wentworth, {\it A Hitchin connection on nonabelian theta functions for parabolic $G$-bundles},
J. Reine Angew. Math. 803 (2023), 137--181.
\bibitem{BGR} S.~Bosch, U.~G\"untzer, R.~Remmert, {\it Non-Archimedean Analysis}, Springer, 1984.
\bibitem{BK} A.~Braverman, D.~Kazhdan, {\it Automorphic functions on moduli spaces of bundles on curves over local fields: a survey}, in {\it International Congress of Mathematicians. Vol. 2. Plenary lectures}, pp. 796--824, EMS Press, Berlin, 2023.
\bibitem{BKP} A.~Braverman, D.~Kazhdan, A.~Polishchuk, {\it Schwartz $\kappa$-densities for the moduli stack of rank $2$ bundles on a curve over a local field}, arXiv:2401.01037
\bibitem{dC-P} C.~De Concini, C.~Procesi, {\it The Invariant Theory of Matrices}, AMS, Providence, RI, 2017.
\bibitem{EFK1} P.~Etingof, E.~Frenkel, D.~Kazhdan, {\it Hecke operators and analytic Langlands correspondence for curves over local fields},
Duke Math. J. 172 (2023), no. 11, 2015--2071.
\bibitem{EFK2} P.~Etingof, E.~Frenkel, D.~Kazhdan, {\it Analytic Langlands correspondence for $\PGL_2$ on $\P^1$ with parabolic structures over local fields},
Geom. Funct. Anal. 32 (2022), no. 4, 725--831.
\bibitem{Faltings} G.~Faltings, {\it Stable \(G\)-bundles and projective connections}, J. Algebraic Geom. 2 (1993), 507--568.
\bibitem{GK} D.~Gaitsgory, D.~Kazhdan, {\it Algebraic groups over a $2$-dimensional local field: some further constructions}, in 
{\it Studies in Lie theory}, 97--130, Birkh\"auser Boston, MA, 2006.
\bibitem{GHS} I.~Glazer, Y.~I.~Hendel, S.~Sodin, {\it Integrability of pushforward measures by analytic maps}, Algebraic Geometry 13 (2) (2026), 154--192.
\bibitem{HS} P.~R.~Halmos, V.~S.~Sunder, {\it Bounded integral operators on $L^2$ spaces}, Springer-Verlag, Berlin, 1978. 
\bibitem{H} J.~Heinloth, {\it Uniformization of $G$-bundles}, Math. Annalen 347 (2010), 499--528.
\bibitem{KP} D.~Kazhdan, A.~Polishchuk,  {\it Schwartz $\kappa$-densities on the moduli stack of rank $2$ bundles near stable bundles}, arXiv:2408.10551.
\bibitem{KP-L2} D.~Kazhdan, A.~Polishchuk,  {\it $L^2$-property for algebraic stacks over local non-archimedean fields}, arXiv:2601.14557.
\bibitem{Klyuev} D.~Klyuev, {\it Analytic Langlands correspondence for $\PGL_2(\C)$ on a genus one curve with parabolic structures}, arXiv:2311.13030.
\bibitem{Ray} M.~Raynaud, {\it Sections des fibr\'es vectoriels sur une courbe}, Bull. Soc. Math. France 110 (1982), 103--125.
\bibitem{Stacks} {\it Stacks project}, https://stacks.math.columbia.edu
\bibitem{Thaddeus} M.~Thaddeus, {\it Geometric invariant theory and flips}, J. AMS 9 (1996), 691--723.
\end{thebibliography}
\end{document}